\documentclass[10pt,reqno]{amsart} 

\usepackage{amsmath,amssymb,amsthm}
\usepackage{graphicx}
\usepackage{xcolor}
\usepackage{enumitem}
\usepackage{url,hyperref}

\usepackage{verbatim}
\allowdisplaybreaks

\allowdisplaybreaks[4]

\newtheorem{theorem}{Theorem}[section]
\newtheorem{lemma}[theorem]{Lemma}
\newtheorem{definition}[theorem]{Definition}
\newtheorem{corollary}[theorem]{Corollary}
\newtheorem{proposition}[theorem]{Proposition}
\newtheorem{remark}[theorem]{Remark}
\newtheorem{conjecture}[theorem]{Conjecture}
\newtheorem{example}[theorem]{Example}
\newtheorem{question}[theorem]{Question}

\newtheorem{maintheorem}{Theorem}

\graphicspath{{./}{./Figures/}}

\numberwithin{equation}{section}

\newcommand{\Z}{\mathbb{Z}}
\newcommand{\C}{\mathbb{C}}
\newcommand{\Q}{\mathbb{Q}}
\newcommand{\R}{\mathbb{R}}
\newcommand{\bH}{\mathbb{H}}
\newcommand{\bT}{\mathbb{T}}
\newcommand{\fS}{\mathfrak{S}}

\newcommand{\cT}{\mathcal{T}}
\newcommand{\cX}{\mathcal{X}}
\newcommand{\cG}{\mathcal{G}}
\newcommand{\cC}{\mathcal{C}}

\newcommand{\cP}{\mathcal{P}}
\newcommand{\cR}{\mathcal{R}}

\newcommand{\cJ}{\mathcal{J}}
\newcommand{\cN}{\mathcal{N}}
\newcommand{\cQ}{\mathcal{Q}}
\newcommand{\cA}{\mathcal{A}}

\newcommand{\sD}{\mathsf{D}}
\newcommand{\sJ}{\mathsf{J}}
\newcommand{\sC}{\mathsf{C}}
\newcommand{\sR}{\mathsf{R}}
\newcommand{\sF}{\mathsf{F}}
\newcommand{\sS}{\mathsf{S}}
\newcommand{\Rshear}{R_{\mathrm{sh}}}
\newcommand{\bk}{\mathbf{k}}
\newcommand{\homega}{\widehat{\omega}}

\newcommand{\dd}{\partial}

\DeclareMathOperator{\tr}{tr}
\DeclareMathOperator{\Tr}{Tr}
\DeclareMathOperator{\Trd}{Trd}
\DeclareMathOperator{\Nrd}{Nrd}
\DeclareMathOperator{\Ad}{Ad}
\DeclareMathOperator{\Sym}{Sym}
\DeclareMathOperator{\lk}{lk}
\DeclareMathOperator{\diag}{diag}
\DeclareMathOperator{\Vol}{Vol}
\DeclareMathOperator{\Frac}{Frac}
\DeclareMathOperator{\Fr}{Fr}
\DeclareMathOperator{\Ree}{Re}
\DeclareMathOperator{\sgn}{sgn}
\DeclareMathOperator{\rank}{rank}
\DeclareMathOperator{\arcosh}{arcosh}
\DeclareMathOperator{\intr}{int}

\DeclareMathOperator{\trans}{trans}
\DeclareMathOperator{\divi}{div}
\DeclareMathOperator{\inv}{inv}
\DeclareMathOperator{\Rad}{Rad}
\DeclareMathOperator{\tor}{tor}
\DeclareMathOperator{\Tor}{Tor}
\DeclareMathOperator{\Alt}{Alt}
\DeclareMathOperator{\Aff}{Aff}
\DeclareMathOperator{\ord}{ord}
\DeclareMathOperator{\sca}{sc}
\DeclareMathOperator{\height}{ht}
\newcommand{\cl}{\boldsymbol{\ell}}
\newcommand{\dk}{\mathrm{dk}}

\begin{document}
\bibliographystyle{amsalpha}

\title{Quantum higher Teichm{\"u}ller invariants detect link complements}

\author[Zhe Sun]{Zhe Sun}
\address{Zhe Sun, School of Mathematical Sciences, University of Science and Technology of China, 96 Jinzhai Road, 230026 Hefei, China}
\email{sunz@ustc.edu.cn}

\author[Zhihao Wang]{Zhihao Wang}
\address{Zhihao Wang, School of Mathematics, Korea Institute for Advanced Study (KIAS), 85 Hoegi-ro, Dongdaemun-gu, Seoul 02455, Republic of Korea}
\email{zhihaowang@kias.re.kr}

\keywords{Quantum Teichm\"uller spaces, quantum invariants, hyperbolic link complements, unmarked complex length spectrum}

\begin{abstract}
We define quantum higher Teichm\"uller invariants, QHTI for short, of pseudo-Anosov diffeomorphisms of punctured surfaces and of fibered hyperbolic links. They come from the ${\rm SL}_n$ quantum Teichm\"uller theory at roots of unity, and they are functions of the puncture weights. We prove that they are rigid: the QHTI of a fibered hyperbolic link in the oriented three-sphere determine its complement as an oriented manifold. This is based on a second rigidity theorem, which holds for all hyperbolic links. It states that the complement is determined by the unmarked set of complex lengths of its primitive closed geodesics together with their first derivatives at the complete hyperbolic structure. In particular, for a hyperbolic knot these data form a set of pairs of complex numbers which determines the knot up to its orientation. We show that, for a fibered hyperbolic link, the QHTI determine these lengths and derivatives. Finally, we extend the result to all links in the three-sphere, by constructing from QHTI a complete invariant of the oriented link exterior, which consists of finitely many families.
\end{abstract}

\maketitle

\tableofcontents

\section{Introduction}\label{sec-intro}

Throughout the paper, $n\ge2$ denotes an integer, called the \textbf{rank}. All links are nonempty, and $S^3$ is oriented. For a link $L\subset S^3$, let $\mathrm{Nb}(L)$ be a closed tubular neighborhood of $L$, that is, a disjoint union of solid tori whose cores are the components of $L$, and let $\intr\mathrm{Nb}(L)$ be its interior. The \textbf{exterior} of $L$ is the compact manifold $M_L=S^3\setminus\intr\mathrm{Nb}(L)$, whose boundary consists of one torus for each component of $L$. We call $L$ \textbf{hyperbolic} if the interior of $M_L$ has a complete hyperbolic metric of finite volume. A \textbf{slope} on a torus is the isotopy class of an essential simple closed curve, and we say whether we consider it with or without orientation. We also use the word for a curve and for a primitive homology class which represent it. We use the compact exterior $M_L$ when we specify boundary curves, and its interior when we speak of the complete hyperbolic metric.

\subsection{Background}\label{subsec-background}

This paper studies how much of the geometry of a link complement is contained in quantum invariants. The quantization of shear coordinates on a punctured surface is due to Chekhov--Fock and Kashaev~\cite{CF,Kas}. At roots of unity, Bonahon and Liu~\cite{BL} used irreducible representations of the quantum Teichm\"uller space to construct intertwiners for surface diffeomorphisms. Bonahon, Wong and Yang~\cite{BWY,BWY2} conjectured that the growth of the traces of these intertwiners gives the volume of the mapping torus; see also~\cite{Pan,PW,WanKB,BB,GY,GY2,Ish}, and~\cite{DK,AMU} for an approach by topological quantum field theory. The coordinates for higher rank are those of Fock and Goncharov~\cite{FG,FG2,FG3}, which also occur in the quantum traces for ${\rm SL}_n$-skein algebras~\cite{LY,KW2}. The centers of related algebras were studied in~\cite{KW1,KW3,Wan}.

In this paper we define invariants of fibered hyperbolic links from the quantum Teichm\"uller theory of higher rank, and we prove that they determine the link complement. The proof does not use any asymptotic statement. It is based on a second rigidity theorem, which concerns the lengths of closed geodesics.

The set of complex lengths of closed geodesics is a basic invariant of a hyperbolic three-manifold, but it is not a complete one. Vign\'eras and Sunada gave closed isospectral examples~\cite{Vig,Sun}, and Garoufalidis and Reid~\cite[Thm.~1.1]{GR} constructed nonisometric one-cusped manifolds with identical complex length spectra; for more cusps, see~\cite{Lin}. There are nonisometric knot exteriors in $S^3$ whose spectra agree up to arbitrarily large cutoffs~\cite{Mil,FM}. In the arithmetic case, the spectrum determines the commensurability class~\cite{Reid}; see also~\cite{CHLR,PR}. We show that for link complements in $S^3$ it suffices to add the first derivatives of the lengths at the complete structure. For hyperbolic surfaces, such derivatives are the Margulis invariants of flat Lorentzian three-manifolds~\cite{GoM}, and their marked spectrum determines the affine action in various settings~\cite{DrG,ChD,Kim,Gh1,Gh2}. Local rigidity is known for the marked length spectrum of variable metrics~\cite{GuL,BoL1,BoL2} and for the unmarked length spectrum of a closed hyperbolic surface~\cite{Hum}. In our result no marking is given, and the matching of the geodesics is part of the conclusion.

Several complete invariants of a different nature are known. The canonical decomposition of Epstein and Penner~\cite{EP} determines a cusped hyperbolic manifold of finite volume; see~\cite{Sak,Goe}. For closed manifolds and Dehn fillings, there are results of Meyerhoff~\cite{Mey} and Dowty~\cite{Dow} on the distances between geodesics. For all knots there are the knot quandle~\cite{Joy} and the enhanced knot contact homology~\cite{ENS}. Other invariants which reflect the hyperbolic geometry are studied in~\cite{DFJ,GHRS,DG,NY}. For the relation between fibered manifolds and the finite quotients of their fundamental groups, see~\cite{Liu,JZ,BRW,CW}.

In the rest of the introduction, we first define the quantum invariants (\S\ref{subsec-intro-quantum}). We then state the rigidity theorem for the lengths of closed geodesics (\S\ref{subsec-intro-spectrum}), we use it to prove the rigidity of the quantum invariants (\S\ref{subsec-intro-fibered}), and we pass from fibered links to arbitrary links (\S\ref{subsec-intro-arbitrary}).

\subsection{Quantum higher Teichm\"uller invariants}\label{subsec-intro-quantum}

Let $\fS$ be a connected oriented punctured surface of finite type with negative Euler characteristic, and let $\cT$ be an ideal triangulation of $\fS$. For $\omega\in\C^*$, the Fock--Goncharov algebra $\cX^\omega(\fS,\cT)$ is defined in~\eqref{eq-def-FG}. It is the quantum torus with generators $X_v^{\pm1}$, where $v$ runs over the small vertices of the $n$-triangulation of $\cT$ (Figure~\ref{fig:4tri}), whose commutation relations are given by the signed adjacency matrix $Q_\cT$ of the quiver of Fock and Goncharov (\S\ref{subsec-quiver}). We first determine its center and its irreducible representations when $\omega$ is an arbitrary root of unity.

\begin{theorem}[Theorems~\ref{thm:radical}, \ref{thm:center} and~\ref{thm:irreps}]\label{thm:intro-center}
Suppose that $\fS$ has genus $g$ and $c$ punctures. Let $\omega$ be a root of unity, and let $N$ be the order of $\omega^2$. The center of $\cX^\omega(\fS,\cT)$ has the explicit presentation~\eqref{eq-center}, its characters are parametrized by the solutions of~\eqref{eq-characters}, and each of them is afforded by a unique irreducible representation of $\cX^\omega(\fS,\cT)$, up to isomorphism, which has dimension
\begin{align}\label{eq-intro-dim}
D_N=\frac{N^{(n^2-1)(g-1)+n(n-1)c/2}}{\gcd(N,n)^{g}} .
\end{align}
\end{theorem}

For the proof, we compute the kernel of $Q_\cT$ modulo $N$ (Lemmas~\ref{lem:profiles} and~\ref{lem:flows}). The denominator comes from $2g$ invariant factors equal to $n$ in the Smith normal form of $Q_\cT$ (Corollary~\ref{cor:smith}), which are caused by the $n$-torsion of the homology of the closed surface with coefficients in $\Z/N$.

\vspace{2mm}

We now take $\omega$ of order $N$ with $\gcd(N,2n)=1$. By Corollary~\ref{cor:weights}, an irreducible representation of $\cX^\omega(\fS,\cT)$ is determined by its classical shadow $x=(x_v)$, where $X_v^N$ acts by $x_v$, and by its \textbf{puncture weights} $s=(s(\mathsf p,l))$, where $\mathsf p$ is a puncture and $1\le l<n$. The latter are $N$-th roots of certain monomials in the $x_v$, called puncture monomials; see~\eqref{eq-shadow}. A framed ${\rm PGL}_n(\C)$-local system $\gamma$ on $\fS$ is a representation of $\pi_1(\fS)$ together with an invariant flag at each puncture (\S\ref{subsec-framings}). Its Fock--Goncharov coordinates $x_\cT(\gamma)$ serve as a classical shadow. Let $\mathrm{Tri}_\gamma$ be the graph whose vertices are the ideal triangulations for which these coordinates exist, where an edge is a flip which is regular at $\gamma$, that is, no denominator vanishes in the coordinate change (Definition~\ref{def:regular}).

Let $\varphi$ be an orientation-preserving pseudo-Anosov diffeomorphism of $\fS$, let $\gamma$ be $\varphi$-invariant (such $\gamma$ exist by Propositions~\ref{prop:principal} and~\ref{prop:deformations}), let $\cC$ be a connected component of $\mathrm{Tri}_\gamma$ with $\varphi(\cC)=\cC$ (for the framed local systems $\gamma$ in these propositions, such $\cC$ exist by Corollary~\ref{cor:regular}; see \S\ref{subsec-admissible} and \S\ref{subsec-canonical}), and let $s$ be compatible puncture weights in the sense of~\eqref{eq-admissible-weights}. For $\cT\in\cC$, we choose a path in $\cC$ from $\cT$ to $\varphi\cT$. The representation of $\cX^\omega(\fS,\cT)$ given by $x_\cT(\gamma)$ and $s$ induces two representations of $\cX^\omega(\fS,\varphi\cT)$: one by the quantum coordinate change along the path (the left-hand side of~\eqref{eq-intertwiner}), and one by relabeling with $\varphi$ (the right-hand side of~\eqref{eq-intertwiner} without the conjugation by $\Lambda$). They have the same shadow and the same weights, so they are isomorphic (\S\ref{subsec-intertwiner}). Let $\Lambda$ be an intertwiner between them with $\det\Lambda=1$, as in~\eqref{eq-intertwiner}.
We have the following. 

\begin{theorem}[Theorem~\ref{thm:invariant}]\label{thm:intro-invariant}
The number $\tau^\omega_n(\varphi;\gamma,\cC,s)=|\tr\Lambda|$ is independent of the choice of the triangulation $\cT\in\cC$ and of the path in $\cC$ from $\cT$ to $\varphi\cT$.
\end{theorem}

We call $\tau^\omega_n(\varphi;\gamma,\cC,s)$ a \textbf{quantum higher Teichm\"uller invariant}, or \textbf{QHTI} for short. The main point in the proof of Theorem~\ref{thm:intro-invariant} is that a composition of regular coordinate changes can be evaluated in a finite-dimensional representation, and that it preserves the puncture weights (Theorem~\ref{thm:transport} and Proposition~\ref{prop:monomials}). The complete holonomy of the mapping torus gives a distinguished framed system. It is regular along every sequence of flips, since all the $\binom{n+1}3$ coordinates which are mutated during one flip are equal to the rank-two shear of the flipped edge (Theorem~\ref{thm:pivots}).

The complement of a fibered link is the mapping torus of a diffeomorphism of a punctured surface. So the QHTI can be used to study fibered hyperbolic links, and it is natural to ask how much of the link complement they remember.

\begin{question}[Rigidity of QHTI]\label{que:intro}
Do the QHTI of its monodromy determine the complement of a fibered hyperbolic link?
\end{question}

The definition of the QHTI does not suggest an answer, since they are traces of matrices whose size grows with $N$, and they have no evident relation to the fundamental group of the link complement. Our strategy is to compare them with classical invariants. For this we need classical invariants which determine a hyperbolic link complement, and which can be read from the QHTI. We introduce such invariants in the next subsection.

\subsection{Rigidity of the first derivatives of lengths}\label{subsec-intro-spectrum}

 Let $L\subset S^3$ be a hyperbolic link with $c$ components, not necessarily fibered, and let $M=S^3\setminus L$, with the orientation of $S^3$. The complete holonomy $\bar\rho_0\colon\pi_1(M)\to{\rm PSL}_2(\C)$ of $M$ is unique up to conjugation by Mostow--Prasad rigidity~\cite{Mos,Pra}. We fix a lift $\rho_0\colon\pi_1(M)\to{\rm SL}_2(\C)$ of $\bar \rho_0$, which exists by~\cite{Cul}, and we call its character $\chi=\tr\rho_0$ the \textbf{geometric character} of $M$. Let $\mathrm{Char}(M)$ be the variety of characters $\chi_\rho=\tr\rho$ of the representations $\rho\colon\pi_1(M)\to{\rm SL}_2(\C)$. Near $\chi$ it is a complex manifold of dimension $c$~\cite{MP}. Let $\Omega_M=T^*_\chi\mathrm{Char}(M)$ be its cotangent space at $\chi$. For $\mathsf g\in\pi_1(M)$, we define a function $F_{\mathsf g}$ on $\mathrm{Char}(M)$ by $F_{\mathsf g}(\chi_\rho)=(\tr\rho(\mathsf g))^2$.

An element $\mathsf g\in\pi_1(M)$ is \textbf{primitive} if it is not of the form $\mathsf w^k$ with $\mathsf w\in\pi_1(M)$ and $k\ge2$, and \textbf{loxodromic} if $\rho_0(\mathsf g)$ is loxodromic. A loxodromic element $\mathsf g$ represents a closed geodesic of $M$. If $\mathsf g=\mathsf w^k$ with $k\ge2$, then this closed curve runs $k$ times around the closed geodesic represented by $\mathsf w$. So the primitive loxodromic elements represent the closed geodesics which are not multiples of shorter ones. We define the \textbf{infinitesimal length spectrum} of $M$ by
\begin{align}\label{eq-intro-JM}
\cJ(M)=\bigl\{(F_{\mathsf g}(\chi),\,dF_{\mathsf g}|_\chi)\ \big|\ \mathsf g\in\pi_1(M)\text{ primitive loxodromic},\ dF_{\mathsf g}|_\chi\neq0\bigr\}\subset\C\times\Omega_M .
\end{align}
Let $\cl_{\mathsf g}$ be the complex length of the geodesic represented by $\mathsf g$, that is, its length plus $\mathrm i$ times its rotation angle. Since $F_{\mathsf g}=2+2\cosh\cl_{\mathsf g}$, the set $\cJ(M)$ records the complex lengths together with their first derivatives, whenever the latter are not zero.

\vspace{2mm}

Let $M'$ be a second hyperbolic link complement. We say that $\cJ(M)$ and $\cJ(M')$ \textbf{agree under} a complex-linear isomorphism $\mathcal S\colon\Omega_M\to\Omega_{M'}$ if $\cJ(M')$ consists of the pairs $(y,\mathcal S(\mathsf v))$ with $(y,\mathsf v)\in\cJ(M)$. They agree under $\mathcal S$ \textbf{on a tail} if, for some constant $C>0$, this holds after we remove from both sets the pairs which come from geodesics of length at most $C$.

The following theorem is our first main result. As we recalled in \S\ref{subsec-background}, the complex lengths alone do not determine a one-cusped hyperbolic manifold in general. The theorem shows that for link complements in $S^3$ it is enough to add their first derivatives at a single point, namely at the complete structure. We emphasize three features. First, the set $\cJ(M)$ is unmarked: we are not told which geodesic, or which element of the fundamental group, a given pair comes from. Second, any finite part of the data may be ignored. Third, the conclusion is an isometry, and not only a commensurability. The theorem holds for all hyperbolic links, and it is independent of the quantum theory.

\begin{maintheorem}[Theorem~\ref{thm:rigidity}]\label{thmSpectrum}
Let $M$ and $M'$ be hyperbolic link complements in the oriented $S^3$. There is an orientation-preserving isometry from $M$ to $M'$ if and only if $\cJ(M)$ and $\cJ(M')$ agree under some complex-linear isomorphism $\mathcal S\colon\Omega_M\to\Omega_{M'}$. For the ``if'' part, it suffices that they agree under $\mathcal S$ on a tail.
\end{maintheorem}

We briefly outline the proof of Theorem~\ref{thmSpectrum}. We regard $\pi_1(M)$ as a subgroup of ${\rm PSL}_2(\C)$ via the complete holonomy $\bar\rho_0$, which is injective. Let $\mathfrak m\in\pi_1(M)$ be parabolic, and let $G\in\pi_1(M)$ be an element which does not fix the fixed point of $\mathfrak m$ at infinity. The derivative of the trace of $\mathfrak m^kG$ at $\chi$ grows like $k^3$, and conversely a derivative of this size forces a closed geodesic to make a single long excursion into a cusp (Lemma~\ref{lem:excursion}). Using factorial powers $k$, we recover the differentials of all parabolic elements (Lemma~\ref{lem:factorial}). Next, we consider the words $\mathfrak m^j\mathsf g\mathfrak m^kh$ with $j,k\in\Z$, where $\mathsf g,h\in\pi_1(M)$ are suitable elements which do not fix the fixed point of $\mathfrak m$. Their traces determine the pair $(\mathsf g,h)$ up to finitely many choices and up to factors which commute with $\mathfrak m$ (Lemmas~\ref{lem:two-powers} and~\ref{lem:factorization}). By the finite coset covering lemma of B.~H.~Neumann~\cite{Neu}, $\pi_1(M)$ and $\pi_1(M')$ have, after conjugation, a common subgroup of finite index. Finally, uniqueness of roots of parabolic elements shows that $\pi_1(M)$ and $\pi_1(M')$ have the same parabolic elements. These elements generate both groups, since a link group is generated by the conjugates of its meridians. So the groups are equal.

For knots, the complement determines the knot by the theorem of Gordon and Luecke~\cite{GL}. So Theorem~\ref{thmSpectrum} implies that a hyperbolic knot in the oriented $S^3$ is determined, up to its orientation, by the infinitesimal length spectrum of its complement, which can be written as a set of pairs of complex numbers; see Corollary~\ref{cor:knot}.

\begin{remark}\label{rem:reid}
The set $\cJ(M)$ can be defined in the same way for every oriented hyperbolic three-manifold $M$ of finite volume with cusps. This is related to a question of Reid, who asked whether two hyperbolic manifolds with the same length spectrum, counted with multiplicities, must be commensurable; see~\cite[Question~1.1]{FM} and the survey~\cite{Reid2}. For locally symmetric spaces of higher rank, the answer is negative~\cite{LSV}. To our knowledge, the question is open for nonarithmetic hyperbolic three-manifolds; see also~\cite{LMPT,Wu}. In \S\ref{subsec-general-cusped} we study what the infinitesimal length spectrum determines if $M$ is not a link complement, and we show that it recovers the commensurability class and the volume of $M$; see Theorem~\ref{thm:cusped}. Although this does not answer the question of Reid, since we use the first derivatives in addition to the lengths, it shows that the lengths together with their first derivatives determine the commensurability class of a cusped hyperbolic three-manifold without any arithmetic assumption.
\end{remark}

Theorem~\ref{thmSpectrum} reduces the recovery of a hyperbolic link complement to the recovery of the lengths of its closed geodesics to first order at the complete structure. To see the first derivatives, it is not enough to consider the complete structure alone. This is where the puncture weights of the QHTI become important: if we vary them, then the hyperbolic structure varies as well, and we can hope to read the derivatives of the lengths from the QHTI. We carry this out for fibered links in the next subsection.

\subsection{Rigidity of the quantum invariants}\label{subsec-intro-fibered}

We return to the QHTI, and we define them for links. Let $L=L_1\cup\dots\cup L_c$ be a hyperbolic link in $S^3$ which is \textbf{fibered}: its exterior $M_L$ is a fiber bundle over the circle whose fibers, called compact pages, are connected surfaces bounded by $L$, with exactly one boundary circle on each boundary torus of $M_L$. We fix such a fibration with oriented pages, and we orient $L$ as the boundary of a page. The interior $\fS$ of a page is a surface with $c$ punctures, one for each component of $L$, and $S^3\setminus L$ is the mapping torus of the monodromy $\varphi\colon\fS\to\fS$, which fixes every puncture and which we may take to be pseudo-Anosov~\cite{Thu,Ota}. The oriented boundary circle $\beta_i$ of the page on the $i$-th boundary torus is called the $i$-th \textbf{page slope}. Let $\lk(\cdot,\cdot)$ denote the linking number of two disjoint oriented closed curves in $S^3$. Let $\mu_i$ be the positive meridian of $L_i$, which satisfies $\lk(\mu_i,L_i)=1$, and let $\lambda_i$ be the preferred longitude of $L_i$, which is parallel to $L_i$ and satisfies $\lk(\lambda_i,L_i)=0$. Then the page slope is given by the equation $\beta_i=\lambda_i-\sum_{j\ne i}\lk(L_i,L_j)\,\mu_i$ in the first homology group $H_1(\dd_iM_L;\Z)$ of the $i$-th boundary torus $\dd_iM_L$; see \cite[Prop.~4.1]{AQ} and~\cite[\S3.4]{San}, and see also \S\ref{subsec-branch}, where we recall the proof, and Figure~\ref{fig:trefoil}.

We compose the complete holonomy $\pi_1(M_L)\to{\rm PSL}_2(\C)$ with the principal homomorphism ${\rm PSL}_2(\C)\to{\rm PGL}_n(\C)$ given by $\Sym^{n-1}\C^2\cong\C^n$; see \S\ref{subsec-principal}. The parabolic fixed point at each cusp gives an invariant flag in $\C^n$. The inclusion of the page induces a homomorphism $\pi_1(\fS)\to\pi_1(M_L)$, which is injective, since $\fS$ is the fiber of a bundle over the circle. If we compose with this homomorphism, then we obtain a $\varphi$-invariant framed local system $\gamma_n(\varphi)$ on $\fS$ (Proposition~\ref{prop:principal}). We deform it. We consider the representations $\rho\colon\pi_1(M_L)\to{\rm PGL}_n(\C)$ which are close to this composition, together with a flag at each boundary torus which is invariant under $\rho$ and close to the given one. Up to conjugation, these pairs form a family, which we call the \textbf{framed geometric branch} (\S\ref{subsec-local-parametrization}). For each pair, the composition $\pi_1(\fS)\to\pi_1(M_L)\xrightarrow{\ \rho\ }{\rm PGL}_n(\C)$, together with the flags, is a framed local system on $\fS$. It is $\varphi$-invariant, since $M_L$ is the mapping torus of $\varphi$. For a pair in this family, let $\beta_{i1},\dots,\beta_{in}$ be the eigenvalues of a matrix representing $\rho(\beta_i)$, in the order given by the $i$-th flag. We put
\[
U_{ia}=\log(\beta_{ia}/\beta_{i,a+1})\qquad(1\le i\le c,\ 1\le a<n),
\]
which does not depend on the choice of the matrix. At the complete structure, $\rho(\beta_i)$ is represented by a unipotent matrix, since $\beta_i$ is sent to a parabolic element of ${\rm PSL}_2(\C)$. So all the quotients $\beta_{ia}/\beta_{i,a+1}$ are equal to one there. We choose the branch of the logarithm with $\log1=0$. Then the complete structure has the parameters $U_{ia}=0$, and $U_{ia}$ is close to zero nearby. By Lemma~\ref{lem:local-parametrization}, $U=(U_{ia})\in\C^{c(n-1)}$ is a coordinate on the framed geometric branch: for every small $U$ there is exactly one pair in this family with these eigenvalue quotients. We denote the framed local system on $\fS$ which we obtain from this pair by $\gamma(U)$. It is $\varphi$-invariant, and $\gamma(0)=\gamma_n(\varphi)$. For a prime $p\nmid2n$, called \textbf{admissible} for $n$, let $\omega=\exp(2\pi\mathrm i/p)$, and let $s=(s_{ia})$ with $s_{ia}=\exp(U_{ia}/p)$, which are compatible puncture weights for $\gamma(U)$ by Lemma~\ref{lem:monomial-values}; see Definition~\ref{def:admissible} and \S\ref{subsec-htqi-link}. We define the \textbf{QHTI of the fibered link} $L$ of rank $n$ at $p$ by
\begin{align}\label{eq-intro-germ}
T^L_{n,p}(U)=\tau^\omega_n(\varphi;\gamma(U),\cC,s)^2 ,
\end{align}
where $\cC$ is the component of $\mathrm{Tri}_{\gamma(U)}$ which contains a fixed sequence of flips from $\cT$ to $\varphi\cT$; see Definition~\ref{def:htqi-link}. For the fixed fibration, it does not depend on the choices, and it is a real analytic function of $U$ near $0$ (Lemma~\ref{lem:germ-welldefined}). We regard it as a \textbf{germ} at $0$: two functions are identified if they agree near $0$.

\vspace{2mm}

The following theorem is the second main result of this paper. It gives a positive answer to Question~\ref{que:intro}. The volume conjecture of~\cite{BWY,BWY2} predicts that the asymptotic growth of such invariants gives one number, the hyperbolic volume. The theorem shows that their exact values contain much more: they determine the whole hyperbolic structure of the link complement, together with the page slopes. It does not assume any asymptotic statement, and it only uses the QHTI at suitable ranks $n$ and at infinitely many primes for each of them. To our knowledge, it is the first result which recovers a link complement from invariants of quantum Teichm\"uller theory.

\begin{maintheorem}[Rigidity of QHTI, Theorem~\ref{thm:separation}]\label{thmQuantum}
Let $L$ and $L'$ be hyperbolic fibered links in the oriented $S^3$ with $c$ components each. Fix a bijection of their components, and use it to number the components of both links by $1,\dots,c$. Let $\cN\subset\{2,3,\dots\}$ be a set with the following property: for every $b\ge1$ there is an integer $n_b\ge2$ such that $n_b,n_b+1,\dots,n_b+b-1$ all belong to $\cN$. Suppose that for every $n\in\cN$ there are infinitely many primes $p\nmid2n$, which may depend on $n$, such that $T^L_{n,p}=T^{L'}_{n,p}$ as germs at $0\in\C^{c(n-1)}$. Then there is an orientation-preserving isometry from $S^3\setminus L$ to $S^3\setminus L'$ which, for $1\le i\le c$, takes the $i$-th cusp to the $i$-th cusp and the page slope $\beta_i$ of $L$ to the page slope $\beta'_i$ of $L'$, up to orientation.
\end{maintheorem}

The idea of the proof of Theorem~\ref{thmQuantum} is to recover the infinitesimal length spectrum $\cJ(S^3\setminus L)$ from the QHTI of $L$, and then to apply Theorem~\ref{thmSpectrum}. There are two steps. First, we fix the rank $n$ and use infinitely many primes $p$. The intertwiner $\Lambda$ in the definition of the QHTI acts on an irreducible representation of the Fock--Goncharov algebra $\cX^\omega(\fS,\cT)$, where $\omega=\exp(2\pi\mathrm i/p)$. Modulo a prime ideal over $p$ we have $\omega=1$, so this algebra becomes commutative. This allows us to extract from the QHTI a classical function of $U$, which is related to a Reidemeister torsion of the link complement by a theorem of Kitayama and Terashima~\cite{KT} (\S\ref{sec-fixed-rank}). Second, we vary the rank and evaluate these torsions on Dehn fillings. For closed hyperbolic three-manifolds, M\"uller~\cite{Mue} and Menal-Ferrer and Porti~\cite{MFP} related such torsions to the volume and the lengths of closed geodesics; see also~\cite{Fri,Pfa,Por}. Letting the filling slopes tend to infinity, we recover those lengths of closed geodesics of $S^3\setminus L$ which are not constant near the complete structure, as functions there, and in particular their first derivatives (\S\ref{sec-torsion}).

We emphasize that Theorem~\ref{thmQuantum} determines the complement of $L$ together with the page slopes, but not the link $L$ itself. For a knot this makes no difference, since the complement determines the knot up to its orientation by~\cite{GL}. For links with several components, it does: in Example~\ref{ex:borromean} we give two inequivalent fibered links with homeomorphic complements, the same punctured page, the same monodromy and the same QHTI.

Theorem~\ref{thmQuantum} only concerns fibered links, while Theorem~\ref{thmSpectrum} holds for all hyperbolic links. It remains to extend the use of the QHTI to links which are not fibered or not hyperbolic. This is the subject of the next subsection.

\subsection{Arbitrary link exteriors}\label{subsec-intro-arbitrary}

Theorem~\ref{thmQuantum} does not apply directly to the exterior of an arbitrary link in $S^3$. In \S\ref{sec-exterior} we drill auxiliary circles in the interior such that the new exterior is hyperbolic and fibered, and we use the QHTI of the new exterior. We write $\cQ(\fS,\varphi)$ for the family of these germs, indexed by all ranks $n\ge2$ and all primes $p$ which are admissible for $n$. Apart from the numbering of the punctures, it depends only on $\fS$ and $\varphi$.

The following theorem removes both assumptions of Theorem~\ref{thmQuantum}: the link need not be hyperbolic, and it need not be fibered. The main difficulty is that an arbitrary link exterior does not come with a preferred drilling or a preferred fibration. The invariant must therefore be constructed without such choices, and it must remember how to undo the drilling. The theorem shows that this is possible, and that the QHTI distinguish all link exteriors in $S^3$. By condition (c), a single common family is already enough to identify two exteriors.

\begin{maintheorem}[Theorem~\ref{thm:arbitrary}]\label{thmExterior}
For every exterior $M$ of a nonempty link in the oriented three-sphere, there is a nonempty finite set $\mathfrak Q(M)$ of indexed families of QHTI, constructed in \S\ref{subsec-invariant-exterior} from the oriented manifold $M$ alone. For two such exteriors, the following are equivalent:
\begin{enumerate}[label={\rm (\alph*)}]
\item $M$ and $M'$ are orientation-preservingly homeomorphic;
\item $\mathfrak Q(M)=\mathfrak Q(M')$;
\item $\mathfrak Q(M)\cap\mathfrak Q(M')\neq\emptyset$.
\end{enumerate}
\end{maintheorem}

For knots, the exterior determines the knot by~\cite{GL}. So the set $\mathfrak Q(M_K)$ is a complete invariant of all knots $K$ in the oriented $S^3$, up to the orientation of the knot; see Corollary~\ref{cor:all-knots}. In particular, it distinguishes every knot from its mirror image, unless the two are equivalent.

For the proof, we choose the drilling and the page such that the matrix which expresses the page slopes in terms of transverse curves satisfies a bound on the zero-sum subspace. By Theorem~\ref{thmQuantum} and its extension in Corollary~\ref{cor:general-pages}, the QHTI determine the drilled exterior and its page slopes. The bound implies that the meridians of the drilled circles are determined as well (Proposition~\ref{prop:rigid-slopes}), so we can undo the drilling. We achieve the bound for every link by first enlarging it to a hyperbolic link with at least three components and then adding one unknotted component with large linking numbers (Proposition~\ref{prop:existence}). Only the number of families in $\mathfrak Q(M)$ is finite: each family consists of infinitely many germs, and we give no procedure for finding all of them (Remark~\ref{rem:minimum}). For fibered exteriors, a simpler construction uses their own pages (Corollary~\ref{cor:own-pages}).

Thus Theorems~\ref{thmSpectrum}, \ref{thmQuantum} and~\ref{thmExterior} build on each other: the first one gives the classical rigidity, the second one transfers it to the QHTI of fibered hyperbolic links, and the third one extends it to all link exteriors in $S^3$.

\subsection{Organization of the paper}

In \S\ref{sec-FG} we determine the center and the irreducible representations of the Fock--Goncharov algebra, and in \S\ref{sec-transport} we study coordinate changes. In \S\ref{sec-invariants} we define the QHTI and state the rigidity problem. In \S\ref{sec-spectrum}, which is independent of the preceding sections, we prove Theorem~\ref{thmSpectrum}. The proof of Theorem~\ref{thmQuantum} occupies \S\ref{sec-fixed-rank} and \S\ref{sec-torsion}. In \S\ref{sec-exterior} we prove Theorem~\ref{thmExterior}.

\subsection*{Acknowledgements}
Part of this research was performed while the second author (Z.W.) was visiting the Institute for Pure and Applied Mathematics (IPAM), which is supported by the National Science Foundation (Grant Nos. DMS-1925919 and DMS-2422832).
Z. S. was supported by the NSFC grant 12471068.
Z.W. was supported by a KIAS Individual Grant (MG104701) at the Korea Institute for Advanced Study.
The idea of this work arose when both authors attended the workshop ``Skein Algebra and related topics'' in Ho Chi Minh City and on Phu Quoc Island, Vietnam, in June 2023. We thank the organizers, Thang T. Q. L\^e and Hu\`ynh Quang V\~u, for organizing this workshop and for their hospitality.

\subsection*{AI Usage Disclosure}
The authors used AI to obtain the mathematical content, and to write the paper. All mathematical statements, proofs, and conclusions were critically checked and verified by the authors, who take full responsibility for the contents of this paper.

\section{The Fock--Goncharov algebra and its center}\label{sec-FG}

In this section we recall the Fock--Goncharov algebra of a punctured surface, and we determine its center and its irreducible representations at an arbitrary root of unity. In \S\ref{subsec-quiver}--\S\ref{subsec-central-characters} we fix the notation and describe the algebra in one triangulation. Only the order of $\omega^2$ enters its representation theory. In \S\ref{subsec-puncture-vectors}--\S\ref{subsec-radicalN} we compute the integral radical of the exchange matrix and its radical modulo $N$, by solving the same system of equations. This includes the case where $N$ and $n$ have a common factor, in which additional central monomials occur. In \S\ref{subsec-generators} we deduce the presentation of the center and the classification of the irreducible representations. A stronger condition on the parameter is imposed only in \S\ref{sec-transport}, where we change the triangulation.

\subsection{The quiver of an ideal triangulation}\label{subsec-quiver}

Let $\fS=\overline\fS\setminus\cP$, where $\overline\fS$ is a connected closed oriented surface of genus $g$ and $\cP$ is a set of $c\ge1$ points, called \textbf{punctures}. We assume that $2g-2+c>0$. An \textbf{ideal triangulation} $\cT$ cuts $\fS$ along pairwise disjoint and pairwise nonisotopic ideal arcs into triangles. We exclude self-folded triangles. An arc can return to its starting puncture, and different corners of the same triangle can represent the same puncture. We also use ideal polygons, which are obtained from a closed disk by deleting marked points on its boundary.

\begin{figure}[h]
\centering
\includegraphics{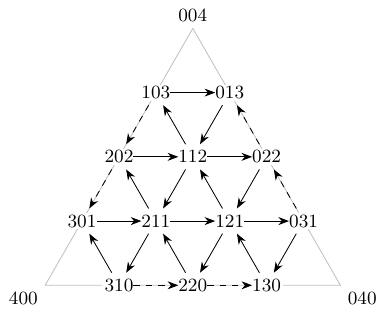}
\caption{The $4$-triangulation. The label $ijk$ stands for $(i,j,k)$. Dashed arrows have weight $\frac12$. The three corners are omitted from the quiver.}\label{fig:4tri}
\end{figure}

Following~\cite{FG,LY}, we identify a face $\mathfrak t$ of $\cT$ with the triangle
\[
\{(i,j,k)\mid i+j+k=n,\ i,j,k\ge0\}
\]
with its corners deleted, where the corners $(n,0,0),(0,n,0),(0,0,n)$ are in counterclockwise order. The \textbf{small vertices} of $\mathfrak t$ are the remaining integral points; let $V_{\mathfrak t}$ denote the set of them. This subdivision of all the faces of $\cT$ is called the \textbf{$n$-triangulation} of $\cT$. The arrows join a vertex to its translates in $V_{\mathfrak t}$ by
\begin{align}\label{eq-directions}
\vec d_1=(-1,1,0),\qquad\vec d_2=(0,-1,1),\qquad\vec d_3=(1,0,-1).
\end{align}
Thus a small edge is directed like the counterclockwise boundary of the triangle along the side parallel to it. Its weight is $1$ in the interior and $\frac12$ on a side; see Figure~\ref{fig:4tri}.

We identify the small vertices on glued sides and add the signed arrow weights. Let $V=V_\cT$ denote the resulting set of small vertices, and let $Q=Q_\cT$ be the matrix whose entry $Q(v,v')$ is the total weight of the arrows from $v$ to $v'$ minus the total weight of the arrows from $v'$ to $v$. The two half-arrows on a glued segment cancel, so $Q$ is integral. We count arrows with multiplicity. There are $3(2g-2+c)$ edges and $2(2g-2+c)$ faces, hence
\begin{align}\label{eq-Vcount}
|V|=(n^2-1)(2g-2+c).
\end{align}

\subsection{Weyl ordering and the balanced algebra}

We fix $\homega^{1/2}\in\C^*$ and put $\omega=\homega^{n^2}$, where fractional powers are read using this choice. For any skew-symmetric matrix $Q$ with half-integral entries, let $\bT^\omega(Q)$ be the quantum torus with basis $X^{\mathbf b}$, $\mathbf b\in\Z^V$, and multiplication
\begin{align}\label{eq-weyl}
X^{\mathbf b}X^{\mathbf c}=\omega^{\mathbf bQ\mathbf c^{\mathsf T}}X^{\mathbf b+\mathbf c},\qquad X_vX_{v'}=\omega^{2Q(v,v')}X_{v'}X_v,\qquad X_v=X^{\mathbf e_v}.
\end{align}
Here $\mathbf e_v$, $v\in V$, are the standard basis vectors of $\Z^V$. Exponents are row vectors. In an arbitrary ordering of $V$, we have
\[
X^{\mathbf b}=\Bigl[\prod_vX_v^{b_v}\Bigr]=\omega^{-\sum_{v<v'}b_vb_{v'}Q(v,v')}\prod_vX_v^{b_v} .
\]
Let $Z^{\mathbf b}$ denote the corresponding basis at the parameter $\homega$. The ${\rm SL}_n$ \textbf{Fock--Goncharov algebra} of $(\fS,\cT)$ is the quantum torus
\begin{align}\label{eq-def-FG}
\cX^\omega(\fS,\cT):=\bT^\omega(Q_\cT)=\C\bigl\langle X_v^{\pm1},\,v\in V_\cT\bigr\rangle\big/\bigl(X_vX_{v'}=\omega^{2Q_\cT(v,v')}X_{v'}X_v\bigr).
\end{align}
Sending $X^{\mathbf b}$ to $Z^{n\mathbf b}$ gives an embedding
\[
\cX^\omega(\fS,\cT)\hookrightarrow\mathcal Z^{\homega}(\fS,\cT):=\bT^{\homega}(Q_\cT).
\]
A vector $\mathbf b\in\Z^V$ is called \textbf{balanced} if on every face $\mathfrak t$ its restriction modulo $n$ has the form
\begin{align}\label{eq-balanced}
\mathbf b(i,j,k)\equiv \mathsf e_1i+\mathsf e_2j+\mathsf e_3k\pmod n .
\end{align}
Let $B_\cT$ denote the lattice of balanced vectors. The span of the $Z^{\mathbf b}$ with $\mathbf b\in B_\cT$ is the balanced algebra $\mathcal Z^{\homega}_{\rm bl}(\fS,\cT)$ of~\cite{LY}, which contains $\cX^\omega(\fS,\cT)$. Its center and its irreducible representations were determined in~\cite{Wan}. In this paper, the coordinate changes are implemented on the ordinary Fock--Goncharov algebra, and we determine the center of the latter.

\subsection{Central characters of a quantum torus}\label{subsec-central-characters}

Suppose that $Q$ is integral. We put
\begin{align}\label{eq-radicals}
\Rad=\{\mathbf b\in \Z^V\mid\mathbf bQ=0\},\qquad\Rad_N=\{\mathbf b\in \Z^V\mid\mathbf bQ\in N\Z^V\}.
\end{align}
Throughout this section, $N$ denotes the order of $\omega^2$ when it is finite. The following is well known.

\begin{lemma}[\cite{KW1}]\label{lem:torus-reps}
The center of $\bT^\omega(Q)$ has a monomial basis indexed by $\Rad$ if $\omega$ is not a root of unity, and by $\Rad_N$ otherwise. In the latter case, $\bT^\omega(Q)$ is free of rank $[\Z^V:\Rad_N]$ over its center, each character of the center is afforded by a unique irreducible representation, up to isomorphism, which has dimension $[\Z^V:\Rad_N]^{1/2}$, and every irreducible representation arises in this way.
\end{lemma}

It remains to compute the lattices $\Rad$ and $\Rad_N$ for $Q=Q_\cT$. The difference between them is governed by the intersection form on $\fS$.

\subsection{Puncture vectors and local equations}\label{subsec-puncture-vectors}

For $\mathsf p\in\cP$ and $1\le l<n$, the vector $\mathbf a(\cT,\mathsf p,l)$ of~\cite{Wan} is defined by its restriction to each face $\mathfrak t$,
\begin{align}\label{eq-apt}
\mathbf a(\cT,\mathsf p,l)(v)=\sum_{r\text{ a corner of }{\mathfrak t}\text{ at }{\mathsf p}}\mathbf 1_{\{k_r(v)=n-l\}},\qquad v\in V_{\mathfrak t} ,
\end{align}
where $k_r$ is the barycentric coordinate at $r$, and $\mathbf 1_{\{\cdots\}}$ is one if the condition holds and zero otherwise. On a side, this only uses its two ends, so both adjacent faces give the same value. We write $\mathbf a_{\mathsf p,l}=\mathbf a(\cT,\mathsf p,l)$, and let $\Rad^\circ$ be the integral span of these vectors. Let $\mathbf a_0$ be the vector with value $2$ at interior vertices of faces and value $1$ at edge vertices. Then
\begin{align}\label{eq-h}
\sum_{\mathsf p,l}l\,\mathbf a_{\mathsf p,l}=n\mathbf a_0,\qquad\sum_{\mathsf p,l}\mathbf a_{\mathsf p,l}-\mathbf a_0=\mathbf 1 .
\end{align}

We take coefficients in a commutative ring $\mathbf R$. At an interior vertex $v$ of a face, the equation for $\mathbf xQ=0$ is
\begin{align}\label{eq-interior}
\sum_{r=1}^3\bigl(\mathbf x(v-\vec d_r)-\mathbf x(v+\vec d_r)\bigr)=0 .
\end{align}
On a side of a face $\mathfrak t$, we write $v=(n-j,j,0)$ in cyclically ordered coordinates, and we set
\begin{align}\label{eq-Dtau}
\nabla_{\mathfrak t}\mathbf x(v)=\mathbf x(n-j-1,j,1)-\mathbf x(n-j,j-1,1).
\end{align}
If the other face is $\mathfrak t'$, the equation at $v$ is
\begin{align}\label{eq-edge}
\nabla_{\mathfrak t}\mathbf x(v)+\nabla_{\mathfrak t'}\mathbf x(v)=0 .
\end{align}
The coordinate used for $j$ in the second face is $n-j$.

\begin{lemma}\label{lem:profiles}
On a face, the solutions of~\eqref{eq-interior} have the form
\begin{align}\label{eq-profiles}
\mathbf x(i,j,k)=f_1(i)+f_2(j)+f_3(k),\qquad f_r\colon\{0,\dots,n-1\}\to\mathbf R .
\end{align}
Two such triples define the same solution if and only if they differ by functions $b_r+\mathsf ey$ of the argument $y$, with the same $\mathsf e$ at all corners and $\sum_rb_r+n\mathsf e=0$.
\end{lemma}

\begin{proof}
Each of the three summands satisfies~\eqref{eq-interior}, since the two triples of neighbors have the same multiset of values in each coordinate. To determine the relations among the three functions, suppose that a triple defines the zero solution. We compare $(i,1,n-i-1)$ with $(i+1,0,n-i-1)$ for $0\le i\le n-2$. It follows that every increment of $f_1$ equals $f_2(1)-f_2(0)$. Permuting the coordinates proves the assertion on relations.

To prove existence, let $\mathcal U$ be the set of vertices with $i\ge2$ and $k\ge1$, and let $\mathcal W=V_{\mathfrak t}\setminus\mathcal U$. The map $v\mapsto v-\vec d_1$ is a bijection from the interior vertices onto $\mathcal U$. In the lexicographic order of $(i,k)$, the equation at $v$ solves for $\mathbf x(v-\vec d_1)$ with coefficient one, and each other term in $\mathcal U$ has already been determined. Hence restriction to $\mathcal W$ is an isomorphism from the solution module onto $\mathbf R^{\mathcal W}$, and $|\mathcal W|=3n-3$. Over any field, the $3n$ line indicators span a subspace of dimension $3n-3$, by the relations just determined. So their integral restriction matrix on $\mathcal W$ has zero cokernel, since a nonzero finitely generated abelian group has nonzero reduction modulo some prime. Tensoring with $\mathbf R$ proves existence over $\mathbf R$.
\end{proof}

We call the functions $f_r$ the \textbf{profiles} of $\mathbf x$ in a face. On the side considered above, let $\mathsf d_1$ and $\mathsf d_2$ be the profiles in $\mathfrak t$ minus those in $\mathfrak t'$ at the first and the second endpoint, respectively; we use corner occurrences even if the endpoints agree in $\overline\fS$. Let $\mathsf d_0$ be the value at $0$ of the opposite profile in $\mathfrak t'$ minus that in $\mathfrak t$. Matching the values and imposing~\eqref{eq-edge}, we get, for $1\le j<n$,
\begin{align}\label{eq-uw}
\begin{split}
\mathsf d_1(n-j)+\mathsf d_2(j)&=\mathsf d_0,\\
\mathsf d_1(n-j-1)-\mathsf d_1(n-j)&=\mathsf d_2(j-1)-\mathsf d_2(j).
\end{split}
\end{align}
For $1\le j\le n-2$, these imply $\mathsf d_2(j+1)-2\mathsf d_2(j)+\mathsf d_2(j-1)=0$. Consequently $\mathsf d_2$ is affine, and $\mathsf d_1$ is affine of the same slope, where we use the second equation at $j=n-1$ for $\mathsf d_1(0)$. For $n=2$ this follows directly from the two equations. Conversely, affine differences of common slope $\mathsf e$ satisfy both equations precisely when $\mathsf d_1(0)+\mathsf d_2(0)+n\mathsf e=\mathsf d_0$.

In particular, $\mathbf a_{\mathsf p,l}\in\Rad$, since the corner profiles match and vanish at zero. By~\eqref{eq-h}, we also have $\mathbf a_0\in\Rad$. More generally, suppose that $\mathbf xQ=0$ over $\mathbf R$. We choose one profile at each puncture $\mathsf p$ and subtract its value at zero; let $f_{\mathsf p}$ be the result. Passing around the puncture, we see that every other profile at $\mathsf p$ differs from $f_{\mathsf p}$ by an affine function. Hence
\begin{align}\label{eq-affine-reduction}
\mathbf x-\sum_{\mathsf p,l}f_{\mathsf p}(n-l)\,\mathbf a_{\mathsf p,l}
\end{align}
is a solution which is affine on every face.

\subsection{Gluing affine solutions}

Let $\cT^*$ be the dual graph of $\cT$. Since $\cT^*$ is a deformation retract of $\fS$, we identify $H_1(\fS;\mathbf R)$ with the flows on $\cT^*$. A \textbf{flow} has outflows $\mathfrak f_{\mathfrak t,e}$ across the three sides $e$ of each face $\mathfrak t$, of sum zero, with $\mathfrak f_{\mathfrak t,e}+\mathfrak f_{\mathfrak t',e}=0$ along each glued pair.

An affine function on a face has the form
\begin{align}\label{eq-affine}
\mathbf x_{\mathfrak t}(v)=\sum_r\upsilon_{\mathfrak t}(r)k_r(v)+\upsilon^0_{\mathfrak t} .
\end{align}
By Lemma~\ref{lem:profiles}, its coefficients are unique up to adding $\mathsf e$ to all $\upsilon_{\mathfrak t}(r)$ and subtracting $n\mathsf e$ from $\upsilon^0_{\mathfrak t}$. We orient a side $e$ from $\mathsf p$ to $\mathsf p'$ along the boundary of $\mathfrak t$, and set $\mathfrak f_{\mathfrak t,e}=\upsilon_{\mathfrak t}(\mathsf p')-\upsilon_{\mathfrak t}(\mathsf p)$. These differences sum to zero on each face. Conversely, any flow admits such local potentials $\upsilon_{\mathfrak t}$.

\begin{lemma}\label{lem:flows}
The affine solutions map to flows by $\mathbf x\mapsto\mathfrak f$, with kernel the constant functions. A flow $\mathfrak f$ occurs if and only if
\[
n(\mathfrak f\cdot \mathfrak z)=0\ \text{ in }{\mathbf R}\quad\text{for all }{\mathfrak z}\in H_1(\fS;\Z),
\]
where the dot denotes the algebraic intersection number.
\end{lemma}

\begin{proof}
Since $\nabla_{\mathfrak t}\mathbf x=\mathfrak f_{\mathfrak t,e}$, equation~\eqref{eq-edge} is the flow condition. Under this condition,
\[
\vartheta(\mathfrak t\to\mathfrak t')=\upsilon_{\mathfrak t}(\mathsf p)-\upsilon_{\mathfrak t'}(\mathsf p)
\]
is independent of the chosen end $\mathsf p$ of $e$, and it changes sign when the dual edge is reversed. On the side, $\mathbf x_{\mathfrak t}$ has the values $n\upsilon_{\mathfrak t}(\mathsf p)+j\mathfrak f_{\mathfrak t,e}+\upsilon^0_{\mathfrak t}$. So the functions glue if and only if $\upsilon^0_{\mathfrak t'}-\upsilon^0_{\mathfrak t}=n\vartheta(\mathfrak t\to\mathfrak t')$. For the zero flow, we choose all $\upsilon_{\mathfrak t}=0$, and then the constants agree. In general, a choice of the $\upsilon^0_{\mathfrak t}$ exists if and only if $n\vartheta$ has zero periods on the graph $\cT^*$.

To compute the periods, we draw the three arms of the dual graph from the center of each face to the midpoints of its sides, and we label each corner sector by $\upsilon_{\mathfrak t}(r)$. With the first tangent in the intersection convention belonging to $\mathfrak f$, the signed intersection of $\mathfrak f$ with a transverse path inside a face is its final sector label minus its initial one. Indeed, crossing the outward arm from the sector at $\mathsf p$ to the sector at $\mathsf p'$ contributes $\mathfrak f_{\mathfrak t,e}$. We represent a closed edge path $\mathfrak z$ of the dual graph by a perturbation which crosses each side a little away from its midpoint. Summing the label differences face by face gives exactly $\vartheta(\mathfrak z)$, since the exit and the next entry use the same end of that side. This proves $\vartheta(\mathfrak z)=\mathfrak f\cdot \mathfrak z$ over any $\mathbf R$, as closed edge paths generate the integral homology.
\end{proof}

Let $\mathsf H_{\rm per}\subset H_1(\fS;\Z)$ be the subgroup generated by the peripheral loops, and fix a splitting $H_1(\fS;\Z)=\mathsf H_{\rm per}\oplus\mathsf H'$. Capping the punctures identifies $\mathsf H'$ with $H_1(\overline\fS;\Z)$ and its unimodular intersection form. By Lemma~\ref{lem:flows}, the flows of the affine solutions are therefore exactly
\begin{align}\label{eq-affine-flows}
(\mathsf H_{\rm per}\otimes\mathbf R)\oplus\mathsf H'_{\mathbf R}[n],\qquad\mathsf H'_{\mathbf R}=\mathsf H'\otimes\mathbf R,\quad\mathsf H'_{\mathbf R}[n]=\{y\in\mathsf H'_{\mathbf R}\mid ny=0\}.
\end{align}
The peripheral part is realized by the vectors
\begin{align}\label{eq-kappa}
\mathbf r_{\mathsf p}=\sum_{l=1}^{n-1}(n-l)\,\mathbf a_{\mathsf p,l}.
\end{align}
Their local potentials are the indicators of the corners at $\mathsf p$. The corresponding flows follow the links of these corners, and they give the peripheral loops, up to orientation.

\subsection{The integral radical}

\begin{proposition}\label{prop:integral-radical}
Choose $\mathsf p_0\in\cP$. A basis of $\Rad$ is
\begin{align}\label{eq-Gp0}
\mathcal B_{\mathsf p_0}=\{\mathbf a_0\}\cup\{\mathbf a_{\mathsf p,l}\mid(\mathsf p,l)\ne(\mathsf p_0,1)\}.
\end{align}
The vectors $\mathbf a_{\mathsf p,l}$ are independent, and $\Rad/\Rad^\circ\cong\Z/n$. The lattice $\Rad$ is a direct summand of $\Z^V$.
\end{proposition}

\begin{proof}
Over $\Z$, the second summand in~\eqref{eq-affine-flows} is zero. By~\eqref{eq-affine-reduction} and Lemma~\ref{lem:flows}, the vectors $\mathbf a_{\mathsf p,l}$ together with $\mathbf 1$ generate $\Rad$, and by~\eqref{eq-h} so does $\mathcal B_{\mathsf p_0}$. Suppose that there is a relation among the $\mathbf a_{\mathsf p,l}$. Each face has a triple of profiles whose sum is zero and whose values at zero all vanish. By Lemma~\ref{lem:profiles}, the common slope $\mathsf e$ satisfies $n\mathsf e=0$ in $\Z$, so all profiles vanish. This proves the independence. Replacing $\mathbf a_{\mathsf p_0,1}$ by $\mathbf a_0$ divides the determinant by $n$, which proves the assertions on the basis and on the index. Finally, $\Z^V/\Rad$ is isomorphic to a subgroup of $\Z^V$, hence it is free.
\end{proof}

Thus at a parameter which is not a root of unity, the center is the Laurent polynomial algebra on the $X^{\mathbf b}$ with $\mathbf b\in\mathcal B_{\mathsf p_0}$. Equivalently, one may use all $X^{\mathbf a_{\mathsf p,l}}$ together with $X^{\mathbf a_0}$, subject to the single relation $(X^{\mathbf a_0})^n=\prod_{\mathsf p,l}(X^{\mathbf a_{\mathsf p,l}})^l$ and with inverses understood. There are no scalar factors, by~\eqref{eq-weyl}.

\subsection{The radical modulo $N$}\label{subsec-radicalN}

A balanced vector $\mathbf b$ satisfies $\mathbf bQ\in n\Z^V$. Indeed, modulo $n$ its local expressions~\eqref{eq-balanced} are linear with zero constant terms. At the vertex at distance one from an endpoint of a side, the two faces give the same value modulo $n$. This value is the outflow from the first face, and also the negative of the outflow from the second face. So the outflows form a flow modulo $n$, and~\eqref{eq-edge} holds modulo $n$. Conversely, let $\mathfrak f$ be an integral flow. We choose integral local potentials, and form the linear expressions with zero constant terms. Their values along each side agree modulo $n$, as they are $j\,\mathfrak f_{\mathfrak t,e}$ there. Choosing either lift on the side gives a vector $\mathbf b_{\mathfrak f}\in B_\cT$. For a basis $\mathfrak z_1,\dots,\mathfrak z_{2g}$ of $\mathsf H'$, we put $\mathbf b_j=\mathbf b_{\mathfrak z_j}$.

The next theorem describes the radical modulo $N$. The summand $N\Z^V$ corresponds to the Frobenius image, and $\Rad$ corresponds to the central elements which exist for every parameter. The third summand only contributes at orders which have a common factor with $n$. It comes from the closed surface $\overline\fS$, and it vanishes modulo the first two if $\gcd(N,n)=1$ or if $g=0$.

\begin{theorem}\label{thm:radical}
For $N\ge1$, put $d=\gcd(N,n)$ and
\begin{align}\label{eq-rankQ}
2h_Q=|V|-(n-1)c=2(n^2-1)(g-1)+n(n-1)c .
\end{align}
Then
\begin{align}
\Rad_N&=N\Z^V+\Rad+\tfrac NdB_\cT,\label{eq-LambdaN}\\
\Rad_N/N\Z^V&=\bigoplus_{\mathbf b\in\mathcal B_{\mathsf p_0}}(\Z/N)[\mathbf b]\ \oplus\ \bigoplus_{j=1}^{2g}(\Z/d)\bigl[\tfrac Nd\mathbf b_j\bigr].\label{eq-LambdaN-split}
\end{align}
In particular, $[\Z^V:\Rad_N]=N^{2h_Q}/d^{2g}$.
\end{theorem}

\begin{proof}
We take $\mathbf R=\Z/N$, and let $\Rad_{\mathbf R}$ be the reduction of $\Rad$ in $\mathbf R^V$. By Proposition~\ref{prop:integral-radical}, it is free over $\mathbf R$ on the stated basis. Let $\Aff_{\mathbf R}$ be the module of affine solutions. By~\eqref{eq-affine-reduction}, $\Rad_N/N\Z^V=\Rad_{\mathbf R}+\Aff_{\mathbf R}$.

We claim that the flows of $\Rad_{\mathbf R}\cap\Aff_{\mathbf R}$ are exactly $\mathsf H_{\rm per}\otimes\mathbf R$. An element of $\Rad_{\mathbf R}$ is a constant plus a sum of profiles vanishing at zero, one per puncture. If it is affine, then Lemma~\ref{lem:profiles}, applied to the difference of these two descriptions, shows that each profile is itself affine. So it has the form $y\mapsto\mathsf e_{\mathsf p}y$, and the element is a combination of the $\mathbf r_{\mathsf p}$ and a constant. The converse follows from~\eqref{eq-h} and the description of $\mathbf r_{\mathsf p}$.

By Lemma~\ref{lem:flows} and~\eqref{eq-affine-flows}, we obtain
\[
(\Rad_N/N\Z^V)/\Rad_{\mathbf R}\cong\Aff_{\mathbf R}/(\Rad_{\mathbf R}\cap\Aff_{\mathbf R})\cong\mathsf H'_{\mathbf R}[n]=\tfrac Nd\mathsf H'_{\mathbf R} .
\]
The vectors $\frac Nd\mathbf b_j$ are affine modulo $N$, their flows are $\frac Nd\mathfrak z_j$, and they are annihilated by $d$ modulo $N$. So they split the quotient, which gives~\eqref{eq-LambdaN-split}. Since $\mathbf bQ\in n\Z^V$ for all balanced $\mathbf b$, this also gives~\eqref{eq-LambdaN}. Counting elements proves the index formula.
\end{proof}

\begin{corollary}\label{cor:smith}
The Smith normal form of $Q_\cT$ is
\[
\diag\bigl(1^{[2h_Q-2g]},\,n^{[2g]},\,0^{[(n-1)c]}\bigr),
\]
where bracketed exponents indicate multiplicities.
\end{corollary}

\begin{proof}
By Proposition~\ref{prop:integral-radical}, there are $2h_Q$ nonzero invariant factors $n_1,\dots,n_{2h_Q}$. For a prime $l$, let $\ord_l$ denote the $l$-adic valuation. Counting the kernel modulo $l^k$ by Theorem~\ref{thm:radical} gives
\[
\sum_i\min(k,\ord_l(n_i))=2g\min(k,\ord_l(n)).
\]
Taking successive differences counts those factors which are divisible by $l^k$. Since the factors are ordered by divisibility, the nonzero valuations occur at the last $2g$ factors for every $l\mid n$.
\end{proof}

\subsection{Generators, central characters and dimensions}\label{subsec-generators}

Let $\omega^2$ have order $N$, and put $\eta=\omega^{N^2}$. Since $\eta^2=1$, the algebra $\cX^\eta(\fS,\cT)$ is commutative. By~\eqref{eq-weyl}, there is a central embedding
\begin{align}\label{eq-frobenius}
\Fr_N\colon\cX^\eta(\fS,\cT)\to\cX^\omega(\fS,\cT),\qquad X^{\mathbf b}\mapsto X^{N\mathbf b},
\end{align}
whose image we denote by $\mathcal F_N$. As before, $d=\gcd(N,n)$.

We now translate Theorem~\ref{thm:radical} into statements on the algebra. The first one gives generators and relations for the center. There is one generator $\mathfrak x_{\mathbf b}$ for each basis vector of the integral radical, and there are $2g$ further generators $y_j$, which are $d$-th roots of Frobenius images.

\begin{theorem}\label{thm:center}
The center of $\cX^\omega(\fS,\cT)$ has the presentation
\begin{align}\label{eq-center}
\mathcal F_N[\mathfrak x_{\mathbf b},y_j\mid\mathbf b\in\mathcal B_{\mathsf p_0},\ 1\le j\le2g]\big/\bigl(\mathfrak x_{\mathbf b}^N-X^{N\mathbf b},\ y_j^d-X^{N\mathbf b_j}\bigr),\qquad \mathfrak x_{\mathbf b}\mapsto X^{\mathbf b},\quad y_j\mapsto X^{(N/d)\mathbf b_j}.
\end{align}
The algebra $\cX^\omega(\fS,\cT)$ is free of rank $N^{2h_Q}/d^{2g}$ over its center.
\end{theorem}

\begin{proof}
The displayed relations hold since $(X^{\mathbf b})^a=X^{a\mathbf b}$. The products in the proposed generators with $\mathfrak x_{\mathbf b}$-exponents between $0$ and $N-1$ and $y_j$-exponents between $0$ and $d-1$ map, up to nonzero scalars, to monomials which represent all cosets in~\eqref{eq-LambdaN-split} exactly once. So they form a basis over $\mathcal F_N$. Lemma~\ref{lem:torus-reps} gives the last assertion.
\end{proof}

By Lemma~\ref{lem:torus-reps}, an irreducible representation is determined by its central character. So Theorem~\ref{thm:center} gives the following classification, which extends the classification of Bonahon and Liu~\cite{BL} for $n=2$. We use it in \S\ref{sec-invariants} to identify two representations which are related by a coordinate change.

\begin{theorem}\label{thm:irreps}
For every character $\mathrm{ch}$ of $\cX^\eta(\fS,\cT)$, choose $\mathfrak x_{\mathbf b},y_j\in\C^*$ satisfying
\begin{align}\label{eq-characters}
\mathfrak x_{\mathbf b}^N=\mathrm{ch}(X^{\mathbf b}),\qquad y_j^d=\mathrm{ch}(X^{\mathbf b_j})\qquad(\mathbf b\in\mathcal B_{\mathsf p_0},\ 1\le j\le2g).
\end{align}
There is a unique irreducible representation $\varrho$ of $\cX^\omega(\fS,\cT)$, up to isomorphism, with $\varrho\circ\Fr_N=\mathrm{ch}\,I$, $\varrho(X^{\mathbf b})=\mathfrak x_{\mathbf b}I$ and $\varrho(X^{(N/d)\mathbf b_j})=y_jI$. Every irreducible representation occurs exactly once in this way. There are $N^{(n-1)c}d^{2g}$ choices above $\mathrm{ch}$, all of dimension
\begin{align}\label{eq-DN}
D_N=\frac{N^{(n^2-1)(g-1)+n(n-1)c/2}}{\gcd(N,n)^{g}} .
\end{align}
\end{theorem}

\begin{proof}
The data specify exactly the characters of the center, by Theorem~\ref{thm:center}. The dimension is the square root of the rank there, by Lemma~\ref{lem:torus-reps}.
\end{proof}

\begin{corollary}[Puncture weights]\label{cor:weights}
If $\gcd(N,n)=1$, then the center is generated over $\mathcal F_N$ by the $X^{\mathbf a_{\mathsf p,l}}$, with just the relations $(X^{\mathbf a_{\mathsf p,l}})^N=X^{N\mathbf a_{\mathsf p,l}}$. If moreover $\omega^N=1$, then the irreducible representations are parametrized by a classical shadow $x\in(\C^*)^V$ and puncture weights $s(\mathsf p,l)$ satisfying $s(\mathsf p,l)^N=x^{\mathbf a_{\mathsf p,l}}$. The defining central values are
\begin{align}\label{eq-shadow}
\varrho(X_v^N)=x_vI,\qquad\varrho(X^{\mathbf a_{\mathsf p,l}})=s(\mathsf p,l)I .
\end{align}
\end{corollary}

\begin{proof}
The inclusion $\Rad^\circ\subset\Rad$ has index $n$, so it induces an isomorphism modulo $N$. Hence we can use the $\mathbf a_{\mathsf p,l}$ in place of $\mathcal B_{\mathsf p_0}$ in~\eqref{eq-LambdaN-split}, and there is no extra summand. If $\omega^N=1$, then $\eta=1$, and $\mathrm{ch}$ is evaluation at $x$.
\end{proof}

\begin{remark}
For $n=2$, we recover the dimensions $N^{3g-3+c}$ for odd $N$ and $N^{3g-3+c}/2^{g}$ for even $N$ of Bonahon and Liu~\cite{BL}. In this rank and with one puncture, the only puncture vector is $2\cdot\mathbf 1$. So the distinction between the puncture lattice $\Rad^\circ$ and its saturation $\Rad$ is already visible in this example.
\end{remark}

\section{Coordinate changes and transport of representations}\label{sec-transport}

The central character determines a representation in one triangulation. To compare representations in two triangulations, we must evaluate a sequence of rational maps. This requires regularity at every intermediate seed, and we must follow the chosen roots of the puncture monomials. In \S\ref{subsec-mutations} and \S\ref{subsec-framings} we fix the conventions for coordinate changes and framed local systems. In \S\ref{subsec-principal} we describe the framed local system supplied by a hyperbolic mapping torus. In \S\ref{subsec-octahedron} and \S\ref{subsec-pivot} we decompose a flip into mutations and show that, at the principal point, every mutated coordinate equals the rank-two shear of the flipped edge. In \S\ref{subsec-monomials} we transport the puncture monomials, and in \S\ref{subsec-rootsofunity} we transport representations at roots of unity.

In \S\ref{sec-invariants}, we will use these irreducible representations and their transport to construct the quantum higher Teichm\"uller invariants of fibered hyperbolic links.

\subsection{Mutations and sweeps}\label{subsec-mutations}

Recall that $Q(i,j)$ is the weighted number of arrows from $i$ to $j$ minus the number in the opposite direction. A \textbf{seed} records this matrix and its torus generators. In a cut polygon, the vertices on the outer sides are frozen, the remaining vertices are mutable, and only entries between frozen vertices can be half-integral. For a mutable vertex $k$, mutation reverses the arrows incident to $k$ and, for $i,j\ne k$, gives
\begin{align}\label{eq-Qmutation}
Q'(i,j)=Q(i,j)+[Q(i,k)]_+[Q(k,j)]_+-[-Q(i,k)]_+[-Q(k,j)]_+,
\end{align}
where $[b]_+=\max(b,0)$. The classical $\cX$-coordinates change, for $i\ne k$, by
\begin{align}\label{eq-classical-mutation}
x'_k=x_k^{-1},\qquad x'_i=x_i\,x_k^{[-Q(k,i)]_+}(1+x_k)^{Q(k,i)}.
\end{align}
So the point stays in the torus whenever $x_k\ne-1$. The corresponding pullback between the division algebras of fractions of the quantum tori is given by
\begin{align}\label{eq-quantum-mutation}
\nu^\omega_k(X'_k)=X_k^{-1},\qquad\nu^\omega_k(X'_i)=\bigl[X_iX_k^{[-Q(k,i)]_+}\bigr]\,\Psi^\omega(X_k,Q(k,i))\quad(i\neq k),
\end{align}
where $\Psi^\omega(y,0)=1$ and, for $b\in\Z\setminus\{0\}$,
\begin{align}\label{eq-Fomega}
\Psi^\omega(y,b)=\prod_{r=1}^{|b|}\bigl(1+\omega^{(2r-1)\epsilon}y\bigr)^\epsilon,\qquad\epsilon=\sgn b .
\end{align}

We recall why this finite formula works even at a root of unity. The monomial part takes the new exponent basis to $-\mathbf e_k$ and $\mathbf e_i+[-Q(k,i)]_+\mathbf e_k$. The matrix of the old pairing in this basis is $Q'$, so the Weyl rule gives an isomorphism. The remaining automorphism takes $X^{\mathbf a}$ to $X^{\mathbf a}\,\Psi^\omega(X_k,\mathbf e_kQ\mathbf a^{\mathsf T})$. Commuting $X_k$ past a monomial reduces multiplicativity to the identity
\[
\Psi^\omega(\omega^{2b'}y,b)\,\Psi^\omega(y,b')=\Psi^\omega(y,b+b')\qquad(b,b'\in\Z),
\]
which follows by cancellation. We first work in the localization obtained by inverting $1+\omega^{2r-1}X_k$ for all $r\in\Z$. The products of these commuting elements form an Ore set, since conjugation by any monomial permutes them. The map fixes $X_k$, so reciprocal factors give its inverse on this localization, hence also on the division algebra. This is the finite form of conjugation by the compact quantum dilogarithm~\cite{FK,FG2}. Mutating back with $Q'$ gives the inverse of~\eqref{eq-quantum-mutation}.

A \textbf{triangulation sweep} is a finite sequence of flips. For each flip we use the octahedron sequence of~\cite{FG,GS2}, specified in Lemma~\ref{lem:octahedron}. If $k_1,\dots,k_l$ is the resulting list of mutations, the pullback is
\begin{align}\label{eq-sweep}
\Phi^\omega_{\cT\cT'}=\nu^\omega_{k_1}\circ\cdots\circ\nu^\omega_{k_l}\colon\Frac\cX^\omega(\fS,\cT')\to\Frac\cX^\omega(\fS,\cT),
\end{align}
where $\Frac$ denotes the division algebra of fractions, and where we include the identification of the final labels with those of $\cT'$. The quantum coordinate change theorem~\cite[Prop.~3.13]{KW2} shows that $\Phi^\omega_{\cT\cT'}$ is independent of the sweep.

\begin{remark}\label{rem:specialize}
An identity of pullbacks for an indeterminate parameter specializes to every $\omega\in\C^*$. Indeed, in the initial quantum torus over $\C(y)$ we take the minimum of the orders of the coefficients at $y=\omega$. This order is additive on products, since the specialized torus is a domain, and it extends to the division algebra by subtraction of orders in an Ore fraction. A fraction of order zero reduces to the quotient of the reductions of its numerator and denominator, after removing their common power of $y-\omega$; the common-denominator rule makes this well defined. Inductively, the generators of the current seed have order zero and reduce to their images under the specialized sequence, and each new denominator has nonzero reduction, since an isomorphism of division algebras has already been obtained up to that step. Evaluation in a particular finite-dimensional representation requires a separate localization argument, which is given in Theorem~\ref{thm:transport}.
\end{remark}

\subsection{Framings and regularity}\label{subsec-framings}

A \textbf{framed ${\rm PGL}_n(\C)$-local system} on $\fS$ is a representation of $\pi_1(\fS)$ together with an invariant flag at each puncture. More precisely, it is given by a homomorphism $\rho\colon\pi_1(\fS)\to{\rm PGL}_n(\C)$ and a $\rho$-equivariant map $\xi$ from the lifts of the punctures to complete flags, up to simultaneous conjugation. Equivalently, the associated flag bundle has a flat section along each boundary circle of a compact core of $\fS$. Let $\mathfrak X_{{\rm PGL}_n,\fS}$ denote the framed moduli space, and let $\mathfrak U_\cT$ be its Fock--Goncharov chart. On the generic locus, the coordinates are the triple ratios and the edge coordinates of the flags. They determine the framed system, and the changes between charts are given as rational maps by~\eqref{eq-sweep} at $\omega=1$~\cite{FG}. In logarithmic coordinates, the Poisson matrix is $Q_\cT$ up to a common factor.

\begin{definition}\label{def:regular}
A framed point is \textbf{regular along a sweep} if it lies in the charts of the triangulations in the sweep and, at every individual mutation, the current coordinate of the vertex to be mutated is different from $-1$. We call this current coordinate the \textbf{pivot}.
\end{definition}

Whenever the mutations are regular, their values give the change of coordinates of the point, by equality of the rational maps on their common domain. For $n>2$, the intermediate seeds need not come from triangulations. So the pivots require a check even when the flags at the two ends of a flip are generic.

\subsection{The principal point}\label{subsec-principal}

Let $\varphi$ be an orientation-preserving pseudo-Anosov diffeomorphism of $\fS$. We orient the mapping torus $M_\varphi=(\fS\times[0,1])/((x,1)\sim(\varphi(x),0))$ using the surface and the interval. We choose a stable letter $\mathsf t$ such that $\mathsf t\mathsf g\mathsf t^{-1}=\varphi_*(\mathsf g)$ in $\pi_1(M_\varphi)=\pi_1(\fS)\rtimes\langle \mathsf t\rangle$, with the corresponding lift $\widetilde\varphi$. The oriented complete hyperbolic structure on the interior gives a discrete faithful holonomy ${\rm hol}_\varphi$ into ${\rm PSL}_2(\C)$, unique up to conjugacy~\cite{Thu,Ota,Mos,Pra}. Let $\rho_\varphi$ denote its restriction to the fiber. For a lift $\widetilde{\mathsf p}$ of a puncture, let $\xi_\varphi(\widetilde{\mathsf p})$ be the fixed point of its parabolic subgroup.

The principal homomorphism ${\rm PGL}_2(\C)\to{\rm PGL}_n(\C)$ comes from $\Sym^{n-1}\C^2$. For a line $\mathbf l\subset\C^2$, its osculating flag has the $j$-dimensional subspace $\mathbf l^{n-j}\Sym^{j-1}\C^2$. This construction is equivariant, so it gives a map $\iota_n$ of framed moduli spaces. We put
\begin{align}\label{eq-gamma-n}
\gamma_2(\varphi)=[(\rho_\varphi,\xi_\varphi)],\qquad\gamma_n(\varphi)=\iota_n(\gamma_2(\varphi)).
\end{align}

\begin{proposition}\label{prop:principal}
The point $\gamma_n(\varphi)$ is $\varphi$-invariant, natural under change of marking, and contained in every triangulation chart. Let $x_e$ be the edge coordinate of $\gamma_2(\varphi)$ at an edge $e$. Then $x_e\notin\{0,-1\}$, and the coordinates of $\gamma_n(\varphi)$ are
\begin{align}\label{eq-principal-coordinates}
x_v=\begin{cases}x_e&\text{if $v$ lies on $e$},\\1&\text{if $v$ lies inside a face}.\end{cases}
\end{align}
All puncture monomials take the value one.
\end{proposition}

\begin{proof}
A peripheral loop of the page is a nontrivial element of a cusp group. Uniqueness of its parabolic fixed point gives the equivariance of $\xi_\varphi$, and $\xi_\varphi\circ\widetilde\varphi={\rm hol}_\varphi(\mathsf t)\xi_\varphi$. The same element conjugates $\rho_\varphi$ to $\rho_\varphi\circ\varphi_*$. A change of marking induces an oriented homeomorphism of mapping tori, which gives naturality.

Distinct lifts of punctures have distinct fixed points. Otherwise, their stabilizers would commute, since the stabilizer of a parabolic fixed point in the complete group is abelian. By faithfulness, the two peripheral subgroups of the surface group would commute, which is impossible for distinct lifts; indeed, in an auxiliary complete hyperbolic metric of finite area on $\fS$, they stabilize distinct ideal points. In particular, each lifted quadrilateral has four distinct flags in $\mathbb P^1$. If its vertices are $A,B,C,D$ in counterclockwise order, then the rank-two coordinate of $AC$ is
\begin{align}\label{eq-chi}
x_{AC}=\frac{[AD][BC]}{[AB][CD]},\qquad1+x_{AC}=\frac{[AC][BD]}{[AB][CD]},
\end{align}
where $[\mathsf i\mathsf j]=\det(\mathbf l_{\mathsf i},\mathbf l_{\mathsf j})$ for representatives of the four lines. Both expressions are nonzero.

We now recall the calculation of the principal coordinates~\cite{HS}. We choose an affine chart in which all four points are finite, represented by $(1,y_{\mathsf i})$. In a suitable basis, the rational normal curve is $\mathbf v(y)=(1,y,\dots,y^{n-1})^{\mathsf T}$. We decorate the flag at $y_{\mathsf i}$ by the columns $\mathbf v^{(j)}(y_{\mathsf i})/j!$, $0\le j<n$. For $\sum_{\mathsf i}\mathbf n_{\mathsf i}=n$, the determinant of the first $\mathbf n_{\mathsf i}$ columns at each flag, in the order $A,B,C,D$, is
\begin{align}\label{eq-vandermonde}
\Delta(\mathbf n)=\prod_{\mathsf i<\mathsf j}[\mathsf i\mathsf j]^{\mathbf n_{\mathsf i}\mathbf n_{\mathsf j}}.
\end{align}
To see this, group the columns of an ordinary Vandermonde determinant into four blocks, divide by the Vandermonde factors within each block, and then let the arguments in each block coalesce; divided differences tend to the displayed divided derivatives. This also proves the genericity of all triples.

For an inner vertex $v$ of the disk formed by two faces, the flag-minor formula~\cite{FG,GS2} reads $x_v=\prod_{v'}\Delta(v')^{Q(v,v')}$, where we use the rows of that disk. For a face vertex, the outgoing and incoming neighbors are $v+\vec d_r$ and $v-\vec d_r$ for the three oriented side directions, with $\sum_r\vec d_r=0$. Each exponent in $\Delta(v+\vec d)/\Delta(v-\vec d)$ is linear in $\vec d$, so the product is one. For a nonnegative quadruple $\mathbf y$ of sum $n-2$, write $\mathbf y_{\mathsf i\mathsf j}=\mathbf y+\mathbf e_{\mathsf i}+\mathbf e_{\mathsf j}$. By~\eqref{eq-vandermonde}, the three products of complementary minors $\Delta(\mathbf y_{\mathsf i\mathsf j})\Delta(\mathbf y_{\mathsf k\mathsf l})$ differ only by the factors $[\mathsf i\mathsf j][\mathsf k\mathsf l]$. Hence
\begin{align}
\Delta(\mathbf y_{AC})\Delta(\mathbf y_{BD})&=\Delta(\mathbf y_{AB})\Delta(\mathbf y_{CD})+\Delta(\mathbf y_{AD})\Delta(\mathbf y_{BC}),\label{eq-plucker}\\
\frac{\Delta(\mathbf y_{AD})\Delta(\mathbf y_{BC})}{\Delta(\mathbf y_{AB})\Delta(\mathbf y_{CD})}&=x_{AC} .\label{eq-ratio-chi}
\end{align}
The last quotient is the edge row at $\mathbf y_{AC}$ when $\mathbf y_B=\mathbf y_D=0$. Finally, the principal image of a nontrivial unipotent element is regular unipotent, as one sees from its action on binary forms. The puncture monomials read successive eigenvalue ratios in the peripheral flag, by~\cite{FG} or Lemma~\ref{lem:monomial-values} below, hence all of them are one.
\end{proof}

\subsection{A flip as a sequence of changes of height}\label{subsec-octahedron}

\begin{figure}[h]
\centering
\includegraphics{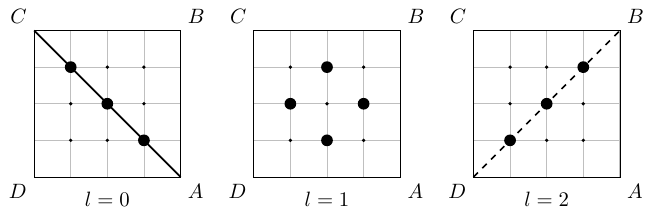}
\caption{The flip for $n=4$. The large dots give the mutations in each layer. The solid and the dashed diagonal mark the initial and the final edge. The central column is raised twice.}\label{fig:flip}
\end{figure}

We cut along the sides of the quadrilateral of a flip and label its corners $A,B,C,D$ counterclockwise. The flip replaces $AC$ by $BD$. We view its four triangles as the faces of the integral tetrahedron $\{\mathbf n\in\Z^4_{\ge0}\mid\sum \mathbf n_{\mathsf i}=n\}$. Under the projection $\mathbf n\mapsto(i,j)=(\mathbf n_A+\mathbf n_B,\mathbf n_B+\mathbf n_C)$, the point at height $b=\mathbf n_B$ is
\begin{align}\label{eq-mstb}
\mathbf n(i,j,b)=(i-b,\,b,\,j-b,\,n-i-j+b).
\end{align}
The old and the new triangulation project bijectively to the grid $\{0,\dots,n\}^2$, at the respective heights
\begin{align}\label{eq-heights}
\mathsf h_-(i,j)=\max(0,i+j-n),\qquad \mathsf h_+(i,j)=\min(i,j).
\end{align}
The corners $A,B,C,D$ project to $(n,0),(n,n),(0,n),(0,0)$, and we remove them from the vertex set. The \textbf{inner} vertices are those with $1\le i,j\le n-1$. An elementary mutation will raise one inner vertex by one unit; see Figure~\ref{fig:flip}.

For a height function $\mathsf h$ with increments zero or one to the right and upwards, we define a matrix $Q_{\mathsf h}$ as follows. A horizontal edge points right if $\mathsf h$ is flat along it, and left if $\mathsf h$ is rising. A vertical edge points down if $\mathsf h$ is flat along it, and up if $\mathsf h$ is rising. Boundary edges have weight $\frac12$, and all other arrows have weight one. In a unit square, we write sw, se, nw, ne for the southwest, southeast, northwest and northeast vertices. We subtract the value of $\mathsf h$ at sw from its three values at se, nw, ne, and read the diagonal arrow from the following table.
\begin{center}
\begin{tabular}{c|cccccc}
type & $000$ & $112$ & $011$ & $101$ & $001$ & $111$\\\hline
diagonal & se $\to$ nw & nw $\to$ se & ne $\to$ sw & sw $\to$ ne & none & none
\end{tabular}
\end{center}
Arrows incident to a deleted corner are discarded. The two extreme matrices $Q_{\mathsf h_-}$ and $Q_{\mathsf h_+}$ are the quivers before and after the flip. Indeed, the projected arrows in $ACD$ and $ABC$ have the respective directions $(-1,1),(0,-1),(1,0)$ and $(0,1),(-1,0),(1,-1)$, and their squares have types $000$ and $112$. Along $AC$ the half-arrows cancel, which gives type $001$. On $ABD$ and $BCD$ the directions are $(0,1),(-1,-1),(1,0)$ and $(-1,0),(0,-1),(1,1)$, which give types $011$ and $101$. Along $BD$ the half-arrows cancel again.

\begin{lemma}\label{lem:octahedron}
For $l=0,\dots,n-2$, mutate in any order at all inner vertices of the layer $l$, which is defined by
\begin{align}\label{eq-layer}
b=(l+i+j-n)/2\in\Z,\qquad \mathsf h_-(i,j)\le b<\mathsf h_+(i,j).
\end{align}
Concatenating the layers gives the octahedron sequence of $\binom{n+1}3$ mutations. Immediately before each mutation, the vertex is at height $b$, it has two incoming horizontal arrows and two outgoing vertical arrows, and it has no other neighbors in the cut disk.
\end{lemma}

\begin{proof}
An inner vertex $k$ of height $b$ can be raised when its right and upper neighbors have height $b+1$ and its left and lower neighbors have height $b$. When $k$ is raised, the types of the four adjacent squares change as follows.
\begin{center}
\begin{tabular}{c|cc}
square relative to $k$ & \multicolumn{2}{c}{possible changes}\\\hline
NE & $111\to000$ & $112\to001$\\
NW & $001\to101$ & $011\to111$\\
SE & $001\to011$ & $101\to111$\\
SW & $000\to001$ & $111\to112$
\end{tabular}
\end{center}
In particular, no diagonal meets $k$ before or after the change. The four incident arrows reverse, and the entry from each horizontal neighbor to each vertical neighbor increases by one. This is precisely the mutation at $k$.

Before layer $l$, the height is
\begin{align}\label{eq-heightL}
\mathsf h^{(l)}=\min\bigl(\mathsf h_+,\max(\mathsf h_-,\lceil(l+i+j-n)/2\rceil)\bigr),
\end{align}
which equals $\mathsf h_-$ for $l=0$ and $\mathsf h_+$ for $l=n-1$. At a vertex of the layer, the four neighboring values are $b+1,b+1,b,b$ in the order just specified. Indeed, increasing $i$ or $j$ increases the ceiling to $b+1\le\min(i,j)$, and decreasing either of them keeps the ceiling equal to $b\le\min(i,j)-1$. The lower bound is satisfied in both cases. By parity, no two vertices in a layer share a grid edge, so the preceding local check applies in any order. The columns in this layer are precisely those which increase in passing to $\mathsf h^{(l+1)}$, which proves~\eqref{eq-heightL} by induction.

Each step at $(i,j,b)$ exchanges $\mathbf y_{AC}$ and $\mathbf y_{BD}$ for $\mathbf y=\mathbf n(i,j,b)-\mathbf e_A-\mathbf e_C$. These $\mathbf y$ run once through all nonnegative quadruples of sum $n-2$, since $\mathbf n=\mathbf y_{AC}$ determines the column and $b$, with $l=\mathbf y_B+\mathbf y_D$. This proves the count and identifies the sequence.
\end{proof}

The only possible side identifications are between opposite sides, since gluing adjacent sides would fold a triangle before or after the flip. Opposite sides can both meet a pivot only for $n=2$, and then the two arrows have the same sign. Hence summing the entries at identified vertices commutes with the mutation rule. This also holds for the entries between side vertices, since there is no cancellation in taking the positive and negative parts of a pivot column. The other faces contribute no arrows at a pivot. In particular, the nonzero pivot entries have absolute value one for $n\ge3$, and at most two for $n=2$.

\subsection{The pivot and the edge coordinate}\label{subsec-pivot}

The flag-minor formula can be used on the inner rows alone. In particular, the outer coordinates may be arbitrary.

\begin{lemma}\label{lem:minors-mutation}
Suppose that $x_v=\prod_{v'}\Delta_{v'}^{Q(v,v')}$ for the inner rows of the cut disk. At an inner pivot $k$, put
\begin{align}\label{eq-Npm}
\mathsf N_\pm=\prod_{v'}\Delta_{v'}^{[\pm Q(k,v')]_+},\qquad\Delta'_k=(\mathsf N_++\mathsf N_-)/\Delta_k,\qquad\Delta'_v=\Delta_v\ (v\ne k).
\end{align}
Then $x_k=\mathsf N_+/\mathsf N_-$ and, if $x_k\neq-1$, the inner rows after the mutation give $x'_v=\prod_{v'}(\Delta'_{v'})^{Q'(v,v')}$.
\end{lemma}

\begin{proof}
The row at $k$ is negated. By~\eqref{eq-Qmutation}, for $b=Q(v,k)>0$ the product at $v$ is multiplied by $(\mathsf N_+/(\mathsf N_++\mathsf N_-))^b$, and for $b<0$ it is multiplied by $(\mathsf N_-/(\mathsf N_++\mathsf N_-))^b$. These are exactly the factors in~\eqref{eq-classical-mutation}.
\end{proof}

We now come to the regularity of the principal point. The difficulty is that for $n>2$ most seeds between two triangulations do not come from a triangulation. So the transversality of the flags does not tell us directly that the coordinates to be mutated are different from $-1$. The following theorem computes these coordinates: each of the $\binom{n+1}3$ pivots of a flip is equal to $x_e$, so only one condition per flip remains. The same number of pivots reappears as a factor in Conjecture~\ref{conj:volume}.

\begin{theorem}\label{thm:pivots}
Suppose that the small vertices of $AC$ have a common coordinate $x_e\in\C^*\setminus\{-1\}$, and that the face vertices in $ABC$ and $ACD$ all have coordinate one. Then every pivot of the flip has coordinate $x_e$. At the end, the small vertices of $BD$ have coordinate $x_e^{-1}$, and the face vertices in $ABD$ and $BCD$ have coordinate one. On the sides $AB$ and $CD$, each coordinate is multiplied by $x_e/(1+x_e)$, and on $BC$ and $DA$ by $1+x_e$, once per occurrence.
\end{theorem}

\begin{proof}
We choose four lines with $x_{AC}=x_e$ in~\eqref{eq-chi}, for example with representatives $(1,0),(1,1),(1,1+x_e),(0,1)$, and use~\eqref{eq-vandermonde} with these brackets. We attach to each grid point the minor at the label of its current height. By the calculation in the proof of Proposition~\ref{prop:principal}, the inner row formula of Lemma~\ref{lem:minors-mutation} holds initially.

At the step which exchanges $\mathbf y_{AC}$ and $\mathbf y_{BD}$, the right, left, upper and lower neighbors are $\mathbf y_{AB}$, $\mathbf y_{CD}$, $\mathbf y_{BC}$ and $\mathbf y_{AD}$, respectively, by substitution in~\eqref{eq-mstb}. So the pivot is $x_{AC}$ by~\eqref{eq-ratio-chi}, and the new minor is $\Delta(\mathbf y_{BD})$ by~\eqref{eq-plucker}. This proves the inner row formula at the next step and completes the induction. On the final surface, the same calculation in the cyclic order $B,C,D,A$ gives $x_e^{-1}$ on $BD$ and one inside the faces.

A side vertex can be affected only when the inner vertex one step inwards is mutated. The height of the latter changes exactly once, since $\mathsf h_+-\mathsf h_-=1$ on that column. The entry from the side vertex to the pivot is $1$ for $AB,CD$ and $-1$ for $BC,DA$. So~\eqref{eq-classical-mutation} gives the stated factors, including their product for identified sides.
\end{proof}

\begin{corollary}\label{cor:regular}
The principal image of any rank-two framed local system which belongs to every triangulation chart is regular along every sweep. In particular, this holds for $\gamma_n(\varphi)$, and each fixed finite sweep stays regular on a neighborhood of this point.
\end{corollary}

\begin{proof}
For a flip, genericity in the two charts makes both diagonals transverse, hence $1+x_{AC}\ne0$ by~\eqref{eq-chi}. The principal coordinates~\eqref{eq-principal-coordinates} and Theorem~\ref{thm:pivots} apply at each flip. Finally, finitely many nonvanishing conditions are open.
\end{proof}

\subsection{Transport of the puncture monomials}\label{subsec-monomials}

The same grid allows us to follow individual integral exponents. This keeps track of the puncture weights, including their choice of roots.

\begin{proposition}\label{prop:monomials}
For every puncture $\mathsf p$ and $1\le l<n$, we have
\begin{align}\label{eq-monomials}
\Phi^\omega_{\cT\cT'}\bigl(X^{\mathbf a(\cT',\mathsf p,l)}\bigr)=X^{\mathbf a(\cT,\mathsf p,l)} .
\end{align}
\end{proposition}

\begin{proof}
At a mutation, an exponent $\mathbf a$ in the integral radical transforms to an exponent $\mathbf a'$ in the new radical by
\begin{align}\label{eq-radical-mutation}
a'_v=a_v\ (v\neq k),\qquad a'_k=-a_k+\sum_v[Q(v,k)]_+a_v .
\end{align}
Indeed, the monomial part of~\eqref{eq-quantum-mutation} takes $\mathbf a'$ to $\mathbf a$ by its change of basis, and the remaining factor equals one, since $\mathbf a$ pairs trivially with $\mathbf e_k$. So the identity is exact for Weyl monomials.

On the grid, we give the current label $\mathbf n$ the value $\sum_{\mathsf i\mapsto \mathsf p}\mathbf 1_{\{\mathbf n_{\mathsf i}=n-l\}}$, where $\mathsf i$ runs over the corners which project to $\mathsf p$. By~\eqref{eq-apt}, this is the initial exponent, where either incident face is counted only once at a side. At the pivot, the positive entries in the column come from $\mathbf y_{AB}$ and $\mathbf y_{CD}$. For any function $f$ of one coordinate $\mathbf n_{\mathsf i}$, we have
\[
f((\mathbf y_{AC})_{\mathsf i})+f((\mathbf y_{BD})_{\mathsf i})=f((\mathbf y_{AB})_{\mathsf i})+f((\mathbf y_{CD})_{\mathsf i}),
\]
since both sides are $f(\mathbf y_{\mathsf i})+f(\mathbf y_{\mathsf i}+1)$. Applying this to the indicator for each corner proves exactly the update~\eqref{eq-radical-mutation} from $\mathbf y_{AC}$ to $\mathbf y_{BD}$. Identified sides have equal values, and their column entries add with the same sign. The initial vector lies in the radical by Proposition~\ref{prop:integral-radical}. So induction gives the identity for a flip, and hence for every sweep.
\end{proof}

\subsection{Representations at roots of unity}\label{subsec-rootsofunity}

From now on, we assume that $\homega$ has order $N$ with $\gcd(N,2n)=1$, so that $\omega$ and $\omega^2$ have order $N$ as well. A representation has \textbf{classical shadow} $x$ if each $X_i^N$ acts by $x_iI$. We first treat a single mutation.

\begin{proposition}\label{prop:single-mutation}
Let the exchange matrix be integral. If $\varrho$ is irreducible with shadow $x$ and $x_k\ne-1$, then $\varrho\circ\nu^\omega_k$ is well defined on the new torus, it is irreducible, and it has shadow $\nu_k(x)$. Mutation back recovers $\varrho$. No coprimality condition on individual matrix entries is needed.
\end{proposition}

\begin{proof}
For any integer $j$, we have
\begin{align}\label{eq-cyclic-product}
\prod_{l=0}^{N-1}(1+\omega^{2l+j}X_k)=1+X_k^N,
\end{align}
since $N$ is odd. The central element on the right acts by $(1+x_k)I$. So its localization admits $\varrho$, and it contains all the factors of~\eqref{eq-quantum-mutation} and their inverses.

For $i\neq k$, put $b=Q(k,i)$ and $Y=[X_iX_k^{[-b]_+}]$. As $X_kY=\omega^{2b}YX_k$, we obtain
\[
\nu^\omega_k(X'_i)^N=Y^N\prod_{l=0}^{N-1}\Psi^\omega(\omega^{2bl}X_k,b).
\]
When $b\ne0$, put $\epsilon=\sgn b$. The product equals
\[
\prod_{l=0}^{N-1}\prod_{r=1}^{|b|}\bigl(1+\omega^{\epsilon(2(r+|b|l)-1)}X_k\bigr)^\epsilon=(1+X_k^N)^b,
\]
since $r+|b|l$ runs through $1,\dots,|b|N$. The formula also holds for $b=0$. By Weyl ordering, $Y^N=X_i^NX_k^{N[-b]_+}$, which proves~\eqref{eq-classical-mutation} on shadows. At $k$ the shadow is $x_k^{-1}$.

The reverse localization is allowed, since $1+X_k^{-N}$ is also a unit in the first localization, and the two maps are inverse there by the rational mutation identity. An invariant subspace for the new generators is invariant under the inverse change, since the localized central denominators act by nonzero scalars. This proves irreducibility.
\end{proof}

A sequence of mutations is a composition of maps between division algebras, and the division algebra of fractions of a quantum torus has no nonzero finite-dimensional representation over $\C$. So we cannot simply compose a representation with~\eqref{eq-sweep}. The following theorem solves this problem: along a regular sweep, the only denominators which occur are central elements that act by nonzero scalars. It is the technical basis for the definition of the intertwiner in \S\ref{sec-invariants}, and it extends the corresponding argument of~\cite{BL} to the mutations inside a flip.

\begin{theorem}\label{thm:transport}
Let $\varrho_\cT$ be irreducible with shadow $x$ and puncture weights $s$, and let $\mathfrak n$ be the kernel of its central character. Suppose that a sweep from $\cT$ to $\cT'$ is regular at $x$. Then
\begin{align}\label{eq-localization}
\Phi^\omega_{\cT\cT'}\bigl(\cX^\omega(\fS,\cT')\bigr)\subseteq\cX^\omega(\fS,\cT)_{\mathfrak n},
\end{align}
where we invert the central elements outside $\mathfrak n$. Composition with the extension of $\varrho_\cT$ gives the irreducible representation with the final shadow and the same weights $s$, up to isomorphism. The resulting map on the given representation space is independent of the regular sweep.
\end{theorem}

\begin{proof}
Suppose that the pullback through the first $j$ steps takes the current torus into $\cX^\omega(\fS,\cT)_{\mathfrak n}$, and that the extended representation on these images agrees with the successive mutations. For the next pivot $k$, the image of $1+X_k^N$ is central in the initial division algebra, since the pullback is an isomorphism of division algebras. It lies in $Z(\cX^\omega(\fS,\cT))_{\mathfrak n}$, where $Z(\cdot)$ denotes the center, because an element $a/z$ of $\cX^\omega(\fS,\cT)_{\mathfrak n}$ which commutes with $\cX^\omega(\fS,\cT)$ has $a\in Z(\cX^\omega(\fS,\cT))$. Its scalar in the representation is one plus the current pivot, hence it is nonzero. So it is a unit of this local center. By~\eqref{eq-cyclic-product}, the next step takes place in the same localization, and uniqueness of the extension gives the asserted agreement. This proves the induction, which starts with the identity map.

By Proposition~\ref{prop:single-mutation}, the successive mutations are irreducible and give the desired shadow. Proposition~\ref{prop:monomials} fixes the weights, and Corollary~\ref{cor:weights} identifies the representation. Independence of the sweep follows from~\eqref{eq-sweep}, since all evaluations take place on the same localization.
\end{proof}

In particular, the representations agree on the polynomial core, which is the intersection of the images of the triangulation algebras in one fixed division algebra. For the intertwiner in the next section, we use the stronger localization assertion~\eqref{eq-localization}.

\section{Quantum higher Teichm\"uller invariants}\label{sec-invariants}

In this section we define the quantum higher Teichm\"uller invariants (QHTI), and we state the rigidity problem for them. In \S\ref{subsec-admissible} we define the admissible data, and in \S\ref{subsec-intertwiner} we define the QHTI $\tau^\omega_n(\varphi;\gamma,\cC,s)$ of a pseudo-Anosov diffeomorphism and prove that it is well defined. In \S\ref{subsec-canonical} we describe the canonical datum of the complete hyperbolic structure and its deformations. In \S\ref{subsec-volume} we state a volume conjecture, and in \S\ref{subsec-indexing} we fix the indexing of the puncture weights for the rest of the paper. We then turn to links. In \S\ref{subsec-branch} we recall fibered links and their page slopes, and in \S\ref{subsec-local-parametrization} we parametrize the framed local systems near the complete structure. In \S\ref{subsec-htqi-link} we define the QHTI $T^L_{n,p}$ of a fibered hyperbolic link. In \S\ref{sec-torsion}, we will show that the QHTI $T^L_{n,p}$ of fibered hyperbolic links are rigid (Theorem~\ref{thm:separation}); the proof uses the results of \S\ref{sec-spectrum} and \S\ref{sec-fixed-rank}.

Let $\varphi$ be as in \S\ref{subsec-principal}. We fix a primitive $N$-th root of unity $\omega$ with $\gcd(N,2n)=1$. In the notation of the balanced algebra, we may take $\homega=\omega^b$ with $bn^2\equiv1\bmod N$. The construction only uses $\omega$.

\subsection{Admissible data}\label{subsec-admissible}

For a framed local system $\gamma$, let $\mathrm{Tri}_\gamma$ be the graph whose vertices are the ideal triangulations $\cT$ for which the Fock--Goncharov coordinates of $\gamma$ exist, that is, $\gamma\in\mathfrak U_\cT$, and where an edge is a flip which is regular at $\gamma$ (Definition~\ref{def:regular}). This condition is symmetric, since the pivots for the inverse changes are the reciprocals in reverse order. If $\gamma$ is fixed by $\varphi$, relabeling gives an action of $\varphi$ on $\mathrm{Tri}_\gamma$.

\begin{definition}\label{def:admissible}
An \textbf{admissible datum} for $\varphi$ consists of a framed point $\gamma$ fixed by $\varphi$, a $\varphi$-invariant connected component $\cC$ of $\mathrm{Tri}_\gamma$, and numbers $s=(s(\mathsf p,l))_{\mathsf p\in\cP,\,1\le l<n}$ with
\begin{align}\label{eq-admissible-weights}
s(\varphi(\mathsf p),l)=s(\mathsf p,l),\qquad s(\mathsf p,l)^N=x_\cT(\gamma)^{\mathbf a(\cT,\mathsf p,l)}\quad(\cT\in\cC).
\end{align}
\end{definition}

By Proposition~\ref{prop:monomials} at $\omega=1$, the right-hand side of the second condition is independent of $\cT$ in $\cC$, and it is constant on a puncture orbit. So one may choose the roots independently on orbit representatives. To find an invariant component, it suffices to find one regular sweep from some $\cT$ to $\varphi\cT$.

\subsection{The intertwiner}\label{subsec-intertwiner}

Let $\varphi^*_\cT$ be the isomorphism which takes $X_{\varphi(v)}$ to $X_v$. The formulas for mutation give
\begin{align}\label{eq-equivariance}
\varphi^*_\cT\,\Phi^\omega_{\varphi\cT,\varphi\cT'}=\Phi^\omega_{\cT,\cT'}\,\varphi^*_{\cT'} .
\end{align}
We choose $\cT\in\cC$, and let $\varrho_\cT$ be the irreducible representation on a vector space $\mathbb V$ given by the shadow $x_\cT(\gamma)$ and the weights $s$. By Theorem~\ref{thm:transport} and the invariance of the datum, the pullback by the sweep and the pullback by relabeling have the same central character. By Corollary~\ref{cor:weights}, they are isomorphic. We choose $\Lambda=\Lambda^\omega_{\varphi;\gamma,\cC,s}\in{\rm SL}(\mathbb V)$ satisfying
\begin{align}\label{eq-intertwiner}
\varrho_\cT\circ\Phi^\omega_{\cT,\varphi\cT}(Y)=\Lambda\,\varrho_\cT(\varphi^*_\cT Y)\,\Lambda^{-1}\qquad(Y\in\cX^\omega(\fS,\varphi\cT)).
\end{align}

The intertwiner $\Lambda$ depends on the triangulation $\cT$, on the realization of $\varrho_\cT$, and on the regular sweep from $\cT$ to $\varphi\cT$. The next theorem, which is Theorem~\ref{thm:intro-invariant} of the introduction, shows that these choices only affect $\Lambda$ by conjugation and by a root of unity. So the modulus of its trace is an invariant of the admissible datum. We call it the \textbf{quantum higher Teichm\"uller invariant}, or \textbf{QHTI}, of $\varphi$ for the datum $(\gamma,\cC,s)$.

\begin{theorem}\label{thm:invariant}
The conjugacy class of $\Lambda$, up to a $D_N$-th root of unity, is independent of the realization of the irreducible representation, of the triangulation in $\cC$, and of the regular sweep. In particular,
\begin{align}\label{eq-tau}
\tau^\omega_n(\varphi;\gamma,\cC,s)=|\tr\Lambda|
\end{align}
is well defined. Both invariants are natural under orientation-preserving changes of marking of the surface.
\end{theorem}

\begin{proof}
Schur's lemma gives uniqueness up to a scalar, whose $D_N$-th power is one since $\dim \mathbb V=D_N$ and $\det\Lambda=1$. Replacing the representation by an isomorphic one conjugates the intertwiner. Theorem~\ref{thm:transport} removes the choice of the regular sweep.

For $\cT'\in\cC$, we take $\varrho_{\cT'}=\varrho_\cT\Phi^\omega_{\cT,\cT'}$. We write $\Ad(\Lambda)$ for the conjugation $Y\mapsto\Lambda Y\Lambda^{-1}$. There are two regular paths from $\cT$ to $\varphi\cT'$, one through $\cT'$ and one through $\varphi\cT$. For the second path, after reaching $\varphi\cT$ we take the $\varphi$-image of the path from $\cT$ to $\cT'$. Thus
\begin{align*}
\varrho_{\cT'}\Phi^\omega_{\cT',\varphi\cT'}&=\varrho_\cT\Phi^\omega_{\cT,\varphi\cT}\Phi^\omega_{\varphi\cT,\varphi\cT'}\\
&=\Ad(\Lambda)\,\varrho_\cT\varphi^*_\cT\Phi^\omega_{\varphi\cT,\varphi\cT'}\\
&=\Ad(\Lambda)\,\varrho_{\cT'}\varphi^*_{\cT'} .
\end{align*}
The second equality extends~\eqref{eq-intertwiner} to the required localizations by inverting units, and the third one uses~\eqref{eq-equivariance}. Hence the same $\Lambda$ works at $\cT'$. A change of marking transports the datum and relabels both sides of~\eqref{eq-intertwiner} by the same isomorphism, which proves naturality.
\end{proof}

\subsection{The canonical datum and its deformations}\label{subsec-canonical}

For $\gamma_n(\varphi)$, the whole flip graph is regular by Corollary~\ref{cor:regular}, and it is connected~\cite[\S3.4]{KW2}. All the puncture monomials have value one by Proposition~\ref{prop:principal}, so we take every weight to be one. We denote the corresponding invariant by $\tau^\omega_n(\varphi)$. The same construction works after applying a field embedding to algebraic representatives of the complete holonomy and of the flags, since the nonvanishing conditions in every finite sweep are preserved by the embedding. Algebraicity follows from the isolated character obtained by fixing the peripheral traces in~\cite{MP}.

There are many other admissible data. A framed representation of $\pi_1(M_\varphi)$ includes a flag fixed by each cusp group, chosen equivariantly, and its restriction to the fiber is a fixed framed point. Conversely, a fixed point represented by $(\rho,\xi)$ gives a matrix $\mathsf A\in{\rm PGL}_n(\C)$ with
\[
\mathsf A\rho(\mathsf g)\mathsf A^{-1}=\rho(\varphi_*\mathsf g),\qquad\mathsf A\xi(\widetilde{\mathsf p})=\xi(\widetilde\varphi\,\widetilde{\mathsf p}).
\]
Sending the stable letter to $\mathsf A$ extends the framed system. Two choices of $\mathsf A$ differ on the right by an element of the stabilizer of $(\rho,\xi)$. In particular, the extension is unique when this stabilizer is trivial.

\begin{proposition}\label{prop:deformations}
Let $c_\varphi$ be the number of orbits of $\varphi$ on the punctures. Near the canonical datum, one can prescribe independently the $n-1$ ordered eigenvalue ratios of a peripheral loop of the page in each orbit. This gives a family of admissible data of dimension $c_\varphi(n-1)$. For $n\ge3$, the generic underlying representation of the fiber does not factor through an algebraic homomorphism ${\rm PGL}_2(\C)\to{\rm PGL}_n(\C)$.
\end{proposition}

\begin{proof}
We lift the complete holonomy to ${\rm SL}_2(\C)$~\cite{Cul} and take its $(n-1)$-st symmetric power. At each cusp, we use the loop about the corresponding puncture of the page, which is a nontrivial peripheral element. By~\cite[Thm.~1.1]{MP}, the first $n-1$ characteristic coefficients on each of these loops, taken together, are local coordinates on the character variety. Given nearby ratios, we choose the unique nearby ordered eigenvalues with determinant one and the specified limiting scalar. Their characteristic coefficients determine a nearby character. We work in a local slice at the irreducible representation, as described in \S\ref{subsec-local-parametrization}.

Each peripheral matrix $\mathsf B$ in question is cyclic at the complete point and remains so nearby. For its ordered eigenvalues $\beta_{ib}$ at the $i$-th cusp, we take the flag with the subspaces
\begin{align}\label{eq-cusp-flag}
\ker\prod_{b=1}^a(\mathsf B-\beta_{ib}I),\qquad1\le a<n .
\end{align}
By cyclicity, they have dimension $a$ even when eigenvalues coincide. They vary holomorphically, and they are invariant under all matrices commuting with $\mathsf B$. So they give cusp flags. After restriction to the fiber, the prescribed ratios are read on the flag quotients, and they distinguish the parameters. A fixed finite sweep to the monodromy image stays regular near the complete point. If we orient the peripheral loops as the boundary of the page, then the puncture monomials take the prescribed ratios as values, by Lemma~\ref{lem:monomial-values} below, whose proof does not use this proposition. So taking roots close to one gives the required data.

The fiber group is non-elementary at the complete point, hence Zariski dense in ${\rm PSL}_2(\C)$. Its principal image is irreducible, and irreducibility persists nearby. An algebraic factorization as in the statement would then be irreducible. Pulling back to ${\rm SL}_2$ gives the projectivization of the unique irreducible representation of dimension $n$. In particular, the unordered eigenvalues on every peripheral loop would, up to a common scalar, have the form $(y^{n-1},y^{n-3},\dots,y^{1-n})$. At any one cusp, this condition defines a finite union of curves, which is a proper subset for $n\ge3$.
\end{proof}

\subsection{The volume conjecture}\label{subsec-volume}

For a fixed rank, the principal representation multiplies the hyperbolic volume by $\binom{n+1}3$~\cite{GTZ}. The same number counts the mutations over a single flip. By Theorem~\ref{thm:pivots}, at the principal point all of them have the rank-two edge coordinate as pivot. This motivates the following extension of the rank-two conjecture of~\cite{BWY,BWY2}.

\begin{conjecture}\label{conj:volume}
For $\omega_N=\exp(2\pi\mathrm i/N)$ and the canonical datum, we have
\[
\lim_{\substack{N\to\infty\\\gcd(N,2n)=1}}\frac{\log\tau^{\omega_N}_n(\varphi)}N=\frac1{4\pi}\binom{n+1}3\Vol(M_\varphi).
\]
\end{conjecture}

We do not use any asymptotic estimate of the trace in this paper. The proof of Theorem~\ref{thmQuantum} compares exact identities at prime orders, and varies the peripheral weights.

\subsection{Indexing the puncture weights}\label{subsec-indexing}

From now on, we take $\fS=\fS_{g,c}$ with punctures $\mathsf p_1,\dots,\mathsf p_c$. Let $p$ be a prime not dividing $2n$, and put $\omega=\exp(2\pi\mathrm i/p)$. The number of small vertices and the half rank $h_Q=\frac12\rank Q$ are
\begin{align}\label{eq-halfrank}
|V|=(2g-2+c)(n^2-1),\qquad h_Q=(g-1)(n^2-1)+\tfrac c2n(n-1).
\end{align}
We use the vectors
\begin{align}\label{eq-dia}
\mathbf d_{ia}=\mathbf a(\cT,\mathsf p_i,n-a),\qquad1\le i\le c,\ 1\le a<n,
\end{align}
from~\eqref{eq-apt}. Thus $\mathbf d_{ia}(v)$ counts the corners representing $\mathsf p_i$ whose barycentric entry is $a$, where an edge is read in either face only once. We put $z_{ia}=x^{\mathbf d_{ia}}$ and $s_{ia}=s(\mathsf p_i,n-a)$. For $s_{ia}^p=z_{ia}$, Corollary~\ref{cor:weights} gives a unique irreducible representation $\varrho_\cT$, up to isomorphism, with
\begin{align}\label{eq-piT}
\varrho_\cT(X_v^p)=x_vI,\qquad\varrho_\cT(X^{\mathbf d_{ia}})=s_{ia}I,\qquad\dim\varrho_\cT=p^{h_Q} .
\end{align}
By Proposition~\ref{prop:integral-radical}, the span of all $\mathbf d_{ia}$ has index $n$ in the integral radical. This is a single index for the whole connected surface. We spell out the resulting central specialization in \S\ref{subsec-specialization}.

\begin{example}[The once-punctured torus]\label{ex:torus}
For $g=c=1$ and $n=2$, we suppress the cusp index. A cyclic numbering of the three edges gives
\[
Q=\begin{pmatrix}0&2&-2\\-2&0&2\\2&-2&0\end{pmatrix},\qquad\mathbf d_1=(2,2,2),\qquad z_1=(x_1x_2x_3)^2 .
\]
Here $h_Q=1$, and the representation has dimension $p$. The primitive radical vector is $(1,1,1)$. The scalar on its monomial has square $s_1$ and $p$-th power $x_1x_2x_3$, which determine it uniquely. The entries of size two come from the identification of opposite sides of the lifted quadrilateral. Both features enter the recovery argument in \S\ref{sec-fixed-rank}.
\end{example}

\subsection{Fibered links and their pages}\label{subsec-branch}

Let $L=L_1\cup\dots\cup L_c$ be a hyperbolic link in $S^3$. It is called \textbf{fibered} if its exterior $M_L$ is a fiber bundle over the circle whose fibers, called \textbf{compact pages}, are connected surfaces bounded by $L$, with exactly one boundary circle on each boundary torus of $M_L$. Here ``bounded by $L$'' means that the fiber becomes a surface with boundary $L$ when we extend it to $L$. We fix such a fibration with oriented pages, and we orient $L$ as the boundary of a page. The interior $\fS$ of a page is a surface with $c$ punctures, one for each component of $L$, and $S^3\setminus L$ is the mapping torus $M_\varphi$ of the monodromy $\varphi\colon\fS\to\fS$, which fixes every puncture and which we may take to be pseudo-Anosov~\cite{Thu,Ota}. So the construction of \S\ref{subsec-intertwiner} applies to $(\fS,\varphi)$.

\begin{figure}[h]
\centering
\includegraphics{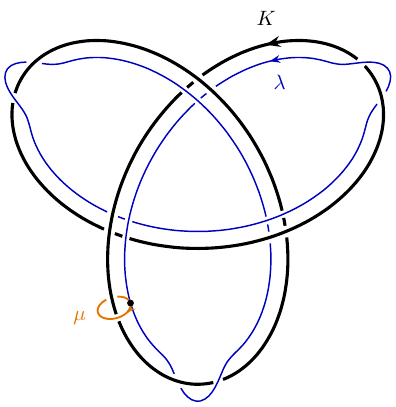}
\caption{The positive meridian $\mu$ and the preferred longitude $\lambda$ of the right-handed trefoil $K$. They meet once on the boundary torus, at the marked point. The three crossings of $K$ contribute $3$ to $\lk(\lambda,K)$, and the three full twists of $\lambda$ around $K$ contribute $-3$, so $\lk(\lambda,K)=0$. For a knot, the page slope is $\beta=\lambda$.}\label{fig:trefoil}
\end{figure}

For $1\le i\le c$, let $\mu_i$ be the \textbf{positive meridian} of $L_i$. This is the simple closed curve on the $i$-th boundary torus which bounds a disk in the removed neighborhood of $L_i$ and is oriented such that $\lk(\mu_i,L_i)=1$. As in the introduction, $\lk(\cdot,\cdot)$ denotes the linking number of two disjoint oriented closed curves in $S^3$. Let $\lambda_i$ be the \textbf{preferred longitude} of $L_i$. This is the curve on the same torus which is parallel to $L_i$ and satisfies $\lk(\lambda_i,L_i)=0$. The curves $\mu_i$ and $\lambda_i$ are determined by $L$ up to isotopy, and their classes form a basis of the first homology of the $i$-th boundary torus; see Figure~\ref{fig:trefoil}. The oriented boundary circle $\beta_i$ of the page on the $i$-th boundary torus is called the $i$-th \textbf{page slope}. In the basis $(\mu_i,\lambda_i)$ it is given by
\begin{align}\label{eq-page-slope}
\beta_i=\lambda_i-\lk_i\mu_i,\qquad \lk_i=\sum_{j\ne i}\lk(L_i,L_j) .
\end{align}
This formula is well known; see~\cite[Prop.~4.1]{AQ} and~\cite[\S3.4]{San}. For completeness, we recall the proof. We use the \textbf{fibration class}, which is the homomorphism $H_1(M_L;\Z)\to\Z$ induced by the bundle projection $M_L\to S^1$. It counts the signed intersections of a closed curve with a page. Each $\mu_i$ meets a page once and positively, so its value on every $\mu_i$ is one. Since $\lambda_i=\sum_{j\neq i}\lk(L_i,L_j)\mu_j$ in $H_1(M_L;\Z)$, its value on $\lambda_i$ is $\lk_i$. The curve $\beta_i$ lies in a page, so the value on $\beta_i$ is zero. Moreover, $\beta_i$ is parallel to $L_i$, so it differs from $\lambda_i$ by a multiple of $\mu_i$. This gives~\eqref{eq-page-slope}.

The fibration class is determined by its values on the meridians. Its kernel is the fiber group, and the outer action of a positive generator, together with the oriented peripheral classes, determines the marked page data up to an orientation-preserving change of marking, by the Dehn--Nielsen--Baer theorem. We use the same convention for the stable letter for both links which we compare. At each cusp, $\mu_i$ has bundle degree one. We may equally use another transverse curve of degree one when we make local calculations with the fixed fibration.

\subsection{The framed geometric branch}\label{subsec-local-parametrization}

The canonical datum of \S\ref{subsec-canonical} is a single point. To see derivatives, we need a whole neighborhood of it, with explicit parameters at every cusp. We now construct it for a fibered link.

We first relate the fundamental groups of the page and of the link exterior. The inclusion $\fS\subset S^3\setminus L$ induces a homomorphism $\pi_1(\fS)\to\pi_1(S^3\setminus L)=\pi_1(M_L)$. For an arbitrary surface in $S^3\setminus L$, such a homomorphism need not be injective. But here $\fS$ is the fiber of the bundle $S^3\setminus L\to S^1$. Since $\pi_2(S^1)=0$ and $\fS$ is connected, the long exact sequence of homotopy groups gives the exact sequence
\[
1\longrightarrow\pi_1(\fS)\longrightarrow\pi_1(M_L)\longrightarrow\pi_1(S^1)=\Z\longrightarrow1 .
\]
So the homomorphism $\pi_1(\fS)\to\pi_1(M_L)$ is injective, and we regard $\pi_1(\fS)$ as a normal subgroup of $\pi_1(M_L)$. By the restriction of a representation of $\pi_1(M_L)$ to $\pi_1(\fS)$ we mean its composition with this homomorphism.

We compose the complete holonomy $\pi_1(M_L)\to{\rm PSL}_2(\C)$ with the principal homomorphism ${\rm PSL}_2(\C)\to{\rm PGL}_n(\C)$ given by $\Sym^{n-1}\C^2\cong\C^n$; see \S\ref{subsec-principal}. The parabolic fixed point at each cusp gives an invariant flag in $\C^n$, and the composition with $\pi_1(\fS)\to\pi_1(M_L)$ gives the $\varphi$-invariant framed local system $\gamma_n(\varphi)$ of~\eqref{eq-gamma-n}. We consider the representations $\rho\colon\pi_1(M_L)\to{\rm PGL}_n(\C)$ which are close to this composition, together with a flag
\[
0=\mathsf{Fl}_{i0}\subset\mathsf{Fl}_{i1}\subset\dots\subset\mathsf{Fl}_{in}=\C^n
\]
at each boundary torus, $1\le i\le c$, which is invariant under $\rho$ and close to the given one. Up to conjugation, these pairs form a family, which we call the \textbf{framed geometric branch}. For each pair, the composition
\[
\pi_1(\fS)\longrightarrow\pi_1(M_L)\stackrel{\rho}{\longrightarrow}{\rm PGL}_n(\C)
\]
is a representation of $\pi_1(\fS)$. A loop around the $i$-th puncture is conjugate in $\pi_1(M_L)$ into the fundamental group of the $i$-th boundary torus, so it preserves the corresponding flag. Hence this composition, together with the flags, is a framed local system on $\fS$. It is $\varphi$-invariant, since $M_L$ is the mapping torus of $\varphi$.

For a pair in this family, let $\beta_{i1},\dots,\beta_{in}$ be the eigenvalues of a matrix representing $\rho(\beta_i)$, in the order given by the $i$-th flag, and define $\mu_{i1},\dots,\mu_{in}$ in the same way for the meridian $\mu_i$. In other words, the two matrices preserve the flag, and they act on the line $\mathsf{Fl}_{ia}/\mathsf{Fl}_{i,a-1}$ by the scalars $\beta_{ia}$ and $\mu_{ia}$; see also~\eqref{eq-Eij}. We put
\begin{align}\label{eq-UV}
U_{ia}=\log(\beta_{ia}/\beta_{i,a+1}),\qquad W_{L,n}(U)_{ia}=\log(\mu_{ia}/\mu_{i,a+1}),\qquad 1\le i\le c,\ 1\le a<n,
\end{align}
which does not depend on the choice of the matrices. We choose the branch of the logarithm with $\log1=0$. At the complete structure, both matrices are unipotent up to a scalar, so all these logarithms are zero there, and they are close to zero nearby. We put
\[
U_i=(U_{i1},\dots,U_{i,n-1})\in\C^{n-1},\qquad U=(U_1,\dots,U_c)\in\C^{c(n-1)},
\]
where the block $U_i$ belongs to the $i$-th puncture. By Lemma~\ref{lem:local-parametrization}, $U$ is a coordinate on the framed geometric branch: for every small $U$ there is exactly one pair in this family with these eigenvalue quotients. We denote the framed local system on $\fS$ which we obtain from this pair by $\gamma(U)$. It is $\varphi$-invariant, and $\gamma(0)=\gamma_n(\varphi)$. The notation $W_{L,n}(U)$ is justified in the same way, since the eigenvalue quotients of the meridians are functions of $U$.

Let $p$ be a prime not dividing $2n$, and let $x$ denote the coordinates of $\gamma(U)$ in the triangulation $\cT$. The following lemma computes the puncture monomials $z_{ia}=x^{\mathbf d_{ia}}$ of \S\ref{subsec-indexing}. It holds for every framed local system on $\fS$, and not only for $\gamma(U)$.

\begin{lemma}[Values of the puncture monomials]\label{lem:monomial-values}
Let $\gamma$ be a framed local system on $\fS$ which has coordinates $x$ in an ideal triangulation $\cT$. For $1\le i\le c$, let $\beta_{i1},\dots,\beta_{in}$ be the eigenvalues of a matrix representing the holonomy of $\beta_i$, in the order given by the flag at the $i$-th puncture. Then
\begin{align}\label{eq-monomial-values}
x^{\mathbf d_{ia}}=\frac{\beta_{ia}}{\beta_{i,a+1}}\qquad(1\le i\le c,\ 1\le a<n).
\end{align}
\end{lemma}

\begin{proof}
We lift $\cT$ to the universal cover of $\fS$, and we fix a lift $A$ of the $i$-th puncture. Let $B_k$, $k\in\Z$, be the vertices which are joined to $A$ by an edge, in counterclockwise order around $A$. So the triangles at $A$ are $AB_kB_{k+1}$, with counterclockwise vertices. Let $\rho$ be the holonomy of $\gamma$. The framing gives a flag at each of these vertices, and these flags are $\rho$-equivariant. For each flag we choose a basis of $\C^n$ whose first $j$ vectors span the $j$-dimensional subspace, for all $j$. For $j_0+j_1+j_2=n$, let $\Delta^{k}_{j_0,j_1,j_2}$ be the determinant of the first $j_0$, $j_1$ and $j_2$ vectors of the bases at $A$, $B_k$ and $B_{k+1}$, in this order. All these determinants are nonzero, since $\gamma$ has coordinates in $\cT$.

Fix $a$. For $k\in\Z$, $b\ge1$ and $b'\ge0$ with $b+b'=n-a$, we put
\begin{align}\label{eq-fan-ratio}
\mathsf P_{k,b}=\frac{\Delta^k_{a,b,b'}\,\Delta^k_{a,b-1,b'+1}}{\Delta^k_{a+1,b-1,b'}\,\Delta^k_{a-1,b,b'+1}} .
\end{align}
Each of the first $b$ vectors at $B_k$ and each of the first $b'+1$ vectors at $B_{k+1}$ occurs equally often in the numerator and in the denominator. So $\mathsf P_{k,b}$ does not depend on the bases at $B_k$ and $B_{k+1}$. It also does not change if we apply the same matrix to all three bases.

\emph{Step 1: turning around $A$.} We use the formula $x_v=\prod_{v'}\Delta(v')^{Q(v,v')}$ for the coordinates~\cite{FG,GS2}, as in the proof of Proposition~\ref{prop:principal}. The cyclic order of the flags in the determinants does not matter here, since the signs cancel in each product. First, let $b\ge2$. Then $v=(a,b-1,b'+1)$ is an interior vertex of the triangle $AB_kB_{k+1}$, and~\eqref{eq-fan-ratio} gives
\[
\frac{\mathsf P_{k,b-1}}{\mathsf P_{k,b}}=\frac{\Delta^k_{a-1,b,b'+1}\,\Delta^k_{a,b-2,b'+2}\,\Delta^k_{a+1,b-1,b'}}{\Delta^k_{a+1,b-2,b'+1}\,\Delta^k_{a,b,b'}\,\Delta^k_{a-1,b-1,b'+2}}=\prod_{r=1}^3\frac{\Delta^k(v+\vec d_r)}{\Delta^k(v-\vec d_r)}=x_v .
\]
Next, we pass from the last ratio $\mathsf P_{k,1}$ in the triangle $AB_kB_{k+1}$ to the first ratio $\mathsf P_{k+1,n-a}$ in the triangle $AB_{k+1}B_{k+2}$. The determinants which only use the flags at $A$ and $B_{k+1}$ are the same in both triangles, so they cancel, and we get
\[
\frac{\mathsf P_{k+1,n-a}}{\mathsf P_{k,1}}=\frac{\Delta^{k+1}_{a,n-a-1,1}\,\Delta^k_{a-1,1,n-a}}{\Delta^k_{a,1,n-a-1}\,\Delta^{k+1}_{a-1,n-a,1}}=x_v,
\]
where $v$ is the small vertex on the edge $AB_{k+1}$ with barycentric coordinate $a$ at $A$. The last equality is the formula for the coordinate of an edge vertex in the quadrilateral with the vertices $A,B_k,B_{k+1},B_{k+2}$.

Let $\mathsf g\in\pi_1(\fS)$ be the generator of the stabilizer of $A$ which turns counterclockwise around $A$. Then $\mathsf gB_k=B_{k+m}$ for all $k$, where $m$ is the number of the corners of the triangles of $\cT$ at the $i$-th puncture. If we pass from $\mathsf P_{0,n-a}$ to $\mathsf P_{m,n-a}$, then we meet every corner and every end of an edge at the $i$-th puncture exactly once, and there we meet the small vertices with barycentric coordinate $a$. By the definition of $\mathbf d_{ia}$ in~\eqref{eq-dia}, each small vertex $v$ of $\cT$ is met exactly $\mathbf d_{ia}(v)$ times. Hence
\begin{align}\label{eq-full-turn}
\mathsf P_{m,n-a}=x^{\mathbf d_{ia}}\,\mathsf P_{0,n-a}.
\end{align}

\emph{Step 2: the holonomy.} The page lies on the left of its oriented boundary $\beta_i$, so $\beta_i$ turns clockwise around the puncture. Therefore a matrix $\mathsf B$ representing $\rho(\mathsf g^{-1})$ represents the holonomy of $\beta_i$. It preserves the flag at $A$, and its eigenvalues in the order of this flag are $\beta_{i1},\dots,\beta_{in}$. By equivariance, $\mathsf B^{-1}$ takes the flags at $B_0$ and $B_1$ to the flags at $B_m$ and $B_{m+1}$. So we may compute $\mathsf P_{m,n-a}$ with the images under $\mathsf B^{-1}$ of the bases at $B_0$ and $B_1$, and with the chosen basis at $A$. We apply $\mathsf B$ to all three bases. Thus $\mathsf P_{m,n-a}$ is obtained from $\mathsf P_{0,n-a}$ if we replace the basis at $A$ by its image under $\mathsf B$. This multiplies a determinant which contains the first $j$ vectors at $A$ by $\beta_{i1}\cdots\beta_{ij}$. By~\eqref{eq-fan-ratio}, we obtain
\[
\frac{\mathsf P_{m,n-a}}{\mathsf P_{0,n-a}}=\frac{(\beta_{i1}\cdots\beta_{ia})^2}{(\beta_{i1}\cdots\beta_{i,a+1})(\beta_{i1}\cdots\beta_{i,a-1})}=\frac{\beta_{ia}}{\beta_{i,a+1}} .
\]
Together with~\eqref{eq-full-turn}, this proves~\eqref{eq-monomial-values}.
\end{proof}

For $\gamma=\gamma(U)$, we have $\beta_{ia}/\beta_{i,a+1}=\exp U_{ia}$ by~\eqref{eq-UV}. So Lemma~\ref{lem:monomial-values} gives the first equation in
\begin{align}\label{eq-zs}
z_{ia}=x^{\mathbf d_{ia}}=\exp U_{ia},\qquad s_{ia}=\exp(U_{ia}/p),
\end{align}
and we take the second equation as the definition of $s_{ia}$. By the calculation of the rank in Proposition~\ref{prop:integral-radical}, the levels of all the $z_{ia}$ locally define the symplectic leaves of the Poisson structure of \S\ref{subsec-framings}. By the \textbf{leaf} through $\gamma(U)$ we mean the common level set of all $z_{ia}$ through $x(U)$.

\begin{lemma}[Local parametrization]\label{lem:local-parametrization}
Near the principal point, the framed moduli space of $\fS$ is smooth of dimension $(2g-2+c)(n^2-1)$, and the Fock--Goncharov chart is locally biholomorphic. A framed fiber system fixed by $\varphi$ is the restriction of a nearby representation of the mapping torus group with peripheral flags, which is unique up to conjugation. For each small $U$, there is a unique nearby fixed point $x(U)$ with $z_{ia}=\exp U_{ia}$. It depends holomorphically on $U$, and so does $W_{L,n}$. The parameters $U_{ia}$ are independent.
\end{lemma}

\begin{proof}
The complete fiber representation is irreducible with trivial projective centralizer. Indeed, its rank-two image is non-elementary and Zariski dense, and the principal representation is irreducible. A projective centralizer would give a character of the connected semisimple group, and hence an ordinary centralizer. Triviality persists nearby, since the finitely many nontrivial central twists of a lift are inequivalent to it at the base point, and equivalence is closed on the irreducible locus.

Before adding flags, the representation space of the free group $\pi_1(\fS)$ is smooth. To handle all boundary words simultaneously, we introduce independent changes of frame $\mathsf M_i\in{\rm PGL}_n(\C)$ and consider the map
\begin{align}\label{eq-boundary-map}
(\rho,(\mathsf M_i))\longmapsto\bigl(\mathsf M_i\rho(\beta_i)\mathsf M_i^{-1}\bigr)_{1\le i\le c}.
\end{align}
It is submersive at the principal point. Here $\Ad$ also denotes the adjoint representation of ${\rm PGL}_n(\C)$ on its Lie algebra, and the local system which it defines. Indeed, on a compact core, the restriction $H^1(\fS;\Ad)\to H^1(\dd\fS;\Ad)$ is surjective, by relative duality and $H^0(\fS;\Ad)=0$, and the $\mathsf M_i$ supply the boundary coboundaries independently. We pull back the product of the smooth incidence varieties of a matrix preserving a flag, each of which is a bundle over a flag variety with Borel fibers. Undoing the frame changes on the flags identifies the pullback with the framed representation space times the frame groups. It follows that the framed space is smooth, with the same dimension as the unframed representation space.

One can take an explicit local slice. We diagonalize a loxodromic fiber element, and order its distinct eigenvalues locally, with a highest weight line first at the principal point. For a suitable second fiber element, all entries of the first column are nonzero. Indeed, up to nonzero factors, this column consists of the monomials of degree $n-1$ in the two entries of a rank-two column, and Zariski density allows both of them to be nonzero. We fix the ratios of these entries to the top entry by diagonal conjugation. This determines the basis projectively and holomorphically, and it gives a local product with the conjugating group. So the framed quotient is smooth, and its dimension is $(2g-2+c)(n^2-1)$, which is the number of seed coordinates by~\eqref{eq-halfrank}. The flag-minor chart of \S\ref{sec-transport} is holomorphic and injective, so it is locally biholomorphic.

The local slice identifies a fixed framed fiber system with a nearby mapping torus representation and its peripheral flags. The unique conjugator implementing $\varphi$ is the image of the bundle time. This also holds over the dual numbers: a fixed tangent vector gives two infinitesimal framed representations with the same slice coordinate, and after applying the complete conjugator their group coordinates in the local product differ by an infinitesimal conjugation, which supplies the required stable letter over the dual numbers. More explicitly, one may lift the generators to ${\rm SL}_n(\C)$ locally. Central twists are discrete, and an implementing matrix solves linear intertwining equations whose solution space is one-dimensional at the base point. Normalizing a nonzero entry gives the local conjugator.

By~\cite[Thm.~1.1]{MP}, the characteristic coefficients on all $\beta_i$ simultaneously are local coordinates on the unframed lifted character variety at the principal point. A local lift exists since the central errors of finitely many relators are locally constant. The condition of determinant one determines the individual eigenvalues near the chosen central value from their ordered ratios. Each lifted boundary matrix $\mathsf B_i$ is cyclic at completeness, hence locally. Its unique invariant flag for this ordering has the subspaces
\begin{align}\label{eq-Eij}
\mathsf{Fl}_{ij}=\ker\prod_{a=1}^j(\mathsf B_i-\beta_{ia}I).
\end{align}
Since the rank is constant, this is a holomorphic flag, even at collisions of eigenvalues, and the commuting meridian preserves it. By Lemma~\ref{lem:monomial-values}, the $z_{ia}$ are the ordered ratios of the eigenvalues of the $\mathsf B_i$. This proves the existence and uniqueness of $x(U)$ and the holomorphic dependence of $W_{L,n}$. The ordered parameters at different cusps are independent.
\end{proof}

\subsection{The QHTI of a fibered link and the rigidity problem}\label{subsec-htqi-link}

A prime $p\nmid2n$ is called \textbf{admissible} for $n$. For such a prime, let $\omega=\exp(2\pi\mathrm i/p)$, and let $s=(s_{ia})$ with $s_{ia}=\exp(U_{ia}/p)$, as in~\eqref{eq-zs}. These are compatible puncture weights for $\gamma(U)$ in the sense of Definition~\ref{def:admissible}, since $\varphi$ fixes every puncture and since, by Lemma~\ref{lem:monomial-values}, $s_{ia}^p=\exp U_{ia}$ is the value of the puncture monomial $x^{\mathbf d_{ia}}$ at $\gamma(U)$ in every triangulation in which $\gamma(U)$ has coordinates; the indexing is explained in \S\ref{subsec-indexing}. We fix an ideal triangulation $\cT$ and a sequence of flips from $\cT$ to $\varphi\cT$. By Corollary~\ref{cor:regular}, it is regular at $\gamma(U)$ for all small $U$. Let $\cC$ be the component of $\mathrm{Tri}_{\gamma(U)}$ which contains it. Then $\varphi(\cC)=\cC$ by \S\ref{subsec-admissible}.

\begin{definition}\label{def:htqi-link}
Let $L$ be a hyperbolic fibered link, let $n\ge2$, and let $p$ be a prime which is admissible for $n$. The \textbf{QHTI of $L$} of rank $n$ at $p$ is the germ at $0\in\C^{c(n-1)}$ of the function
\begin{align}\label{eq-germ}
T^L_{n,p}(U)=\tau^\omega_n(\varphi;\gamma(U),\cC,s)^2=\bigl|\tr\Lambda^\omega_{\varphi;\gamma(U),\cC,s}\bigr|^2 .
\end{align}
\end{definition}

We take the square in~\eqref{eq-germ} for the following reason. By the next lemma, $T^L_{n,p}=|f|^2$ for a holomorphic function $f$ of $U$. So $T^L_{n,p}$ has a convergent power series in the real and imaginary parts of the $U_{ia}$, while $|f|$ need not be real analytic at a zero of $f$. We regard $T^L_{n,p}$ as a \textbf{germ} at $0$: two functions are identified if they agree near $0$. We write $\cQ(\fS,\varphi)=(T^L_{n,p})_{n\ge2,\,p\nmid2n}$ for the family of these germs, where $p$ runs over primes, together with the numbering of the punctures.

\begin{lemma}\label{lem:germ-welldefined}
The germs $T^L_{n,p}$ in~\eqref{eq-germ} are well defined, real analytic, and invariant under oriented changes of marking. More precisely, there is a holomorphic local implementer $\Lambda(U)$ with determinant one such that $T^L_{n,p}(U)=|\tr\Lambda(U)|^2$.
\end{lemma}

\begin{proof}
The data in~\eqref{eq-piT} define the representation, by Corollary~\ref{cor:weights}. For two starting triangulations, we choose a connecting finite sweep. This sweep and its monodromy image remain regular after shrinking the neighborhood, so the resulting germs agree. This uses only finitely many extra flips, and no common neighborhood for all sweeps is required.

For a local matrix model, we choose $\widehat x_v(U)^p=x_v(U)/x_v(0)$ with $\widehat x_v(0)=1$. Given the representation $\varrho_0$ at the complete point, we take $\varrho_U(X_v)=\widehat x_v(U)\varrho_0(X_v)$. The relations are preserved. Both $\widehat x^{\mathbf d_{ia}}$ and $s_{ia}$ are $p$-th roots of $z_{ia}$ which take the value one at zero, so this model realizes all the prescribed central scalars simultaneously. Schur's lemma and a nonvanishing minor in the intertwining equations give a holomorphic local implementer. Taking a local root of its determinant changes the normalized trace only by a constant root of unity. Naturality under marking (Theorem~\ref{thm:invariant}) and uniqueness of the geometric branch prove the oriented invariance.
\end{proof}

Now that the QHTI are defined, we can state the following problem.

\begin{question}[Rigidity of QHTI]\label{que:rigidity}
Let $L$ and $L'$ be hyperbolic fibered links in the oriented $S^3$ with the same number of components. Suppose that $T^L_{n,p}=T^{L'}_{n,p}$ for sufficiently many ranks $n$ and primes $p$. Are the complements of $L$ and $L'$ isometric?
\end{question}

Theorem~\ref{thmQuantum} answers this question positively, and it specifies which ranks and primes are sufficient. Its proof occupies the next three sections. The argument in \S\ref{sec-spectrum} is purely classical and proves the rigidity of the lengths of closed geodesics and their first derivatives. The results of \S\ref{sec-fixed-rank} and \S\ref{sec-torsion} form the bridge from the QHTI to these classical invariants.

\section{Rigidity of the infinitesimal length spectrum}\label{sec-spectrum}

In general, the lengths of closed geodesics are too weak to distinguish hyperbolic manifolds. In this section we enrich them: to each closed geodesic we attach its complex length together with the differential of this length under deformations of the hyperbolic structure. The resulting set of pairs is the infinitesimal length spectrum. We prove Theorem~\ref{thmSpectrum}, which says that for a hyperbolic link in $S^3$ these pairs, taken without any labels, recover the complement. All arguments in this section belong to classical hyperbolic geometry; we use neither a fibration nor any result of \S\ref{sec-FG}--\S\ref{sec-invariants}.

In \S\ref{subsec-spectrum-def} we give the definitions. In \S\ref{subsec-jets} we set up the ring of first jets and the cusp frames. In \S\ref{subsec-excursion} we show that a large trace derivative detects a long excursion into a cusp, and we use this in \S\ref{subsec-cusplines} to recover all peripheral differentials. In \S\ref{subsec-twopowers} and \S\ref{subsec-factors} we match words with two independent powers and factorize them. In \S\ref{subsec-coset} and \S\ref{subsec-roots} we recover a common finite-index subgroup, and then the whole group. In \S\ref{subsec-general-cusped} we consider cusped hyperbolic manifolds which are not link complements.

\subsection{The infinitesimal length spectrum}\label{subsec-spectrum-def}

Let $L\subset S^3$ be a hyperbolic link with $c$ components, not necessarily fibered, and let $M=S^3\setminus L$, with the orientation of $S^3$. The \textbf{complete holonomy} $\bar\rho_0\colon\pi_1(M)\to{\rm PSL}_2(\C)$ of $M$ is the discrete faithful representation given by the oriented hyperbolic structure. It is unique up to conjugation by Mostow--Prasad rigidity~\cite{Mos,Pra}, and reversing the orientation of $M$ replaces it by its complex conjugate. We fix a lift $\rho_0\colon\pi_1(M)\to{\rm SL}_2(\C)$ of $\bar\rho_0$, which exists by~\cite{Cul}, and we call its character $\chi=\tr\rho_0$ the \textbf{geometric character} of $M$.

Let $\mathrm{Char}(M)$ be the variety of characters $\chi_\rho=\tr\rho$ of the representations $\rho\colon\pi_1(M)\to{\rm SL}_2(\C)$. Near $\chi$ it is a complex manifold of dimension $c$~\cite{MP}. Let $\Omega_M=T^*_\chi\mathrm{Char}(M)$ be its cotangent space at $\chi$. Its elements are the differentials $df|_\chi$ of the holomorphic functions $f$ defined near $\chi$. For $\mathsf g\in\pi_1(M)$, we define a function $F_{\mathsf g}$ on $\mathrm{Char}(M)$ by
\[
F_{\mathsf g}(\chi_\rho)=(\tr\rho(\mathsf g))^2 .
\]
The choice of the lift $\rho_0$ plays no role in the following. Indeed, two lifts of $\bar\rho_0$ differ by a homomorphism $\pi_1(M)\to\{\pm1\}$. Multiplication by this homomorphism identifies the neighborhoods of the two geometric characters, and it preserves every $F_{\mathsf g}$ because of the square.

An element $\mathsf g\in\pi_1(M)$ is \textbf{primitive} if it is not of the form $\mathsf w^k$ with $\mathsf w\in\pi_1(M)$ and $k\ge2$, and \textbf{loxodromic} if $\rho_0(\mathsf g)$ is loxodromic, which means that $F_{\mathsf g}(\chi)\notin[0,4]$. Every nontrivial element of $\pi_1(M)$ is either loxodromic or parabolic, and the parabolic elements are those which are conjugate into the fundamental group of a cusp. A loxodromic element $\mathsf g$ represents a closed geodesic of $M$. If $\mathsf g=\mathsf w^k$ with $k\ge2$, then this closed curve runs $k$ times around the closed geodesic represented by $\mathsf w$. So the primitive loxodromic elements represent the closed geodesics which are not multiples of shorter ones. We define the \textbf{infinitesimal length spectrum} of $M$ by
\begin{align}\label{eq-JM}
\cJ(M)=\bigl\{(F_{\mathsf g}(\chi),\,dF_{\mathsf g}|_\chi)\ \big|\ \mathsf g\in\pi_1(M)\text{ primitive loxodromic},\ dF_{\mathsf g}|_\chi\neq0\bigr\}\subset\C\times\Omega_M .
\end{align}
We discard multiplicities, but the value and the differential remain paired.

For a loxodromic element $\mathsf g$, let $\cl_{\mathsf g}$ be the complex length of the corresponding closed geodesic; see~\cite[\S12.1]{MR} and~\cite{CHLR}. Its real part $\ell(\mathsf g)=\Ree\cl_{\mathsf g}>0$ is the length of the geodesic, and its imaginary part is the rotation angle, which is defined modulo $2\pi$. The eigenvalues of $\rho_0(\mathsf g)$ are $\pm e^{\cl_{\mathsf g}/2}$ and $\pm e^{-\cl_{\mathsf g}/2}$, with the same sign. The complex length extends to a holomorphic function near $\chi$, and we have
\begin{align}\label{eq-F-length}
F_{\mathsf g}=2+2\cosh \cl_{\mathsf g},\qquad dF_{\mathsf g}=2\sinh \cl_{\mathsf g}\,d\cl_{\mathsf g} .
\end{align}
Hence the first entry of the pair determines the complex length and the factor multiplying the differential, and this factor is nonzero. So $\cJ(M)$ records exactly the complex lengths together with their first derivatives, for those primitive closed geodesics whose first derivative is not zero.

Let $M'$ be a second hyperbolic link complement. We say that $\cJ(M)$ and $\cJ(M')$ \textbf{agree under} a complex-linear isomorphism $\mathcal S\colon\Omega_M\to\Omega_{M'}$ if $\cJ(M')$ consists of the pairs $(y,\mathcal S(\mathsf v))$ with $(y,\mathsf v)\in\cJ(M)$, that is,
\begin{align}\label{eq-agree}
\cJ(M')=\bigl\{(y,\mathcal S(\mathsf v))\ \big|\ (y,\mathsf v)\in\cJ(M)\bigr\} .
\end{align}
Here the same map $\mathcal S$ is used for all pairs. They agree under $\mathcal S$ \textbf{on a tail} if, for some constant $C>0$, this holds after we remove from both sets the pairs which come from geodesics of length at most $C$. This makes sense, because the first entry $F_{\mathsf g}(\chi)$ determines the length $\ell(\mathsf g)$ by~\eqref{eq-F-length}, so no pair comes from both a short and a long geodesic. Since only finitely many closed geodesics of $M$ have length at most $C$, agreement on a tail means that~\eqref{eq-agree} holds up to finitely many pairs on both sides.

We can also use coordinates on $\mathrm{Char}(M)$ near $\chi$. For $1\le i\le c$, let $\mathfrak m_i$ be a primitive element of the fundamental group of the $i$-th cusp, which we also call a \textbf{primitive slope}. For a representation $\rho$ whose character is close to $\chi$, the eigenvalues of $\rho(\mathfrak m_i)$ are $\pm e^{u_i/2}$ and $\pm e^{-u_i/2}$, with the same sign and with $u_i$ close to $0$. We choose an order of the two eigenvalues, and we call the quotient $e^{u_i}$ of the first one by the second one the \textbf{ordered eigenvalue ratio} of $\mathfrak m_i$. We have $u_i=0$ at $\chi$, and the other order replaces $u_i$ by $-u_i$. Then
\begin{align}\label{eq-ti}
F_{\mathfrak m_i}-4=2\cosh u_i-2=u_i^2+O(u_i^4) .
\end{align}
The functions $F_{\mathfrak m_1}-4,\dots,F_{\mathfrak m_c}-4$ are local coordinates on $\mathrm{Char}(M)$ at $\chi$ by~\cite[Cor.~1.3]{MP}. By~\eqref{eq-ti}, the functions $t_i=u_i^2$, which do not depend on the order of the eigenvalues, are local coordinates as well. In these coordinates, $dF_{\mathsf g}|_\chi$ is the vector of the $c$ partial derivatives of $F_{\mathsf g}$. Each geodesic contributes this entire vector; separate lists of the partial derivatives would lose the information which of them belong to the same geodesic. If $\cJ(M)$ and $\cJ(M')$ agree under the map $\mathcal S$ which takes $dt_i$ to $dt'_i$ for all $i$, where the $t'_i$ are defined in the same way by primitive slopes of $M'$, we also say that they agree in these coordinates.

\subsection{First jets and cusp frames}\label{subsec-jets}

Suppose that the spectra of two hyperbolic link complements $M_1$ and $M_2$ agree on a tail. We identify the two cotangent spaces with one vector space $\Omega$, and we work in the ring
\begin{align}\label{eq-ring-jets}
\cR=\C\oplus\Omega,\qquad \Omega^2=0 .
\end{align}
A holomorphic function is sent to its value plus its differential. We write $G(0)$ and $\dot G$ for the constant part and the linear part of a jet $G$, and we fix a norm on $\Omega$. An element of $\cR$ is a unit if and only if its constant part is nonzero.

For a loxodromic element, the trace is a unit, so equality of squares of traces implies equality of traces after one choice of sign. Indeed, if $r^2=r'^2$ and the signs of the constant terms have been matched, then $r+r'$ is a unit, and $(r+r')(r-r')=0$ gives $r=r'$.

We can work with actual matrix jets. To obtain a holomorphic representative of the character germ, we diagonalize one loxodromic element $\mathsf K_1$ with locally ordered eigenvalues, we choose an element $\mathsf K_2$ which preserves neither eigenline of $\mathsf K_1$, and we normalize $(\mathsf K_2)_{12}=1$. Such a $\mathsf K_2$ exists by Zariski density. The traces of $\mathsf K_1$, $\mathsf K_2$ and $\mathsf K_1\mathsf K_2$ determine this pair, and $I,\mathsf K_1,\mathsf K_2,\mathsf K_1\mathsf K_2$ form a basis of the matrix algebra. The trace pairing with this basis recovers all generator matrices holomorphically. Let $\cG$ denote the resulting projective group over $\cR$. By faithfulness of the complete holonomy, evaluation at zero identifies $\cG$ with the complete group $\Gamma$.

\emph{Cusp frames.} At each cusp $a$, we fix a representative peripheral subgroup $\mathcal K_a$ and generators $\mathfrak m_a,\mathfrak l_a$ which form a basis of it. By~\cite[Cor.~1.3]{MP}, the covectors $\mathsf v_a=\dot F_{\mathfrak m_a}$ form a basis of $\Omega$, since peripheral traces are nonzero. We choose individual lifts which are unipotent at zero, and we let $\mathsf X_a$ and $\mathsf Z_a$ denote the logarithms of $\mathfrak m_a$ and $\mathfrak l_a$ on the branch at $1$. They commute, they are traceless, and they satisfy
\begin{align}\label{eq-XaZa}
\mathsf X_a^2=(\mathsf v_a/4)I,\qquad \mathsf Z_a=\psi_a\mathsf X_a,\qquad \psi_a(0)=\kappa_a\notin\R .
\end{align}
The complex number $\kappa_a$ is the \textbf{cusp ratio}, that is, the quotient of the translations of $\mathfrak l_a$ and $\mathfrak m_a$ in the complete structure. We now prove~\eqref{eq-XaZa}. By the Cayley--Hamilton theorem, $\mathsf X_a^2=\mathfrak e_aI$ for a scalar $\mathfrak e_a\in\Omega$, and $(\tr\exp \mathsf X_a)^2=4+4\mathfrak e_a$, which gives $\mathfrak e_a=\mathsf v_a/4$ and the first identity. The centralizer of $\mathsf X_a$ in the traceless matrices is generated by $\mathsf X_a$, since $\mathsf X_a$ is cyclic at zero; this gives the second identity.

We choose a frame $\mathsf Y_a$ with
\begin{align}\label{eq-frame}
\mathsf Y_a^{-1}\mathsf X_a\mathsf Y_a=\mathsf X(\mathsf v_a)=\begin{pmatrix}0&1\\ \mathsf v_a/4&0\end{pmatrix}.
\end{align}
One may use the columns $\mathsf X_a\mathbf e,\mathbf e$ for a cyclic vector $\mathbf e$, and normalize the determinant by a square root. In this frame, the complete peripheral group acts by the lattice of translations
\begin{align}\label{eq-lattice}
\Xi_a=\Z+\kappa_a\Z .
\end{align}

For $\mathfrak u=\mathfrak m_a^{\mathsf s}\mathfrak l_a^{\mathsf s'}$ in this frame, let $\widetilde\varsigma=\mathsf s+\mathsf s'\psi_a$ and $\varsigma=\widetilde\varsigma(0)=\mathsf s+\mathsf s'\kappa_a$. Suppressing the lift sign, the exponential series and $\mathsf v_a^2=0$ give
\begin{align}
\mathfrak u&=(1+\widetilde\varsigma^2\mathsf v_a/8)I+(\widetilde\varsigma+\widetilde\varsigma^3\mathsf v_a/24)\mathsf X(\mathsf v_a),\label{eq-Uexp}\\
\dot F_{\mathfrak u}&=\varsigma^2\mathsf v_a .\label{eq-FU}
\end{align}
For a matrix $G$ over $\cR$ with determinant one, let
\begin{align}\label{eq-cG}
\mathsf c(G)=G(0)_{21} .
\end{align}
For fixed $G$, formula~\eqref{eq-Uexp} gives
\begin{align}\label{eq-cubic}
\begin{split}
\tr(\mathfrak uG)(0)&=\tr G(0)+\varsigma\,\mathsf c(G),\\
\tr\bigl(\dot{\mathfrak u}G(0)+\mathfrak u(0)\dot G\bigr)&=\tfrac1{24}\varsigma^3\mathsf c(G)\,\mathsf v_a+O(1+|\varsigma|^2).
\end{split}
\end{align}
Here all coefficients of the linear part are retained. The bound follows from $|\mathsf s|+|\mathsf s'|=O(|\varsigma|)$, which holds since $\kappa_a\notin\R$, and it is uniform when $G$ runs over a finite set. When $G$ is a group element outside the chosen peripheral group, we have $\mathsf c(G)\ne0$.

\begin{lemma}\label{lem:primitive}
Let $G$ be a group element outside $\mathcal K_a$. For all large $k$, the word $\mathfrak m_a^kG$ is loxodromic and primitive, its real length is $2\log k+O(1)$, and its trace derivative has norm comparable to $k^3$. In particular, these words contribute to $\cJ(M)$ on every tail.
\end{lemma}

\begin{figure}[h]
\centering
\includegraphics{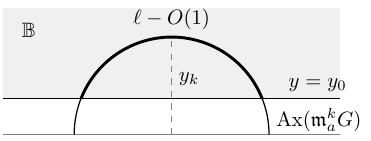}
\caption{A vertical plane through the axis of $\mathfrak m_a^kG$. The highlighted arc has hyperbolic length $2\arcosh(y_k/y_0)$. For large $k$ it exceeds half the period.}\label{fig:excursion}
\end{figure}

\begin{proof}
The statements on the length and on the derivative follow from~\eqref{eq-cubic} with $\varsigma=k$ and $\mathsf c(G)\ne0$. It remains to show that $\mathfrak m_a^kG$ is primitive. In the upper half-space model, its axis has maximum height
\begin{align}\label{eq-height}
y_k=\frac{\bigl|\sqrt{(\tr G(0)+k\mathsf c(G))^2-4}\,\bigr|}{2|\mathsf c(G)|}\sim\frac k2 ,
\end{align}
which is half the distance between its endpoints. In a fixed embedded cusp horoball at infinity of height $y_0$, the axis therefore has a segment of length
\[
2\arcosh(y_k/y_0)=2\log k+O(1),
\]
see Figure~\ref{fig:excursion}. Let $\ell$ be the length of $\mathfrak m_a^kG$. If $\mathfrak m_a^kG$ were a proper power, then its root would translate along the axis by at most $\ell/2$. For large $k$, the segment would overlap its translate. Hence the root would stabilize the horoball, which is impossible for a loxodromic element.
\end{proof}

\subsection{The derivative detects a long excursion}\label{subsec-excursion}

The next lemma is a converse to Lemma~\ref{lem:primitive}. It is used for the target group each time we match a word of the source group.

\begin{lemma}\label{lem:excursion}
Suppose that a sequence of loxodromic elements $\mathsf w$ has real lengths $\ell\to\infty$ and satisfies $\|\tr(\dot{\mathsf w})\|\ge C_0 e^{3\ell/2}$ with $C_0>0$ fixed. After conjugation, each sufficiently long $\mathsf w$ is of the form $\mathfrak u\mathsf w_0$, where $\mathfrak u$ is a peripheral element at some cusp $a$ and $\mathsf w_0\notin \mathcal K_a$ belongs to a fixed finite set. If the axes already meet a fixed compact set in $\bH^3$, then $\mathsf w=\mathsf g'\mathfrak u\mathsf g''$ without conjugation, with $\mathsf g'$ and $\mathsf g''$ in fixed finite sets.
\end{lemma}

\begin{proof}
We choose disjoint horoballs at all cusps such that distinct translates have distance at least one, such that the translates miss the specified compact set, and such that the truncated quotient is compact. We start an axis period of $\mathsf w$ strictly outside the horoballs, and in the compact set if applicable. We subdivide the period into whole excursions into horoballs and remaining arcs of length at most one, where the subdivision of each remaining arc is minimal. There are $O(1+\ell)$ steps; let $\ell_j$ denote their lengths.

Let $\mathbf o_0,\dots,\mathbf o_r=\mathsf w\mathbf o_0$ be the endpoints of the steps, and let $o=(0,1)$. We choose group elements $\mathsf o_j$ such that $\mathsf o_jo$ has bounded distance from $\mathbf o_j$, with $\mathsf o_r=\mathsf w\mathsf o_0$. For a step in a translate of the chosen horoball at $a$, we require that the elements at both endpoints take this horoball to the given translate; this is possible by compactness of the quotient horospheres. If $\mathbf o_0$ lies in the specified compact set, we use $\mathsf o_0=1$. The product of the elements $\mathsf o_j^{-1}\mathsf o_{j+1}$ is $\mathsf o_0^{-1}\mathsf w\mathsf o_0$. The short steps outside the horoballs give a finite set of elements, by discreteness. An excursion step lies in $\mathcal K_a$ with $|\varsigma|=O(e^{\ell_j/2})$, by the hyperbolic distance formula in its fixed frame. In either case,~\eqref{eq-Uexp} bounds the matrix derivative by $O(e^{3\ell_j/2})$.

We now differentiate the trace of the product. After cycling the differentiated factor to the front, the rest of the product represents $\mathsf o_{j+1}^{-1}\mathsf w\mathsf o_j$. It moves $o$ by at most $\ell-\ell_j+O(1)$, along the complementary arc, so its complete matrix has norm $O(e^{(\ell-\ell_j)/2})$ by the singular value decomposition. Hence
\begin{align}\label{eq-excursion-sum}
\|\tr(\dot{\mathsf w})\|\le C_1e^{\ell/2}\sum_je^{\ell_j} .
\end{align}
Apart from one longest step, every step has length at most $\ell/2$, so the remaining steps contribute $O((1+\ell)e^{\ell/2})$ to the sum. Comparing with the hypothesis, we see that the longest step has length $\ell-O_{C_0}(1)$, and that it is an excursion. By telescoping, the products before and after it move $o$ by bounded distances, hence they belong to finite sets. Cycling gives the first conclusion; the remainder $\mathsf w_0$ is not peripheral, since $\mathsf w$ is loxodromic. The choice $\mathsf o_0=1$ gives the second conclusion.
\end{proof}

\subsection{Recovering the cusp lines without a marking}\label{subsec-cusplines}

Let
\begin{align}\label{eq-parabolic-set}
\cJ^{\mathrm{par}}(M)=\{\dot F_{\mathfrak w}\mid \mathfrak w\in\Gamma\text{ nonidentity parabolic}\} .
\end{align}
Parabolic classes do not contribute to the spectrum $\cJ(M)$. The next lemma shows that the linear identification of the loxodromic data nevertheless identifies these sets. In its proof we use powers $\mathfrak m^k$ with $k$ a factorial, which allows us to interpolate back to $k=0$.

\begin{lemma}\label{lem:factorial}
We have $\cJ^{\mathrm{par}}(M_1)=\cJ^{\mathrm{par}}(M_2)$.
\end{lemma}

\begin{proof}
We fix one cusp of $M_1$, and write $\mathfrak m$ for its first generator. Let $G$ be a parabolic element of the source group. After conjugation, we may assume that $G$ does not fix the chosen cusp point, so that $\mathsf c(G)\ne0$. We match the jets of $\mathfrak m^kG$ for $k=j!$ with $j\to\infty$, which is possible by Lemma~\ref{lem:primitive}. By~\eqref{eq-cubic} and Lemma~\ref{lem:excursion}, after passing to an infinite subsequence, the target words are represented by $\mathfrak m_b^{\mathsf s_k}\mathfrak l_b^{\mathsf s'_k}\mathsf w_0$ at a single cusp $b$, with a fixed $\mathsf w_0\notin \mathcal K_b$. We use the respective cusp frames, pass to a subsequence with fixed lift sign, and absorb this sign into $\mathsf w_0$. Comparing the values of the traces, we get
\[
\mathsf s_k+\mathsf s'_k\kappa_b=\mathsf x_1 k+\mathsf x_0,\qquad \mathsf x_1=\mathsf c(G)/\mathsf c(\mathsf w_0)\ne0 .
\]
Two retained indices with positive difference $k'$ give $k'\mathsf x_1\in\Xi_b$. All sufficiently large factorials are divisible by $k'$, so $\mathsf x_1 k\in\Xi_b$ for a retained $k$, and hence $\mathsf x_0\in\Xi_b$. In the real basis $1,\kappa_b$ of $\C$, this shows that $\mathsf s_k$ and $\mathsf s'_k$ are affine functions of $k$, with rational slopes and integral intercepts $\mathsf s_0$ and $\mathsf s'_0$.

By~\eqref{eq-Uexp}, both trace jets are polynomials in $k$ with coefficients in $\cR$. Since they agree on an infinite subsequence, they agree at $k=0$, coefficient by coefficient. The element $\mathfrak m_b^{\mathsf s_0}\mathfrak l_b^{\mathsf s'_0}\mathsf w_0$ is not the identity, since $\mathsf w_0\notin \mathcal K_b$. Its complete squared trace is $4$, so it is parabolic, and it has the same differential as $G$. Its fixed point need not represent the cusp $b$. This shows $\cJ^{\mathrm{par}}(M_1)\subseteq\cJ^{\mathrm{par}}(M_2)$, and interchanging the two manifolds completes the proof.
\end{proof}

By~\eqref{eq-FU}, the lines spanned by the individual elements of $\cJ^{\mathrm{par}}(M)$ are precisely the independent cusp lines $\C \mathsf v_a$. On each line, the set is $\{\varsigma^2\mathsf v_a\mid0\ne \varsigma\in\Xi_a\}$. An element of this set represents a primitive slope if and only if it is not $l^2$ times another element of the set for any integer $l\ge2$, because equality of the squares identifies translations up to sign. Consequently, we may pair the cusps of $M_1$ and $M_2$, and choose bases on the target such that corresponding first generators have exactly equal differentials. No initial labels or choices of slopes are required.

\subsection{Matching two powers}\label{subsec-twopowers}

We fix a cusp of the source. By Lemma~\ref{lem:factorial}, we can put each group in the frame of the corresponding cusp, so that both first generators are
\begin{align}\label{eq-m-frame}
\mathfrak m=\exp \mathsf X,\qquad \mathsf X=\mathsf X(\mathsf v),\qquad \mathsf v=\dot F_{\mathfrak m},\qquad \mathfrak e=\mathsf v/4 .
\end{align}
So $\mathfrak e\in\Omega$ is a nilpotent element of $\cR$ with $\mathfrak e^2=0$. 
We write $\cG_1$ and $\cG_2$ for the two groups over $\cR$ in these frames, and $\mathcal K$ for the peripheral subgroup of the source. We keep these frames when we compare based words.

\begin{lemma}\label{lem:one-power}
For each $G\in\cG_1\setminus \mathcal K$, there exists $G'\in\cG_2$, with compatible lifts, such that $\tr(\mathfrak m^jG)=\tr(\mathfrak m^jG')$ in $\cR$ for every $j\in\Z$.
\end{lemma}

\begin{proof}
As in the proof of Lemma~\ref{lem:factorial}, we match $\mathfrak m^kG$ on the tail, this time for all large positive integers $k$. Here we only use the inclusion of the loxodromic data in the given direction. By Lemma~\ref{lem:excursion}, after fixing the lift sign on a subsequence, the target words have peripheral translations $\varsigma_k=\mathsf x_1 k+\mathsf x_0$ at some cusp $a$ and a fixed remainder $\mathsf w_0$, where $\mathsf x_1=\mathsf c(G)/\mathsf c(\mathsf w_0)$. Comparing the leading cubic terms in~\eqref{eq-cubic}, we get $\mathsf v=\mathsf x_1^2\mathsf v_a$. By the independence of the cusp lines, $a$ is the cusp which has already been matched. So $\mathsf v_a=\mathsf v$ and $\mathsf x_1=\pm1$. If $\mathsf x_1=-1$, we invert and cycle the target word; this preserves its trace and replaces $(\varsigma_k,\mathsf w_0)$ by $(-\varsigma_k,\mathsf w_0^{-1})$. So we may assume that $\varsigma_k=k+\mathsf x_0$ with $\mathsf x_0\in\Xi_a$. We absorb the fixed peripheral word of translation $\mathsf x_0$ into $\mathsf w_0$, and call the result $G'$. The traces are polynomials in $k$ by~\eqref{eq-Uexp}, so the identities hold for every integer $j$.
\end{proof}

\begin{lemma}\label{lem:two-powers}
Suppose that $\mathsf g,h,h\mathsf g\in\cG_1\setminus \mathcal K$. There are $\mathsf g',h'\in\cG_2$ and a sign $\epsilon\in\{1,-1\}$ such that
\begin{align}\label{eq-two-powers}
\tr(\mathfrak m^j\mathsf g\mathfrak m^kh)=\tr(\mathfrak m^j\mathsf g'\mathfrak m^{\epsilon k}h')\quad\text{in }\cR\qquad(j,k\in\Z)
\end{align}
for suitable lifts, which are fixed for all $j,k$.
\end{lemma}

\begin{proof}
Let $\mathsf w_k=\mathsf g\mathfrak m^kh$. We have
\[
\tr \mathsf w_k(0)=\tr\bigl((h\mathsf g)(0)\bigr)+k\,\mathsf c(h\mathsf g),\qquad \mathsf c(\mathsf w_k)=\mathsf c(\mathsf g h)+k\,\mathsf c(\mathsf g)\mathsf c(h),
\]
and both slopes are nonzero. For each large $k$, we apply Lemma~\ref{lem:one-power} to $\mathsf w_k$ and obtain $\mathsf w'_k\in\cG_2$. The traces with $j=0,1$ show that $\mathsf c(\mathsf w'_k)=\mathsf c(\mathsf w_k)$. For $j=0$, cycling gives $\tr \mathsf w_k=\tr(\mathfrak m^kh\mathsf g)$, so the derivative of $\tr \mathsf w'_k=\tr \mathsf w_k$ has norm comparable to $k^3$. The height of the axis of $\mathsf w'_k$ in the chosen frame,
\[
\frac{\bigl|\sqrt{(\tr \mathsf w'_k(0))^2-4}\,\bigr|}{2|\mathsf c(\mathsf w'_k)|},
\]
is bounded above and away from zero. We conjugate $\mathsf w'_k$ by an element of the peripheral group of this frame, in order to translate its highest point into a compact set. All the trace identities are preserved, since this peripheral group commutes with $\mathfrak m$ over $\cR$.

We now apply the second assertion of Lemma~\ref{lem:excursion} to the target. A priori, the long excursion might be at another cusp $b$. Along a subsequence, we have
\[
\mathsf w'_k=G_1\mathfrak u_kG_2,\qquad G_1=\mathfrak w_0\mathsf Y_b,\qquad G_2=\mathsf Y_b^{-1}\mathfrak w_1 ,
\]
where $\mathfrak w_0,\mathfrak w_1\in\cG_2$ and $b$ are fixed, and $\mathfrak u_k$ is peripheral in the frame at $b$. Here $\mathsf Y_b$ takes that frame into our chosen target frame, and it is the identity for the matched cusp. We pass to a further subsequence to fix the lift sign, and absorb it into $G_2$. The growth of $\mathsf c(\mathsf w'_k)$ forces $\mathsf c(G_1)\mathsf c(G_2)\neq0$, and the growth of the trace forces $\mathsf c(G_2G_1)\ne0$. We compare the traces at $j=0$, after cycling to $\mathfrak m^kh\mathsf g$ and $\mathfrak u_kG_2G_1$. As in the proof of Lemma~\ref{lem:one-power}, the comparison of the linear and cubic terms gives $\mathsf v=\mathsf x_1^2\mathsf v_b$. So $b$ is the matched cusp, $G_1,G_2\in\cG_2$, and $\varsigma_k=\epsilon k+\mathsf x_0$ with $\epsilon=\pm1$ and $\mathsf x_0\in\Xi_b$. We absorb the constant peripheral word into $G_2$, and put $\mathsf g'=G_1$ and $h'=G_2$. The equalities~\eqref{eq-two-powers} now hold for all $j$ and infinitely many $k$, and polynomiality in $k$ completes the proof.
\end{proof}

\subsection{Separating the factors}\label{subsec-factors}

We show that~\eqref{eq-two-powers} determines the pair $(\mathsf g,h)$ up to finitely many choices and up to factors which commute with $\mathsf X$. In the computations below, $\mathfrak e^2=0$ and $\mathsf X^2=\mathfrak e I$. For $G\in{\rm SL}_2(\cR)$ we define
\begin{align}\label{eq-SG}
\inv(G)=\mathfrak e(\tr G)^2-(\tr(\mathsf XG))^2=2\mathfrak e+\tr(\mathsf XG\mathsf XG^{-1}),\qquad \inv(G)(0)=-\mathsf c(G)^2 .
\end{align}
The second expression follows from the Cayley--Hamilton theorem. It shows that $\inv$ is invariant under left and right multiplication by matrices of determinant one which commute with $\mathsf X$. Moreover, $\inv(G)=\inv(-G)$.

We fix two elements $\mathsf g_1,\mathsf g_2\in\cG_1\setminus \mathcal K$ with $|\mathsf c(\mathsf g_1)|\ne|\mathsf c(\mathsf g_2)|$. For example, we may start with any such $\mathsf g_1$ and take $\mathsf g_2=\mathsf g_1\mathfrak m^j\mathsf g_1$ for large $j$, since $\mathsf c(\mathsf g_2)=\mathsf c(\mathsf g_1^2)+j\,\mathsf c(\mathsf g_1)^2$ for the product lift. For each $h\in\cG_1\setminus \mathcal K$, we choose $\mathsf g\in\{\mathsf g_1,\mathsf g_2\}$ with
\begin{align}\label{eq-cgch}
|\mathsf c(\mathsf g)|\neq|\mathsf c(h)| .
\end{align}
Then $h\mathsf g\notin \mathcal K$, since $h=\mathfrak w\mathsf g^{-1}$ with $\mathfrak w\in\mathcal K$ would give $|\mathsf c(h)|=|\mathsf c(\mathsf g)|$. Hence Lemma~\ref{lem:two-powers} applies to $(\mathsf g,h)$. The condition~\eqref{eq-cgch} also ensures that $\inv(\mathsf g)-\inv(h)$ is a unit in $\cR$, which will allow us to separate the two factors in a ring with nilpotents.

Let $\mathsf W=\diag(\mathrm i,-\mathrm i)$, so that $\mathsf W\mathsf X\mathsf W^{-1}=-\mathsf X$. We put $(\widehat{\mathsf g},\widehat h)=(\mathsf g',h')$ if $\epsilon=1$, and $(\widehat{\mathsf g},\widehat h)=(\mathsf g'\mathsf W,\mathsf W^{-1}h')$ if $\epsilon=-1$. Then the middle power has exponent $k$ on both sides of~\eqref{eq-two-powers}. Since the coefficient $1+\mathsf v/24$ of $\mathsf X$ in $\mathfrak m$ is a unit, the identities with $j,k\in\{0,1\}$ give
\begin{align}\label{eq-Tab}
\mathbf t_{ab}:=\tr(\mathsf X^a\mathsf g\mathsf X^bh)=\tr(\mathsf X^a\widehat{\mathsf g}\mathsf X^b\widehat h)\qquad(a,b\in\{0,1\}).
\end{align}

\begin{lemma}\label{lem:symmetric}
We have
\begin{align}
\inv(\mathsf g)+\inv(h)&=\mathbf t_{00}\mathbf t_{11}-\mathbf t_{01}\mathbf t_{10}+4\mathfrak e,\label{eq-Ssum}\\
\inv(\mathsf g)\inv(h)&=(\mathbf t_{11}+\mathfrak e \mathbf t_{00})^2-\mathfrak e(\mathbf t_{01}+\mathbf t_{10})^2 .\label{eq-Sprod}
\end{align}
\end{lemma}

\begin{proof}
Both are polynomial identities, so we may take $\mathfrak e$ to be an indeterminate, and use the generic pair of matrices of determinant one over $\C$. The coordinate ring of ${\rm SL}_2\times{\rm SL}_2$ with $\mathfrak e$ adjoined is a domain. Over its fraction field with $\sqrt \mathfrak e$ adjoined, we choose a basis in which $\mathsf X=\diag(\sqrt \mathfrak e,-\sqrt \mathfrak e)$. Let $\mathsf b_{ij}=\mathsf g_{ij}h_{ji}$ in this basis. By direct multiplication,
\begin{gather*}
\inv(\mathsf g)=4\mathfrak e \mathsf g_{11}\mathsf g_{22},\qquad \inv(h)=4\mathfrak e h_{11}h_{22},\\
\mathbf t_{11}+\mathfrak e \mathbf t_{00}=2\mathfrak e(\mathsf b_{11}+\mathsf b_{22}),\qquad \mathbf t_{01}+\mathbf t_{10}=2\sqrt\mathfrak e(\mathsf b_{11}-\mathsf b_{22}),\\
\mathbf t_{00}\mathbf t_{11}-\mathbf t_{01}\mathbf t_{10}=4\mathfrak e(\mathsf b_{11}\mathsf b_{22}-\mathsf b_{12}\mathsf b_{21}) .
\end{gather*}
Together with the two determinant equations, this proves~\eqref{eq-Ssum} and~\eqref{eq-Sprod} in the fraction field, and therefore in the coordinate ring. They specialize to $\cR$ with $\mathfrak e=\mathsf v/4$.
\end{proof}

We apply Lemma~\ref{lem:symmetric} to both pairs $(\mathsf g,h)$ and $(\widehat{\mathsf g},\widehat h)$. By~\eqref{eq-Tab}, the pairs $(\inv(\mathsf g),\inv(h))$ and $(\inv(\widehat{\mathsf g}),\inv(\widehat h))$ have the same sum and the same product, hence
\[
\bigl(\inv(\widehat{\mathsf g})-\inv(\mathsf g)\bigr)\bigl(\inv(\widehat{\mathsf g})-\inv(h)\bigr)=0 .
\]
By~\eqref{eq-cgch}, the two factors have different constant terms. So one of them is a unit, and the other one vanishes. If $\inv(\widehat{\mathsf g})=\inv(h)$, then~\eqref{eq-Ssum} gives $\inv(\widehat h)=\inv(\mathsf g)$. To exchange the two values in this case, we put
\begin{align}\label{eq-antiinvolution}
J_*=\begin{pmatrix}0&1\\1&0\end{pmatrix},\qquad G^*=J_*G^{\mathsf T}J_* .
\end{align}
This anti-involution fixes $\mathsf X$, it preserves the trace and $\inv$, and it equals $\mathsf WG^{-1}\mathsf W^{-1}$ on matrices of determinant one. Reversing the product and cycling the trace, we see that replacing $(\widehat{\mathsf g},\widehat h)$ by $(\widehat h^*,\widehat{\mathsf g}^*)$ preserves every $\mathbf t_{ab}$. So we may assume that $\inv(\widehat{\mathsf g})=\inv(\mathsf g)$.

\emph{Finitely many representatives.} Projectively, we have
\begin{align}\label{eq-BC-cosets}
\widehat{\mathsf g}\in\mathsf W^i\cG_2\mathsf W^j,\qquad\widehat h\in\mathsf W^j\cG_2\mathsf W^i,\qquad i,j\in\{0,1\}.
\end{align}
Initially $i=0$, and $j$ is determined by $\epsilon$; the exchange by $*$ adds one to both exponents modulo two. Write $\widehat{\mathsf g}=\mathsf W^iG\mathsf W^j$ with $G\in\cG_2$. Since $\mathsf W$ is diagonal with entries of modulus one, $|\mathsf c(G)|=|\mathsf c(\mathsf g)|>0$ takes at most two values. Write $G(0)=\begin{pmatrix}a_{11}&a_{12}\\ a_{21}&a_{22}\end{pmatrix}$, so that $a_{21}=\mathsf c(G)$. Left and right multiplication by elements of the target cusp lattice translate $a_{11}/a_{21}$ and $a_{22}/a_{21}$ independently, and we reduce each of them to a compact fundamental parallelogram. Now $a_{11}$, $a_{21}$, $a_{22}$ and $a_{12}=(a_{11}a_{22}-1)/a_{21}$ are bounded. By discreteness, there are finitely many possibilities for the complete element $G(0)$, which determines its projective jet by faithfulness. The target peripheral subgroup, which we denote again by $\mathcal K$, consists projectively of exponentials of multiples of $\mathsf X$, so $\mathsf W$ normalizes $\mathcal K$. Hence the reduction can be carried out by
\begin{align}\label{eq-reduction}
(\widehat{\mathsf g},\widehat h)\longmapsto\bigl(\mathfrak u'\widehat{\mathsf g}\mathfrak u'',\,(\mathfrak u'')^{-1}\widehat h(\mathfrak u')^{-1}\bigr),\qquad\mathfrak u',\mathfrak u''\in\mathcal K .
\end{align}
This preserves $\inv(\widehat{\mathsf g})$ and the four trace identities~\eqref{eq-Tab}, and it keeps $\widehat h$ in $\mathsf W^j\cG_2\mathsf W^i$. Thus there are only finitely many pairs $(\mathsf g,\widehat{\mathsf g})$ after this normalization, including both signs of the lifts.

\begin{lemma}[Factorization over $\cR$]\label{lem:factorization}
For each normalized pair $(\mathsf g,\widehat{\mathsf g})$, there are $\mathfrak u_1,\mathfrak u_2\in{\rm SL}_2(\cR)$ which commute with $\mathsf X$ and depend only on this pair, such that $\widehat{\mathsf g}=\mathfrak u_1\mathsf g\mathfrak u_2$ up to sign and $h=\mathfrak u_2\widehat h\mathfrak u_1$ projectively.
\end{lemma}

\begin{proof}
Using $\inv(\widehat{\mathsf g})(0)=\inv(\mathsf g)(0)$, we choose the signs of $\widehat{\mathsf g}$ and $\widehat h$ simultaneously such that $\mathsf c(\widehat{\mathsf g})=\mathsf c(\mathsf g)=\mathsf c_0\ne0$. At zero, the diagonal entries of $\exp(\varsigma_1\mathsf X)\mathsf g\exp(\varsigma_2\mathsf X)$ are
\[
\mathsf g_{11}(0)+\varsigma_1(0)\mathsf c_0\qquad\text{and}\qquad \mathsf g_{22}(0)+\varsigma_2(0)\mathsf c_0 .
\]
Comparing with $\widehat{\mathsf g}(0)$, we see that $\varsigma_1(0)$ and $\varsigma_2(0)$ are uniquely determined. The Jacobian of the two entries in $\varsigma_1,\varsigma_2$ at zero is $\mathsf c_0I$, so the linear parts of $\varsigma_1$ and $\varsigma_2$ are uniquely determined by the two linear equations which match the linear parts of the diagonal entries. The exponentials are finite sums since $\mathsf X^4=0$. We put $\mathfrak u_1=\exp(\varsigma_1\mathsf X)$ and $\mathfrak u_2=\exp(\varsigma_2\mathsf X)$.

The matrices $\mathfrak u_1\mathsf g\mathfrak u_2$ and $\widehat{\mathsf g}$ have the same diagonal entries, the same value of $\inv$, and the same lower left entry at zero. For matrices of determinant one whose lower left entry is a unit, the two diagonal entries and the lower left entry are coordinates. In these coordinates, the derivative of $\inv$ in the lower left entry at zero is $-2\mathsf c_0\neq0$. So equality of the linear parts of $\inv$ identifies the linear parts of the lower left entries as well, and the determinant fixes the upper right entry. This proves $\widehat{\mathsf g}=\mathfrak u_1\mathsf g\mathfrak u_2$ for the chosen signs.

We substitute this into~\eqref{eq-Tab} and cycle $\mathfrak u_1$ to obtain
\[
\tr\bigl(\mathsf X^a\mathsf g\mathsf X^b(h-\mathfrak u_2\widehat h\mathfrak u_1)\bigr)=0\qquad(a,b\in\{0,1\}).
\]
At zero, the coordinate determinant of $\mathsf g,\mathsf X\mathsf g,\mathsf g\mathsf X,\mathsf X\mathsf g\mathsf X$ is $\pm\mathsf c_0^4$, by direct substitution of $\mathsf X(0)$. So these four matrices form a basis of the matrix algebra over $\cR$. Since the trace pairing is perfect, $h=\mathfrak u_2\widehat h\mathfrak u_1$, which proves the second assertion.
\end{proof}

\subsection{A finite coset cover}\label{subsec-coset}

By Lemma~\ref{lem:factorization}, every element of $\cG_1\setminus \mathcal K$ lies in one of finitely many sets $\Theta\cG_2\Theta'$ in ${\rm PGL}_2(\cR)$. Indeed, $\widehat h\in\mathsf W^j\cG_2\mathsf W^i$, so we can take $\Theta=\mathfrak u_2\mathsf W^j$ and $\Theta'=\mathsf W^i\mathfrak u_1$, which depend only on the normalized pair and on the finite choices of exponents. For each nonempty intersection, we choose $h_0\in\cG_1\cap\Theta\cG_2\Theta'$. Right multiplication by $h_0^{-1}$ gives
\[
\cG_1\cap\Theta\cG_2\Theta'=(\cG_1\cap\Theta\cG_2\Theta^{-1})h_0 .
\]
Adding $\mathcal K$, we get a finite cover of $\cG_1$ by right cosets. The subgroup $\mathcal K$ has infinite index, since the quotient of $\bH^3$ by $\mathcal K$ has infinite volume. By the finite coset covering lemma of B.~H.~Neumann~\cite{Neu}, there is one matrix $\Theta$ such that
\begin{align}\label{eq-common-H}
\cG_0=\cG_1\cap\Theta\cG_2\Theta^{-1}\qquad\text{satisfies}\qquad[\cG_1:\cG_0]<\infty .
\end{align}
For completeness, we recall the argument. Suppose that there is a finite cover by cosets of subgroups of infinite index, and choose one with the fewest distinct subgroups. One of these subgroups has an unused right coset, which is then covered by the cosets of the other subgroups. Right translating this cover onto each used coset of the first subgroup, we eliminate this subgroup, which contradicts minimality.

We conjugate the second group by $\Theta$ over $\cR$, and by $\Theta(0)$ at completeness. Evaluating $\cG_0$ at zero, we obtain a common subgroup $\Gamma_0$ of $\Gamma_1$ and $\Gamma_2$, which has finite index in $\Gamma_1$. The covering $\bH^3/\Gamma_0\to\bH^3/\Gamma_2$ has a source of finite volume, so it has finite degree as well. For each $\mathfrak y\in \Gamma_0$, its projective jet is the same in both groups, since evaluation is injective on each group of jets. In particular, $\dot F_{\mathfrak y}$ agrees under this single identification, also for parabolic $\mathfrak y$.

\subsection{Parabolic roots and the proof of Theorem~\ref{thmSpectrum}}\label{subsec-roots}

Every parabolic element in a torsion-free hyperbolic three-manifold group of finite covolume belongs to a conjugate of a cusp subgroup. In ${\rm PSL}_2(\C)$, a nonidentity parabolic has a unique $l$-th root for each positive integer $l$. Indeed, after moving the fixed point to infinity, its centralizer consists of translations.

We can now prove the main theorem of this section, which is Theorem~\ref{thmSpectrum} of the introduction. The common subgroup $\Gamma_0$ of \S\ref{subsec-coset} only shows that the two manifolds are commensurable. What remains is to recover the full groups from $\Gamma_0$. Here we use that a link group is generated by parabolic elements, and that a parabolic element is determined by any of its powers. Lemma~\ref{lem:factorial} ensures that the required roots are present in the other group. This is the point where we go beyond commensurability.

\begin{theorem}[Rigidity of the infinitesimal length spectrum]\label{thm:rigidity}
Two hyperbolic link complements in the oriented $S^3$ are orientation-preservingly isometric if and only if their sets $\cJ(M)$ agree under a single complex-linear isomorphism of the cotangent spaces. Agreement on a tail suffices.
\end{theorem}

\begin{proof}
An oriented isometry identifies the geometric character germs by pullback, hence it identifies the sets~\eqref{eq-JM}.

Conversely, suppose that the sets agree on a tail, and let $\Gamma_0$ be the common subgroup of \S\ref{subsec-coset}. Let $\mathfrak w\in\Gamma_1$ be a nontrivial parabolic element. Some power $\mathfrak y=\mathfrak w^l$ lies in $\Gamma_0$, and~\eqref{eq-FU} gives $\dot F_{\mathfrak y}=l^2\dot F_{\mathfrak w}$. By Lemma~\ref{lem:factorial}, there is a parabolic $\mathfrak w'\in\Gamma_2$ with $\dot F_{\mathfrak w'}=\dot F_{\mathfrak w}$. By the independence of the cusp lines, the parabolic elements $\mathfrak y,\mathfrak w'\in\Gamma_2$ belong to the same cusp of $\Gamma_2$. After conjugating $\mathfrak w'$ within $\Gamma_2$, we may assume that $\mathfrak w'$ has the same fixed point as $\mathfrak y$. In the same cusp frame, their translations satisfy $\varsigma_{\mathfrak y}^2=l^2\varsigma_{\mathfrak w'}^2$ by~\eqref{eq-FU}. Hence $\mathfrak y=\mathfrak w'^{\pm l}$, and uniqueness of the root gives $\mathfrak w=\mathfrak w'^{\pm1}\in\Gamma_2$.

So all parabolic elements of $\Gamma_1$ belong to $\Gamma_2$. The conjugates of the meridians generate a link group, since meridional filling yields the simply connected three-sphere. Consequently $\Gamma_1\subseteq\Gamma_2$. Reversing the roles of the two groups, with the same $\Gamma_0$, we get equality. The conjugating matrix $\Theta(0)$ is complex projective, so the resulting isometry preserves the orientation.
\end{proof}

\begin{corollary}[Slopes in a fixed coordinate system]\label{cor:slopes}
Choose one primitive slope at each cusp of each of the two manifolds. If the joint spectra agree on a tail in the coordinates~\eqref{eq-ti}, up to a single permutation of the cusps, then the isometry can be chosen to carry each of these slopes to its prescribed partner, as an unoriented slope.
\end{corollary}

\begin{proof}
For a chosen slope $\mathfrak w$, we may take $\mathfrak w'$ in the proof of Theorem~\ref{thm:rigidity} to be its prescribed partner, since the two differentials are the same. The common conjugation is obtained before we take roots, so it works for all these slopes at once.
\end{proof}

For knots, we get the following consequence, which was mentioned in the introduction.

\begin{corollary}\label{cor:knot}
Let $K$ and $K'$ be hyperbolic knots in the oriented $S^3$, and let $t=u^2$ and $t'=(u')^2$ be the coordinates~\eqref{eq-ti} of their longitudes. There is an orientation-preserving homeomorphism of $S^3$ which takes $K$ to $K'$ if and only if the sets of pairs $\bigl(F_{\mathsf g}(\chi),\frac{dF_{\mathsf g}}{dt}(\chi)\bigr)$ with $\mathsf g$ primitive loxodromic and $\frac{dF_{\mathsf g}}{dt}(\chi)\ne0$ agree for $K$ and $K'$, where $t'$ replaces $t$ for $K'$.
\end{corollary}

\begin{proof}
Suppose that the two sets of pairs agree. The differentials $dt$ and $dt'$ of the longitudinal coordinates identify the one-dimensional cotangent spaces, and this identification takes $\cJ(S^3\setminus K)$ to $\cJ(S^3\setminus K')$. By Theorem~\ref{thm:rigidity}, there is an orientation-preserving homeomorphism between the two complements. By~\cite{GL}, it takes the meridian of $K$ to the meridian of $K'$ up to orientation, so it extends to an orientation-preserving homeomorphism of $S^3$ which takes $K$ to $K'$. Conversely, such a homeomorphism preserves the unoriented longitude, and hence the coordinate $t=u^2$ and the set of pairs.
\end{proof}

\begin{remark}\label{rem:generation}
The generation of $\Gamma$ by conjugates of the meridians is the only place in the proof of Theorem~\ref{thm:rigidity} where we use that $M$ is a link complement in $S^3$. In particular, no identification of the meridians in advance is used. In the next subsection we study what remains true without this property.
\end{remark}

\subsection{Cusped hyperbolic manifolds in general}\label{subsec-general-cusped}

In this subsection, $M$ denotes an oriented hyperbolic three-manifold of finite volume with $c\ge1$ cusps, which need not be a link complement. The complete holonomy of $M$ lifts to ${\rm SL}_2(\C)$ by~\cite{Cul}, and the results of~\cite{MP} hold for all these manifolds. So we can define the set $\cJ(M)$, and the agreement of two such sets, in the same way as in \S\ref{subsec-spectrum-def}. Recall that two hyperbolic manifolds are \textbf{commensurable} if they have a common finite cover, up to isometry.

\begin{theorem}\label{thm:cusped}
Let $M_1$ and $M_2$ be oriented hyperbolic three-manifolds of finite volume with cusps. Suppose that $\cJ(M_1)$ and $\cJ(M_2)$ agree on a tail under a complex-linear isomorphism of the cotangent spaces.
\begin{enumerate}[label={\rm (\alph*)}]
\item The manifolds $M_1$ and $M_2$ are commensurable, and they have the same volume. More precisely, after a conjugation in ${\rm PSL}_2(\C)$, their fundamental groups $\Gamma_1$ and $\Gamma_2$ contain the same parabolic elements, and $\Gamma_1\cap\Gamma_2$ has the same finite index in $\Gamma_1$ and in $\Gamma_2$.
\item If one of the groups $\Gamma_1$ and $\Gamma_2$ is generated by its parabolic elements, then there is an orientation-preserving isometry from $M_1$ to $M_2$. In particular, this holds if one of the two manifolds is a link complement in the oriented $S^3$.
\end{enumerate}
\end{theorem}

\begin{proof}
The arguments in \S\ref{subsec-jets}--\S\ref{subsec-coset} use only that the two groups are torsion-free and discrete with quotients of finite volume, that the holonomies lift to ${\rm SL}_2(\C)$, and that the covectors $\mathsf v_a$ form a basis of the cotangent space. So they apply to $M_1$ and $M_2$. Thus, after a conjugation in ${\rm PSL}_2(\C)$, there is a common subgroup $\Gamma_0$ of finite index in $\Gamma_1$ and in $\Gamma_2$, and for every $\mathfrak y\in\Gamma_0$ the covector $\dot F_{\mathfrak y}$ is the same for both groups. The second paragraph of the proof of Theorem~\ref{thm:rigidity} does not use that the manifolds are link complements. It shows that $\Gamma_1$ and $\Gamma_2$ contain the same parabolic elements. Let $\mathfrak w$ be one of them. Then $\mathfrak w^l\in\Gamma_0$ for some $l\ge1$, and $\dot F_{\mathfrak w^l}=l^2\dot F_{\mathfrak w}$ by~\eqref{eq-FU}. Hence $\dot F_{\mathfrak w}$ is also the same for both groups.

We now compare the indices of $\Gamma_0$. The idea is that the degree of the covering $\bH^3/\Gamma_0\to\bH^3/\Gamma_i$ can be computed over a single cusp. Let $\mathcal F$ be the set of the fixed points at infinity of the parabolic elements above. For $\mathbf z\in\mathcal F$, let $\mathcal K_{\mathbf z}$ be the group which consists of the identity and of the parabolic elements with fixed point $\mathbf z$. It is the stabilizer of $\mathbf z$ in $\Gamma_1$, and also in $\Gamma_2$. The orbits of $\Gamma_i$ on $\mathcal F$ correspond to the cusps of $M_i$. By~\eqref{eq-FU}, for every nontrivial $\mathfrak w\in\mathcal K_{\mathbf z}$, the covector $\dot F_{\mathfrak w}$ spans the line of the cusp which corresponds to the orbit of $\mathbf z$, and different cusps have different lines. So two points of $\mathcal F$ belong to the same orbit of $\Gamma_i$ if and only if they have the same line. Since the lines do not depend on $i$, the groups $\Gamma_1$ and $\Gamma_2$ have the same orbits on $\mathcal F$.

Let $\mathcal O$ be one of these orbits, and fix a point $\mathbf z_0\in\mathcal O$. The group $\mathcal K_{\mathbf z_0}$ acts on the finite set $\Gamma_0\backslash\Gamma_i$ by right multiplication. We send the coset $\Gamma_0\mathsf g$ to the orbit of $\mathsf g\mathbf z_0$ under $\Gamma_0$. This identifies the orbits of $\mathcal K_{\mathbf z_0}$ on $\Gamma_0\backslash\Gamma_i$ with the orbits of $\Gamma_0$ on $\mathcal O$, and the orbit which corresponds to $\mathbf z=\mathsf g\mathbf z_0$ has $[\mathcal K_{\mathbf z}:\mathcal K_{\mathbf z}\cap\Gamma_0]$ elements. Hence
\begin{align}\label{eq-index-cusp}
[\Gamma_i:\Gamma_0]=\sum_{\mathbf z\in\Gamma_0\backslash\mathcal O}[\mathcal K_{\mathbf z}:\mathcal K_{\mathbf z}\cap\Gamma_0]\qquad(i=1,2).
\end{align}
The right-hand side does not depend on $i$, so $[\Gamma_1:\Gamma_0]=[\Gamma_2:\Gamma_0]$. Since $\Gamma_0\subseteq\Gamma_1\cap\Gamma_2$, the group $\Gamma_1\cap\Gamma_2$ also has the same index in $\Gamma_1$ and in $\Gamma_2$. The volume of $M_i$ is the volume of $\bH^3/\Gamma_0$ divided by $[\Gamma_i:\Gamma_0]$, so $M_1$ and $M_2$ have the same volume. This proves (a).

For (b), suppose that $\Gamma_1$ is generated by its parabolic elements. By (a), these elements belong to $\Gamma_2$, so $\Gamma_1\subseteq\Gamma_2$. Since $\Gamma_0$ has the same index in both groups, we get $\Gamma_1=\Gamma_2$. We only conjugated in ${\rm PSL}_2(\C)$, so the resulting isometry preserves the orientation. The other case is the same. A link group is generated by its parabolic elements, as we recalled in the proof of Theorem~\ref{thm:rigidity}.
\end{proof}

The set $\cJ(M)$ does not record multiplicities. Here the derivatives are important even for the volume: every hyperbolic manifold of finite volume has pairs of finite covers with different volumes for which the sets of lengths of primitive closed geodesics, without multiplicities, are the same~\cite[Thm.~1.2]{LMNR}.

In general, the manifolds in Theorem~\ref{thm:cusped} are not isometric, as the following example shows.

\begin{example}[Isospectral manifolds with one cusp]\label{ex:isospectral}
Let $M$ have one cusp, and let $\Gamma$ be its fundamental group. Let $\Gamma\to\mathfrak G$ be a surjective homomorphism to a finite group, and let $\mathfrak G_1$ and $\mathfrak G_2$ be two subgroups of $\mathfrak G$ such that every conjugacy class of $\mathfrak G$ meets $\mathfrak G_1$ and $\mathfrak G_2$ in the same number of elements. Let $\Gamma_i\subseteq\Gamma$ be the preimage of $\mathfrak G_i$, and let $M_i$ be the corresponding cover of $M$. We assume that $M_1$ and $M_2$ have one cusp. Garoufalidis and Reid~\cite[Thms.~1.1 and~3.1]{GR} constructed infinitely many such pairs for which $M_1$ and $M_2$ are not isometric. We claim that $\cJ(M_1)$ and $\cJ(M_2)$ always agree.

By restricting characters from $\Gamma$ to $\Gamma_i$, we get a linear map $\mathcal S_i\colon\Omega_{M_i}\to\Omega_M$. It takes the differential of $F_{\mathsf g}$ on $\mathrm{Char}(M_i)$ to the differential of $F_{\mathsf g}$ on $\mathrm{Char}(M)$, for every $\mathsf g\in\Gamma_i$. Both spaces have dimension one, and the differentials of the parabolic elements are not zero by~\eqref{eq-FU}. So $\mathcal S_i$ is an isomorphism. Now let $\mathsf g\in\Gamma_i$ be loxodromic and primitive in $\Gamma_i$. Then $\mathsf g=\mathsf w^k$, where $\mathsf w\in\Gamma$ is primitive and $k$ is the smallest positive integer with $\mathsf w^k\in\Gamma_i$. Conversely, every such $\mathsf w^k$ is primitive in $\Gamma_i$, since the elements of $\Gamma$ which commute with $\mathsf w$ are the powers of $\mathsf w$. In other words, $k$ is the length of the cycle of the trivial coset under the action of $\mathsf w$ on $\Gamma/\Gamma_i=\mathfrak G/\mathfrak G_i$. Conjugation of $\mathsf w$ in $\Gamma$ does not change the value and the differential of $F_{\mathsf w^k}$, and it moves every cycle of $\mathsf w$ to the trivial coset. So $\mathcal S_i$ takes $\cJ(M_i)$ to the set of the pairs $(F_{\mathsf w^k}(\chi),dF_{\mathsf w^k}|_\chi)$ with $dF_{\mathsf w^k}|_\chi\ne0$, where $\mathsf w\in\Gamma$ is primitive loxodromic and $k$ is the length of a cycle of $\mathsf w$ on $\mathfrak G/\mathfrak G_i$. By our assumption on $\mathfrak G_1$ and $\mathfrak G_2$, every element of $\mathfrak G$ has the same number of fixed points on $\mathfrak G/\mathfrak G_1$ and on $\mathfrak G/\mathfrak G_2$. We apply this to all powers of the image of $\mathsf w$, and we see that $\mathsf w$ has the same cycle lengths on both sets. Therefore $\cJ(M_1)$ and $\cJ(M_2)$ agree under $\mathcal S_2^{-1}\circ\mathcal S_1$.
\end{example}

\section{From QHTI to classical data at a fixed rank}\label{sec-fixed-rank}

The next two sections lead from the QHTI of a fibered link $L$ to the set $\cJ(S^3\setminus L)$ and hence, by Theorem~\ref{thmSpectrum}, to the complement of $L$. Here the rank $n$ is fixed and only the prime $p$ varies. The outcome is that the germs $T^L_{n,p}$ at infinitely many primes determine two classical objects: the normalized leaf determinant, and the transverse peripheral holonomy up to a rational shear at each cusp. The precise statement is Proposition~\ref{prop:onerank} in \S\ref{subsec-statement}. In \S\ref{subsec-transversality} we prove that the leaf determinant does not vanish at the complete structure. In \S\ref{subsec-specialization}--\S\ref{subsec-phases} we recover the determinant, by reducing the trace of the conjugation by the intertwiner modulo $p$. In \S\ref{subsec-gap}--\S\ref{subsec-commutation} we transport a change of one puncture weight through a sweep, and in \S\ref{subsec-kummer} we deduce the statement on the peripheral holonomy.

\subsection{The statement}\label{subsec-statement}

We keep the notation of \S\ref{subsec-local-parametrization} and \S\ref{subsec-htqi-link}. Three different objects in this section are related to $p$, and we use the following notation for them.
\begin{enumerate}[label={\rm (\roman*)}]
\item $p$ is always a rational prime with $p\nmid2n$. It is the order of the root of unity $\omega=\exp(2\pi\mathrm i/p)$.
\item $D_p=p^{h_Q}$ is the dimension of the irreducible representation in~\eqref{eq-piT}, and the degree of the central simple algebra $\cA$ in \S\ref{subsec-specialization}. So $D_p$ is a power of $p$. It depends also on $n$ and on the page.
\item $\mathfrak P$ is a place over $p$, that is, a prime ideal which contains $p$ in the ring of integers of the number field $\bk(\omega)$. Here $\bk$ is the number field of \S\ref{subsec-transversality}, which does not depend on $p$. We use $\mathfrak P$ only to reduce coefficients, in \S\ref{subsec-infinitesimal} and \S\ref{subsec-phases}.
\end{enumerate}
 We use a finite sweep from $\cT$ to $\varphi\cT$ and the final relabeling. Let
\begin{align}\label{eq-Fomega-map}
\sF_\omega=\Phi^\omega_{\cT,\varphi\cT}(\varphi^*_\cT)^{-1}
\end{align}
be the quantum pullback, and let $\sF$ be the classical point map $x\mapsto x\circ\sF_1$. By Corollary~\ref{cor:regular}, the sweep is regular at the principal point and on a neighborhood of it. Let $\sJ_{L,n}$ be the derivative of $\sF$ on the leaf (see \S\ref{subsec-local-parametrization}) at the fixed point $x(U)$, and set
\begin{align}\label{eq-leaf-det}
\sD_{L,n}(U)=\det(I-\sJ_{L,n}).
\end{align}
For two links $L_1$ and $L_2$ with $c$ components, we write $W_{j,n}$ and $\sD_{j,n}$ instead of $W_{L_j,n}$ and $\sD_{L_j,n}$.

The following proposition is the main result of this section. It extracts two classical objects from the quantum germs. The first one is the transverse holonomy $W_{L,n}$, which describes how the meridians vary with the page boundaries. The second one is the determinant $\sD_{L,n}$, which will be identified with a torsion in \S\ref{sec-torsion}. The matrix $\Rshear$ cannot be avoided at this stage: replacing $\mu_i$ by $\mu_i+b\beta_i$ changes $W_{L,n}$ by $bU_i$, but it does not change the germs.

\begin{proposition}[Recovery at one rank]\label{prop:onerank}
At a fixed $n$, equality of the germs~\eqref{eq-germ} of $L_1$ and $L_2$ for infinitely many primes implies
\begin{align}
W_{1,n}(U)-W_{2,n}(U)&=(\Rshear\otimes I_{n-1})U,\label{eq-recovery-V}\\
\frac{\sD_{1,n}(U)}{\sD_{1,n}(0)}&=\frac{\sD_{2,n}(U)}{\sD_{2,n}(0)},\label{eq-recovery-D}
\end{align}
where $\Rshear=\diag(\mathsf r_1,\dots,\mathsf r_c)$ has rational entries which are independent of the compared rank. Both denominators are nonzero.
\end{proposition}

The denominators are treated in Lemma~\ref{lem:transversality}. Equation~\eqref{eq-recovery-D} is proved in \S\ref{subsec-phases}, and~\eqref{eq-recovery-V} in \S\ref{subsec-kummer}.

\subsection{Transversality and fields of definition}\label{subsec-transversality}

\begin{lemma}[Transversality]\label{lem:transversality}
We have $\sD_{L,n}(0)\ne0$.
\end{lemma}

\begin{proof}
A fixed tangent vector in the leaf extends to an infinitesimal representation of the mapping torus group, by Lemma~\ref{lem:local-parametrization}. The $z_{ia}$ are constant on the leaf. So by Lemma~\ref{lem:monomial-values}, the ordered ratios of the page-boundary eigenvalues are stationary. For lifts of determinant one, the eigenvalues themselves are then stationary, and hence so are the characteristic coefficients. By the proof of~\cite[Thm.~1.1]{MP}, the deformation is infinitesimally conjugate to the constant one. After conjugation, each flag over the dual numbers lies in the kernels~\eqref{eq-Eij}, by the Cayley--Hamilton theorem on each submodule. These kernels are now constant free modules of rank $j$, and equality follows by reduction and Nakayama's lemma. So the tangent vector is zero.
\end{proof}

\emph{Fields of definition.} By transversality, the fixed point equations together with $x^{\mathbf d_{ia}}=z_{ia}$ have full column rank in $x$ at $(x_0,1)$, where $x_0=x(0)$. We select a square nonsingular subsystem. Its isolated solution at $1$ is algebraic, and the local solution is algebraic over $\C(z)$. Its Taylor coefficients lie in a number field $\bk$, and they are integral away from finitely many places: one clears the initial denominators and solves successively with the same invertible linear part. The ordered peripheral ratios of the meridians are also algebraic over $\C(z)$. For this, one can use the algebraic variety of characters with ordered boundary eigenvalues. Its local ordered branch is finite over the boundary coefficient chart, and generically finite over $z$ by the local coordinate theorem. At simple spectrum, the common eigenprojections are rational in the corresponding boundary matrix and its eigenvalues, so the meridian eigenvalues are algebraic there. We take $\bk$ large enough for the two classical fixed point series at this rank.

\subsection{Specialization of the algebra}\label{subsec-specialization}

Inside the field of meromorphic germs at $1$, let $\mathbf E$ be the compositum of the two fields which are generated over $\C(z)$ by the fixed point coordinates and the meridian ratios of $L_1$ and of $L_2$, respectively. It is a finite extension of $\C(z)$. We put
\begin{align}\label{eq-Ep}
\mathbf E_p=\mathbf E(s),\qquad s_{ia}^p=z_{ia},
\end{align}
and use the branch $s(1)=1$. For $p>[\mathbf E:\C(z)]$, the root extension of $\C(z)$, which has degree $p^{c(n-1)}$, is linearly disjoint from $\mathbf E$, by coprimality of the degrees. So every independent multiplication of the $s_{ia}$ by $p$-th roots of unity acts on $\mathbf E_p$ over $\mathbf E$. We call these automorphisms the \textbf{deck transformations}.

For one exterior, we put $2h_Q=\rank Q$ and $D_p=p^{h_Q}$. Here $h_Q\ge1$, since the three-punctured sphere has no pseudo-Anosov monodromy. Over $\mathbf E_p$ we impose
\begin{align}\label{eq-specialized-algebra}
X_v^p=x_v(z),\qquad X^{\mathbf d_{ia}}=s_{ia},
\end{align}
and we let $\cA$ be the resulting quotient of $\bT^\omega(Q)$.

\begin{lemma}\label{lem:central-simple}
The algebra $\cA$ is central simple of degree $D_p$ over $\mathbf E_p$, and $\sF_\omega$ induces an automorphism of $\cA$.
\end{lemma}

\begin{proof}
We use a lattice basis of $\Z^V$ which starts with a basis of the saturated radical $\Rad$. For each radical vector $\mathbf b$, we have $n\mathbf b=\sum_{i,a}c_{ia}\mathbf d_{ia}$ by Proposition~\ref{prop:integral-radical}. The prescribed $p$-th and $n$-th powers of $X^{\mathbf b}$ are $x^{\mathbf b}$ and $s^{\mathbf c}$. They are compatible, so B\'ezout's identity determines the scalar, multiplicatively in $\mathbf b$. The other $2h_Q$ exponents, taken modulo $p$, give a basis of the quotient $\cA$; to see this, one multiplies in this basis by the Weyl rule and replaces $p$-th powers by the fixed units. The alternating form on the complement is nondegenerate modulo $p$ by Corollary~\ref{cor:smith}. So the resulting twisted group algebra is central simple of degree $D_p$, since over a splitting field a symplectic basis modulo $p$ gives $h_Q$ ordinary clock and shift pairs. The identities for central powers and puncture monomials (Propositions~\ref{prop:single-mutation} and~\ref{prop:monomials}), together with the regularity of the sweep, make $\sF_\omega$ an automorphism of $\cA$.
\end{proof}

By the Skolem--Noether theorem, there is $\widehat\Lambda\in\cA^\times$ with $\sF_\omega=\Ad\widehat\Lambda$. We call $\widehat\Lambda$ an \textbf{implementer}. It is unique up to a scalar. Let $\Trd$ and $\Nrd$ be the reduced trace and the reduced norm of $\cA$; if $\cA$ is a matrix algebra, then these are the trace and the determinant. We use two traces, one on the representation and one on its endomorphism algebra. The following combinations eliminate the scalar ambiguity:
\begin{align}\label{eq-RC}
\sR_\omega=\frac{(\Trd\widehat\Lambda)^{D_p}}{\Nrd\widehat\Lambda},\qquad\sC_\omega=\Tr_{\mathbf E_p}(\sF_\omega|\cA)=\Trd\widehat\Lambda\cdot\Trd\widehat\Lambda^{-1}.
\end{align}
The last equality follows by splitting $\cA$ and taking the trace of a conjugation. Locally, $\sR_\omega$ equals the $D_p$-th power of the trace of an implementer with determinant one, by~\eqref{eq-intertwiner}.

\begin{lemma}\label{lem:R-regular}
$\sR_\omega$ is regular at the complete point, with Taylor coefficients in $\bk(\omega)$.
\end{lemma}

\begin{proof}
The linear system $\sF_\omega(X_i)\widehat\Lambda=\widehat\Lambda X_i$ has a one-dimensional solution space, both at the complete point and generically. In the monomial basis, the intertwining equations have coefficients in $\bk(\omega)[[s-1]]$. We normalize one coordinate to one, and use a minor of size $D_p^2-1$ which is nonzero at $1$. This produces a solution over that ring. It is invertible, since its value at the complete point is a nonzero intertwiner between irreducible representations. In the regular representation, left multiplication by $\widehat\Lambda^j$ has trace $D_p\Trd(\widehat\Lambda^j)$, as is seen after splitting. The Newton identities give $\Nrd\widehat\Lambda$ over the same ring.
\end{proof}

All calculations in this proof are in characteristic zero. We do not claim that the divisions in them preserve integrality at $p$.

\subsection{The trace on the infinitesimal fiber}\label{subsec-infinitesimal}

The next lemma is the key to the recovery of the determinant. It evaluates $\sC_\omega$ modulo a place $\mathfrak P$ over $p$, where the quantum torus becomes commutative.

\begin{lemma}\label{lem:infinitesimal}
Let $p$ be a sufficiently large prime, and let $\mathfrak P$ be a place of $\bk(\omega)$ over $p$. At $\mathfrak P$, $\sC_\omega$ has integral Taylor coefficients, and
\begin{align}\label{eq-infinitesimal}
\overline{\sC_\omega(s)}=\overline{\Fr^{-1}_{\rm coeff}\sD_{L,n}(s)}^{\,p-1}.
\end{align}
Here $\sD_{L,n}$ is first written as a series in $z-1$, and the variables are then renamed $s-1$. The inverse Frobenius acts only on the residue coefficients. In particular, $\sC_\omega(1)$ is a unit. For a local implementer $\widehat\Lambda$ which is invertible at $1$, both $\Trd\widehat\Lambda$ and $\Trd(\widehat\Lambda^{-1})$ are nonzero there.
\end{lemma}

\begin{proof}
We work over $\mathcal O_{\bk(\omega),\mathfrak P}[[s-1]]$, in the monomial basis of Lemma~\ref{lem:central-simple}. All reductions use the variables $z_{ia}-1$ or $s_{ia}-1$ and the algebraic tangent frame $x_i\dd_{x_i}$ on each torus; no logarithm series is reduced in residue characteristic. We exclude the finitely many rational primes for which one of the following fails: the Taylor coefficients of the fixed point series are integral at $\mathfrak P$, the constant terms $x_v(0)$ and the radical scalars are units, and $1+x_k$ has a unit constant term at each pivot of the fixed sweep. At each mutation, the required factors $1+\omega^jX_k$ are then invertible, because their cyclic product is $1+x_k$ by~\eqref{eq-cyclic-product}. Here $X_k$ denotes the current transported generator. So we may reduce the matrix of $\sF_\omega$ itself.

\emph{The reduced algebra.} Let $\mathbb F$ be the residue field. In characteristic $p$ we have $\bar\omega=1$ and
\[
x_i(s^p)=\bigl(\Fr^{-1}_{\rm coeff}x_i(s)\bigr)^p .
\]
Subtracting these roots in complement coordinates, we see that the reduced algebra is
\begin{align}\label{eq-reduced-algebra}
\mathbb F[[s-1]][\mathsf z_1,\dots,\mathsf z_{2h_Q}]/(\mathsf z_1^p,\dots,\mathsf z_{2h_Q}^p).
\end{align}

\emph{The section $\mathsf z=0$ is fixed.} For an exponent $\mathbf b$, let $\widetilde x^{\,\mathbf b}=\Fr^{-1}_{\rm coeff}x^{\mathbf b}(s)$. In the original generators, the section $\mathsf z=0$ sends $X^{\mathbf b}$ to $\widetilde x^{\,\mathbf b}$. Indeed, on the radical this value and the reduced prescribed scalar have the same $p$-th power, and Frobenius is injective on the coefficient ring. On the other generators, this is precisely the translation used to define $\mathsf z$. The fixed radical equations impose no further relations on the complement variables. Since the classical sweep is defined over the prime field and fixes $x$, it also fixes $\widetilde x$. So the section $\mathsf z=0$ is fixed.

\emph{The tangent action.} The tangent space along the section is that of the leaf, since the radical scalars are fixed and $p\nmid n$. Over the fraction field of the coefficient ring, the induced cotangent map is the transpose of the derivative at that section. In fixed logarithmic complement coordinates, this derivative is the coefficientwise inverse Frobenius of the reduced $\sJ_{L,n}$.

\emph{The trace.} We filter~\eqref{eq-reduced-algebra} by the powers of the ideal $(\mathsf z)$, and triangularize the linear part over an algebraic closure. Linear changes of the $\mathsf z_i$ preserve the ideal of $p$-th powers. If the eigenvalues are $\varepsilon_i$, the graded trace on truncated monomials is
\[
\prod_i(1+\varepsilon_i+\dots+\varepsilon_i^{p-1})=\prod_i(1-\varepsilon_i)^{p-1}.
\]
The graded trace and the total trace agree, which proves~\eqref{eq-infinitesimal}. The assertion at the origin follows from Lemma~\ref{lem:transversality}, after discarding the finitely many primes at which $\sD_{L,n}(0)$ is not a unit.
\end{proof}

\subsection{Eliminating the phases}\label{subsec-phases}

We now compare two links $L_1,L_2$ whose germs agree at infinitely many primes. We denote the two algebra degrees by $D_p^{(1)}$ and $D_p^{(2)}$. Since they are powers of $p$, $D_p^*=\max(D_p^{(1)},D_p^{(2)})$ is a common multiple. Let $\sR^\circ=\sR/\sR(1)$, and similarly for $\sC$.

By the equality of the squared moduli on a complex neighborhood and Lemma~\ref{lem:infinitesimal}, the quotient of the two holomorphic trace powers of degree $D_p^*$ has constant modulus, so it is constant. Normalizing removes this constant, and we get an equality in $\mathbf E_p$,
\begin{align}\label{eq-R-equality}
(\sR^\circ_{1,\omega})^{D_p^*/D_p^{(1)}}=(\sR^\circ_{2,\omega})^{D_p^*/D_p^{(2)}}.
\end{align}
A real slice does not imply this step, as the function $e^{\mathrm iU_1}$ illustrates.

We also have~\eqref{eq-R-equality} for $\omega^{-1}$. Indeed, for large $p$ the Galois closure of $\bk$ is unramified over $p$, while $\Q(\omega)$ is totally ramified there, so the two fields intersect in $\Q$. We apply the automorphism which fixes $\bk$ and inverts $\omega$ to the Taylor coefficients. Here the variables are fixed, and we obtain an equality of holomorphic power series; no antiholomorphic variables occur.

\begin{lemma}\label{lem:opposite}
We have $\sR_\omega\sR_{\omega^{-1}}=\sC_\omega^{D_p}$.
\end{lemma}

\begin{proof}
Reversing the multiplication and fixing the generators identifies the algebra at $\omega^{-1}$ with the opposite algebra at $\omega$. This is compatible with the sweep. To verify this in~\eqref{eq-quantum-mutation}, put $b=Q(k,i)\ne0$ and $Y=[X_iX_k^{[-b]_+}]$. Since $X_kY=\omega^{2b}YX_k$, moving the reversed factors past $Y$ changes their exponents from $-\sgn(b)(2j-1)$ to $\sgn(b)(2|b|-(2j-1))$, which is the required list in reverse order. The opposite implementer corresponds to $\widehat\Lambda^{-1}$ up to a scalar. So the assertion follows from~\eqref{eq-RC}.
\end{proof}

\begin{proof}[Proof of~\eqref{eq-recovery-D}]
Multiplying~\eqref{eq-R-equality} for $\omega$ and for $\omega^{-1}$, and using Lemma~\ref{lem:opposite} and the unique $D_p^*$-th root with constant term one in characteristic zero, we get $\sC^\circ_{1,\omega}=\sC^\circ_{2,\omega}$. We reduce this equality by~\eqref{eq-infinitesimal}. Raising a series with constant term one to the power $p-1$ is injective in characteristic $p$, as one sees by comparing the first homogeneous terms which differ. Applying Frobenius to the coefficients, we get equality of the normalized determinants modulo $\mathfrak P$. A nonzero coefficient difference in $\bk$ cannot vanish modulo places over infinitely many primes. This proves~\eqref{eq-recovery-D}.
\end{proof}

We have used integrality only for $\sC_\omega$ and its normalization.

\subsection{Gaps and flag minors}\label{subsec-gap}

The calculation of the determinant used conjugation on the entire algebra. To read the meridian, we instead compare two different central characters of a single quantum torus. A change of puncture weight is implemented by scaling the generators. We commute this scaling through the sweep, and compute the reduced norm of the resulting conjugation by following a ratio of four flag minors.

We fix a puncture $\mathsf p_i$ and $1\le a<n$. In a lifted triangle $ABC$, listed counterclockwise, with $A$ over $\mathsf p_i$, we choose a \textbf{gap} between two successive vertices on the row with first coordinate $a$. We choose decorations of volume one of the lifted flags, and denote the flag minors by $\Delta_{b_1b_2b_3}$, in cyclic cut order. More precisely, a decoration chooses compatible volume elements on the members of a full flag. With adapted bases of determinant one at the three vertices, the minor $\Delta_{b_1b_2b_3}$ is the determinant of the first $b_1,b_2,b_3$ columns, respectively, in that order. Thus a corner determinant is one. Let $\varpi_r$ be the character of the diagonal torus on the first $r$ columns, that is, the product of its first $r$ entries. We set
\begin{align}\label{eq-gap-ratio}
\mathsf P=\frac{\Delta_{a,b,b'}\,\Delta_{a,b-1,b'+1}}{\Delta_{a+1,b-1,b'}\,\Delta_{a-1,b,b'+1}},\qquad b+b'=n-a,\quad b\ge1,
\end{align}
and we let $\mathbf g$ be the row of its exponents, where we add the exponents at identified vertices when passing to the surface.

\begin{figure}[h]
\centering
\includegraphics{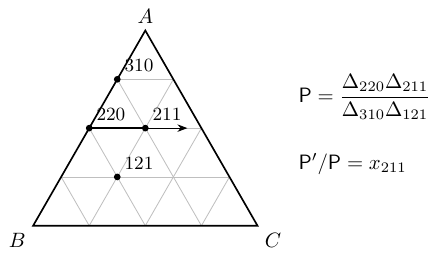}
\caption{The gap at $A$ for $n=4$ and $(a,b,b')=(2,2,0)$. Moving one gap to the right crosses $211$. The vertices $310$ and $121$ give the two denominator minors.}\label{fig:gap}
\end{figure}

The decorations at $B$ and $C$ cancel. At $A$, the weight is $2\varpi_a-\varpi_{a+1}-\varpi_{a-1}=\alpha_a$, with $\varpi_0=\varpi_n=0$. Consequently
\begin{align}\label{eq-cartan}
\mathbf g\,\mathbf d_{jr}^{\mathsf T}=\delta_{ij}\mathsf a_{ar},\qquad\mathsf a_{ar}=2\delta_{ar}-\delta_{a+1,r}-\delta_{a-1,r}.
\end{align}
The contributions are added at all occurrences of a puncture. In particular, the weight is unchanged if $B$ or $C$ also projects to $\mathsf p_i$. For example, the gap in Figure~\ref{fig:gap} has weight $2\varpi_2-\varpi_1-\varpi_3$.

\emph{Local coordinates.} We use the local ensemble formula $x_v=\prod_{v'}\Delta_{v'}^{Q(v,v')}$, on a lifted triangle for a face vertex and on the lifted disk of two faces for an edge vertex. This is the row convention of Lemma~\ref{lem:minors-mutation} for the flag-minor construction~\cite[(218), (223)--(224), (260)--(262)]{GS}. The decoration weights cancel in each row. In a disk with four flags, using the cut order $A,B,C,D$, the row at the current octahedron gives
\begin{align}\label{eq-general-plucker}
x_k=\frac{\Delta_{\mathbf y_{AD}}\Delta_{\mathbf y_{BC}}}{\Delta_{\mathbf y_{AB}}\Delta_{\mathbf y_{CD}}},\qquad\Delta_{\mathbf y_{AC}}\Delta_{\mathbf y_{BD}}=\Delta_{\mathbf y_{AB}}\Delta_{\mathbf y_{CD}}+\Delta_{\mathbf y_{AD}}\Delta_{\mathbf y_{BC}},
\end{align}
with $\mathbf y_{\mathsf i\mathsf j}=\mathbf y+\mathbf e_{\mathsf i}+\mathbf e_{\mathsf j}$. The second equality is the two-dimensional Pl\"ucker relation, after taking the quotient by the columns prescribed by $\mathbf y$; moving the additional columns to the end produces the same total sign in all three products. Rotating a cut past a block of size $r$ introduces the sign $(-1)^{r(n-r)}=(-1)^{(n-1)r}$, which cancels in the row products and in~\eqref{eq-gap-ratio}. This also explains why no globally equivariant decoration is needed at a deformed peripheral point.

These identities hold on the full framed branch. To check the denominators, we note that the initial face minors on each lifted quadrilateral are nonzero at the principal point. In the above notation, a mutation replaces $\Delta_{\mathbf y_{AC}}$ by
\[
\Delta_{\mathbf y_{BD}}=\Delta_{\mathbf y_{AB}}\Delta_{\mathbf y_{CD}}(1+x_k)/\Delta_{\mathbf y_{AC}}.
\]
Inductively, all the new minors are nonzero by regularity, and the ensemble relation propagates to the next inner rows by the two-term exchange identity. Only finitely many flags are involved in the chosen sweep and in the final motion in the fan. So the same argument works on a neighborhood with independent parameters $(U_{ia})_{i,a}$ and arbitrary local decorations.

\emph{Motion inside a fan.} Passing counterclockwise across a vertex $v$ to the next gap gives
\begin{align}\label{eq-gap-motion}
\mathbf g'-\mathbf g=Q(v,\cdot),\qquad\mathsf P'/\mathsf P=x_v .
\end{align}
This was shown in Step 1 of the proof of Lemma~\ref{lem:monomial-values}, where $\mathsf P$ is the ratio~\eqref{eq-fan-ratio}: there $\mathsf P'/\mathsf P$ is exactly the monomial $\prod_{v'}\Delta_{v'}^{Q(v,v')}$, so the exponents of $\mathsf P'/\mathsf P$ form the row $Q(v,\cdot)$. The computation takes place before any of the sides are identified. The reverse motion negates the row and inverts the ratio.

\emph{The scaling isomorphism.} We define $\sca_{\mathbf g}(X_v)=\omega^{2\mathbf g_v}X_v$. This is an isomorphism from the specialization~\eqref{eq-specialized-algebra} at $\dk_{ia}s$ to the one at $s$, where
\begin{align}\label{eq-deck}
(\dk_{ia}s)_{jb}=\omega^{2\delta_{ij}\mathsf a_{ab}}s_{jb}.
\end{align}
Indeed, it fixes the $p$-th powers, and it acts as displayed on the prescribed radical monomials, by~\eqref{eq-cartan}. The $c(n-1)$ changes $\dk_{ia}$ generate the group of deck transformations, since the Cartan matrix $(\mathsf a_{ar})$ has determinant $n$ and $p\nmid2n$. A signed passage in~\eqref{eq-gap-motion} gives $\sca_{\mathbf g'}=\Ad(X_v^{\pm1})\sca_{\mathbf g}$. For any used generator $Y$ transported to the initial algebra, $Y^p=x_v$. Conjugation by a neighbor cycles all its $p$ eigenvalues, so
\begin{align}\label{eq-reduced-norms}
\Nrd Y=x_v^{D_p/p},\qquad\Nrd(1+\omega^jY)=(1+x_v)^{D_p/p}.
\end{align}
The signs use that $p$ is odd. For pivots, the rows are nonzero by the sign calculation after Lemma~\ref{lem:octahedron}. A fan passage may also use an edge which is not a legal flip. For $n>2$, a vertex on it has a neighbor in the interior of an incident face; for $n=2$, cancellation of both pairs of arrows would glue the two incident triangles to a three-punctured sphere. The rows at interior vertices of faces are nonzero as well. So all the required rows are nonzero modulo large primes.

\subsection{An integral calculation in a quadrilateral}

At the end of a flip we must change the gap to one in a new face. The next lemma shows that such a change is given by an integral combination of mutable rows.

\begin{lemma}\label{lem:zero-weight}
The mutable rows of the quadrilateral, with its four sides kept separate, form an integral basis of the lattice of exponent rows with zero decoration weight at all four corners.
\end{lemma}

\begin{proof}
The $(n+3)(n-1)$ columns have weight rank $4(n-1)$ over $\Q$. Indeed, a relation assigns to the corners functions $f_A(i)$, etc., which are zero at $0$ and $n$. An edge forces $f_A(i)=-f_B(n-i)$, and going around the two triangles shows that all four functions coincide. Face minors give $f(i+j)=f(i)+f(j)$ for positive $i,j$ with $i+j<n$, and antisymmetry gives $f=0$. This includes $n=2$. Every mutable row has weight zero.

To see independence and saturation, we put coefficients $\mathbf b$ on the $(n-1)^2$ inner vertices and zero on the outer sides. Suppose that $\mathbf bQ=0$ over either $\Q$ or $\Q/\Z$, using only inner rows. For the diagonal $AC$, we use the columns $(i,j,k)$ of $ABC$ with $i,j>0$. Starting at $k=0$, if the rows of heights at most $k$ vanish, that column equation reduces to
\[
\mathbf b(i-1,j,k+1)=\mathbf b(i,j-1,k+1).
\]
The row starts at the outer side $BC$, hence $\mathbf b$ vanishes all the way to $AC$. We repeat this in the triangle $CDA$. So the kernel vanishes in both coefficient groups. The first one shows, by counting dimensions, that the mutable rows span the kernel of the weight map over $\Q$. The second one says that any rational linear combination of the rows with integral entries has integral coefficients.
\end{proof}

\subsection{Transport of the scaling through a sweep}\label{subsec-commutation}

If the projected face of the gap is not affected by the surface flip, then the flipped diagonal and both face interiors have exponent zero in $\mathbf g$. The scaling commutes with the flip, and $\mathsf P$ is unchanged. Otherwise, we work in the lifted quadrilateral containing the triangle of the gap. We transport the extra row under a mutation at $k$ by
\begin{align}\label{eq-extra-row}
\mathbf g'_k=-\mathbf g_k,\qquad \mathbf g'_i=\mathbf g_i+[\mathbf g_k]_+[Q(k,i)]_+-[-\mathbf g_k]_+[-Q(k,i)]_+\quad(i\ne k).
\end{align}
This preserves its decoration weight when the minors mutate. Indeed, since $\Delta_k\Delta'_k=\mathsf N_++\mathsf N_-$ and $x_k=\mathsf N_+/\mathsf N_-$, the two monomials have identical weights, and
\begin{align}\label{eq-extra-ratio}
\frac{(\Delta')^{\mathbf g'}}{\Delta^{\mathbf g}}=x_k^{[\mathbf g_k]_+}(1+x_k)^{-\mathbf g_k}.
\end{align}
Adding the identified side entries gives the same mutation of the extra row on the surface. The inner pivot is unambiguous, and the contributions to a given identified side column have the same sign, by the observation after Lemma~\ref{lem:octahedron}.

To verify the operator identity, before specialization we adjoin a quantum variable $\mathsf V$ with $\Ad(\mathsf V)=\sca_{\mathbf g}$ on the original generators. By the finite mutation formula, its mutated version pulls back to $\mathsf V\mathsf U_k$. If $\Phi$ denotes this pullback restricted to the original variables, then
\begin{align}\label{eq-scaling-mutation}
\Phi\sca_{\mathbf g'}=\Ad(\sca_{\mathbf g}(\mathsf U_k))\,\sca_{\mathbf g}\Phi .
\end{align}
Only $\sca_{\mathbf g}(\mathsf U_k)$ is specialized. By~\eqref{eq-quantum-mutation}, $\mathsf U_k$ is, up to a power of $\omega$, the product of $X_k^{[\mathbf g_k]_+}$ and $|\mathbf g_k|$ factors $(1+\omega^jX_k)^{-\sgn \mathbf g_k}$. By~\eqref{eq-reduced-norms}, its scaled norm is~\eqref{eq-extra-ratio} raised to the power $D_p/p$. So this calculation does not require a representation of the extended torus.

At the end of the flip, we choose a gap in a new face at the same lifted corner. Its row differs from the transported row by a row of zero weight in the disk. By Lemma~\ref{lem:zero-weight}, the difference is $\mathbf bQ$ for an integral inner $\mathbf b$. Conjugation by the Weyl monomial $X^{\mathbf b}$ effects the adjustment. Its norm is $(x^{\mathbf b})^{D_p/p}$, which is again the required ratio of minors raised to that power: if the old and the new exponents differ by $\mathbf bQ$, then the quotient of the corresponding monomials in the lifted minors is $\prod_vx_v^{b_v}$, by the row formula. The only rows used here are inner rows, so this formula does not require any boundary shear of the disk. The calculation is made before gluing, so distinct lifted flags need never be identified when we evaluate a minor.

\begin{lemma}[Peripheral commutation]\label{lem:peripheral-commutation}
For the initial gap and its scaling, there is $\mathsf E\in\cA^\times$ such that
\begin{align}\label{eq-peripheral-commutation}
\sF_\omega\sca_{\mathbf g}=\Ad(\mathsf E)\sca_{\mathbf g}\sF_\omega,\qquad\Nrd\mathsf E=\mathsf y_{ia}^{D_p/p},\qquad \mathsf y_{ia}=\alpha_a(\mu_i)^{\epsilon_0},
\end{align}
where $\epsilon_0=\pm1$ is the common bundle convention and $\alpha_a(\mu_i)=\mu_{ia}/\mu_{i,a+1}=\exp W_{L,n}(U)_{ia}$, as in~\eqref{eq-UV}. On the right-hand side of the first equality, $\sF_\omega$ acts at $\dk_{ia}s$.
\end{lemma}

\begin{proof}
We compose the preceding operations. We move the chosen gap through each affected lifted quadrilateral, and leave it fixed at the other steps. The point $A$ in the universal cover remains fixed throughout. After the sweep, we move in the fan to the image of the initial gap under the lift of $\varphi$ which fixes the chosen puncture lift and corresponds to the bundle time $\mu_i^{\pm1}$. Such a lift exists because the meridian projects to a generator of the bundle time and fixes that cusp. Changing the lift by the stabilizer would add a power of the page boundary. This choice of lift is made separately at each cusp, for each calculation of a norm. The final row becomes $\mathbf g$ under relabeling.

We now describe the composition rule, with the two central characters distinguished. Let $\cA_j$ and $\cA_j^{\dk}$ be the central specializations transported from the initial weights $s$ and $\dk_{ia}s$ to the $j$-th step. Let $\mathrm H_j\colon\cA_j\to\cA_0$ and $\mathrm H_j^{\dk}\colon\cA_j^{\dk}\to\cA_0^{\dk}$ be the partial pullbacks. At step $j$, the current scaling is an isomorphism $\sca_j\colon\cA_j^{\dk}\to\cA_j$. This holds at the initial step by~\eqref{eq-cartan}. Inductively, the identity for a single operation,
\[
\Phi_j\sca_{j+1}=\Ad(\mathsf E'_j)\,\sca_j\Phi_j^{\dk},\qquad\mathsf E'_j\in\cA_j^\times,
\]
also proves the compatibility on the centers, since the inner automorphism fixes the center. This includes a motion within a seed, for which the two pullbacks are identities. If $\mathrm H_j\sca_j=\Ad(\mathsf E_j)\sca_0\mathrm H_j^{\dk}$, then substitution gives
\[
\mathsf E_0=1,\qquad\mathsf E_{j+1}=\mathrm H_j(\mathsf E'_j)\,\mathsf E_j .
\]
The reduced norm is preserved by these algebra isomorphisms. At a mutation, the possible scalar power of $\omega$ contributes one to the norm, since $p\mid D_p$. The same applies to the Weyl ordering factor in a product of generators. So the norm ratios in the lifted flags multiply to $(\mathsf P_{\rm end}/\mathsf P_{\rm start})^{D_p/p}$.

At the end, all flags other than the chosen one have been transported by the implementing matrix $\mathsf A_i$ of $\mu_i^{\pm1}$. Holding the decoration at the chosen corner fixed is equivalent to applying $\mathsf A_i^{-1}$ to it, and its weight is $\alpha_a$. Writing $\mathsf A_i=\rho(\mu_i)^{\epsilon_1}$ with $\epsilon_1\in\{1,-1\}$ gives $\epsilon_0=-\epsilon_1$.
\end{proof}

\subsection{Descent of the peripheral ratios}\label{subsec-kummer}

We complete the proof of Proposition~\ref{prop:onerank}. We write $\sR=\sR_\omega$ in this subsection.

\begin{lemma}\label{lem:pth-power}
For $\mathsf y=\mathsf y_{1,ia}/\mathsf y_{2,ia}\in\mathbf E^\times$ and every compared prime $p$ which is sufficiently large, $\mathsf y$ is a $p$-th power in $\mathbf E_p$.
\end{lemma}

\begin{proof}
For $\widehat\Lambda=\widehat\Lambda_s$ as in \S\ref{subsec-specialization}, let $\widehat\Lambda_{\dk_{ia}s}$ be its coefficientwise deck transform in the algebra at $\dk_{ia}s$. The algebra at the transformed central character has the same shadow. Its implementer can be chosen by applying $\dk_{ia}$ to the coefficients of $\widehat\Lambda$, since the sweep fixes the constants. After identification by $\sca_{\mathbf g}$, Lemma~\ref{lem:peripheral-commutation} gives $\widehat\Lambda_s=b\,\mathsf E\,\sca_{\mathbf g}(\widehat\Lambda_{\dk_{ia}s})$ for a central scalar $b\in\mathbf E_p^\times$. Indeed, the two sides implement the same automorphism, and the center is $\mathbf E_p$. The reduced norm of the scalar $b$ is $b^{D_p}$. The reduced norm and the reduced trace commute with the deck transform, so~\eqref{eq-peripheral-commutation} and~\eqref{eq-RC} give
\begin{align}\label{eq-R-deck}
\frac{\dk_{ia}\sR}\sR=\mathsf f^{-D_p}\mathsf y_{ia}^{D_p/p},\qquad \mathsf f=\frac{\Trd\widehat\Lambda_s}{b\,\dk_{ia}(\Trd\widehat\Lambda_s)}\in\mathbf E_p^\times .
\end{align}
We divide~\eqref{eq-R-equality} by its deck transform. The normalizing constants cancel, since the deck transformation fixes $\C$. Hence
\[
(\mathsf y_{1,ia}/\mathsf y_{2,ia})^{D_p^*/p}=(\mathsf f_1/\mathsf f_2)^{D_p^*}.
\]
It follows that $\mathsf y$ is a $p$-th power in $\mathbf E_p$ up to a root of unity, and roots of unity in the field are constants, which have $p$-th roots in $\C$.
\end{proof}

\begin{proof}[Proof of~\eqref{eq-recovery-V}]
In the next calculation, $j$ is a single index for the $c(n-1)$ pairs of a cusp and a simple root.

\emph{Kummer descent.} If $\mathsf y\in\mathbf E^\times$ has a $p$-th root in $\mathbf E_p$, this root is an eigenvector for every deck transformation. The monomials $s^{\mathbf b}$, $0\le b_j<p$, form a basis of $\mathbf E_p$ over $\mathbf E$ with distinct characters. Therefore
\begin{align}\label{eq-kummer}
\mathsf y=\widehat z_p^p\prod_jz_j^{b_j},\qquad \widehat z_p\in\mathbf E^\times .
\end{align}
By Lemma~\ref{lem:pth-power}, we can apply this to $\mathsf y=\mathsf y_{1,ia}/\mathsf y_{2,ia}$ for infinitely many $p$. On a normal projective model of $\mathbf E$, we restrict divisors to the union of the supports of $\divi \mathsf y$ and of the $\divi z_j$, which is a finite set. By~\eqref{eq-kummer}, $\divi\widehat z_p$ is supported on the same set. Every integral linear functional on this finite set of divisor coordinates which kills all $\divi z_j$ takes a multiple of $p$ on $\divi \mathsf y$, for infinitely many $p$. So it vanishes on $\divi \mathsf y$. These integral functionals span the rational annihilator of the columns $\divi z_j$, by clearing denominators in any rational basis of that annihilator. Hence $\divi \mathsf y$ belongs to the rational span of the $\divi z_j$. Clearing denominators, we see that some power $\mathsf y^l$ with $l\geq 1$ equals a monomial in the $z_j$ times a constant, since a rational function with zero divisor is constant. Taking local logarithms normalized at the complete point gives $W_{1,n}-W_{2,n}=R_0U$ with a rational matrix $R_0$, where we have absorbed the common sign $\epsilon_0$ into its entries.

\emph{Equivariance.} On the locus with distinct spectrum, the eigenlines can be reordered independently at each cusp without changing the unframed system. So both peripheral maps are equivariant under $(S_n)^c$, first there and then by holomorphic continuation. The $i$-th block is the reflection representation of the $i$-th factor, and the other factors act trivially on it. Between different blocks, every equivariant linear map vanishes, since one factor acts trivially on the source and without invariants on the target. On each block, Schur's lemma gives a scalar. Thus $R_0=\Rshear\otimes I_{n-1}$.

\emph{Independence of the rank.} For $u=(u_1,\dots,u_c)$, we put $\jmath_n u=(u_i\mathbf 1)_i\in\C^{c(n-1)}$, where $\mathbf 1\in\C^{n-1}$ is the vector whose entries are all equal to one. By the uniqueness in Lemma~\ref{lem:local-parametrization}, the point with parameter $\jmath_n u$ is the principal image of the rank-two family. Its ordered meridian logarithms are $\jmath_n w(u)$, where $w$ is the rank-two meridian map. Hence
\begin{align}\label{eq-ranktwo-shear}
w_1(u)-w_2(u)=\Rshear u,
\end{align}
where the subscripts $1,2$ denote the two manifolds. This formula determines every scalar $\mathsf r_i$ independently of $n$, even if rank two itself is omitted from the quantum comparison.
\end{proof}

\begin{remark}
Restriction of the quantum input to the principal locus $U=\jmath_n u$ at the start would give no comparison of the full differentials of~\eqref{eq-recovery-V}. The argument in \S\ref{sec-torsion} uses the transverse derivatives.
\end{remark}

\section{Proof of the rigidity of QHTI}\label{sec-torsion}

In this section we assume the hypotheses of Theorem~\ref{thmQuantum}, and we complete its proof. We pass from adjoint torsions to the lengths of closed geodesics, and then we apply the rigidity theorem of \S\ref{sec-spectrum}. In \S\ref{subsec-peripheral-bases}--\S\ref{subsec-adjacent} we translate Proposition~\ref{prop:onerank} into equalities of higher torsions of the two exteriors, with respect to a simultaneous change of the peripheral bases. In \S\ref{subsec-fillings} we evaluate them on Dehn fillings. In \S\ref{subsec-four-fillings} we compare four fillings, and in \S\ref{subsec-directions} we vary the filling directions independently to recover the primitive multiplier germs.

We often write $M,M'$ for the two exteriors and use primes on their data; when both appear as subscripts, we use $1,2$. All $c$ cusps of each exterior are ordered as in the theorem. By~\eqref{eq-ranktwo-shear}, the two rank-two peripheral functions satisfy $w-w'=\Rshear u$.

\subsection{Peripheral bases in higher torsion}\label{subsec-peripheral-bases}

We take the rank-two deformation $\rho(u)$ on a polydisk $\mathbb D$ at zero. As in \S\ref{subsec-jets}, we choose a holomorphic representative on the character germ, and we pull it back by $t_i=u_i^2$, using the page slopes. We choose the signs of the commuting lifts of $\beta_i$ and $\mu_i$ such that they are unipotent at zero, and let $\mathsf X_i$ and $\mathsf Z_i$ be their logarithms on the branch at one. They are traceless, and $\mathsf X_i$ is nonzero nilpotent at zero. As $\mathsf X_i$ is cyclic, $\mathsf Z_i=\psi_i\mathsf X_i$ with $\psi_i$ holomorphic on the unframed germ. In particular,
\begin{align}\label{eq-psi-i}
w_i(u)=u_i\psi_i(u_1^2,\dots,u_c^2),\qquad \kappa_i=\psi_i(0)=\frac{\trans(\mu_i)}{\trans(\beta_i)}\notin\R .
\end{align}
Here the subscript $i$ denotes a cusp, and $\trans(\delta)\in\C$ denotes the translation by which a peripheral element $\delta$ of the complete holonomy acts, if the cusp is placed at $\infty$ in the upper half-space. Another normalization multiplies all translations at this cusp by the same number, so $\kappa_i$ is well defined. The numbers $\kappa_i$ and the first jets of the functions $\psi_i$ are those of~\eqref{eq-XaZa} for the basis $\mathfrak m_i=\beta_i$, $\mathfrak l_i=\mu_i$ of the peripheral group.

For $j\ge1$, let $E_j=\Sym^{2j}\rho(u)$. Under $\mathfrak{sl}_2\simeq\Sym^2\C^2$, let $\operatorname{quad}(\mathsf X_i)$ be the binary quadratic form corresponding to $\mathsf X_i$. The vector $\mathbf q_{ij}=\operatorname{quad}(\mathsf X_i)^j$ is fixed by both peripheral elements. It is nonzero on one polydisk for all $j$, since we only need that every $\mathsf X_i$ is nonzero. At a generic point and at zero, it spans the peripheral invariant line. We will also have this property at every sufficiently long hyperbolic filling. For $\star=\beta,\mu$ we put
\begin{align}\label{eq-Leta}
\mathfrak B_{\star,j}\colon\C^c\to H_1(M;E_j),\quad\mathbf e_i\mapsto(\mathrm{in}_i)_*[\mathbf q_{ij}\otimes\star_i],\qquad\Sigma_j=\mathfrak B_{\beta,j}^{-1}\mathfrak B_{\mu,j},
\end{align}
where $\mathrm{in}_i$ includes the $i$-th boundary torus. These maps are invertible as germs by~\cite[Props.~5.9--5.10]{MFP}. In degree two, we use the same invariant vectors tensored with the boundary tori. Let $\tor^\star_j$ denote the torsion in the convention of~\cite{MFP}.

For slopes $\mathfrak a_i=P_i\mu_i+q_i\beta_i$, let $P=\diag(P_i)$ and $\mathsf q=\diag(q_i)$, and write
\begin{align}\label{eq-Deltaj}
\mathsf G_j(P,\mathsf q)=\det(\Sigma_jP+\mathsf q).
\end{align}
Changing the basis in degree one gives
\begin{align}\label{eq-basis-change}
\left(\frac{\tor^{\mathfrak a}_j(u)}{\tor^\beta_j(0)}\right)^2=\left(\frac{\tor^\beta_j(u)}{\tor^\beta_j(0)}\right)^2\mathsf G_j(P,\mathsf q)^{-2}.
\end{align}
In this convention, the determinant in chain degree $k$ has exponent $(-1)^k$. Scaling $\mathbf q_{ij}$ cancels between degrees one and two. The change matrix in degree one is $\Sigma_jP+\mathsf q$, because its $i$-th column is the sum of $P_i$ times the $i$-th column of $\Sigma_j$ and $q_i\mathbf e_i$. We do not assume that the meridian class at one cusp is supported on just one basis vector.

At completeness, $\Sigma_j(0)=\diag(\kappa_i)$. Indeed, on $E_j$ the actions at the cusp $i$ are $\exp\mathsf n$ and $\exp(\kappa_i\mathsf n)$ for one nilpotent Jordan block $\mathsf n$. We choose $b$ with $\mathsf nb=\mathbf q_{ij}(0)$, so that $\mathsf n^2b=0$. The boundary of the torus square with coefficient $b$ gives the relation $\mathbf q_{ij}(0)\otimes(\mu_i-\kappa_i\beta_i)=0$ in twisted homology. Hence $\mathsf G_j(P,\mathsf q)(0)\neq0$ for each integral slope system whose slope is nonzero on every torus. This is a statement about germs for each $j$.

\subsection{The adjoint system on the principal locus}

For $\rho_n=\Sym^{n-1}\rho(u)$, the ordered logarithms are $\jmath_n u$. By the Clebsch--Gordan decomposition, with the trivial summand removed from the endomorphism representation,
\begin{align}\label{eq-clebsch}
\Ad\rho_n\simeq\bigoplus_{j=1}^{n-1}E_j,\qquad \Tor^\beta_n(u)=\pm\prod_{j=1}^{n-1}\tor^\beta_j(u).
\end{align}
Here $\Tor^\beta_n$ is the adjoint torsion in the page basis obtained by using $\mathbf q_{ij}$ in these summands. A change of the invariant basis cancels in homology, and a change of the coefficient basis cancels by the vanishing of the Euler characteristic.

\begin{lemma}\label{lem:adjoint-torsion}
At any rank $n$ to which Proposition~\ref{prop:onerank} applies, we have
\[
\left(\frac{\Tor^\beta_{1,n}(u)}{\Tor^\beta_{1,n}(0)}\right)^2=\left(\frac{\Tor^\beta_{2,n}(u)}{\Tor^\beta_{2,n}(0)}\right)^2 .
\]
\end{lemma}

\begin{proof}
For fixed $n$, we first work at small generic $u$ with distinct page-boundary eigenvalues. The required page regularity of the adjoint system follows from~\eqref{eq-clebsch} and the peripheral homology bases in~\cite[Prop.~5.10]{MFP}. The fiber invariants vanish by irreducibility. The Killing form identifies the adjoint system with its dual, so $H_0$ of the fiber also vanishes. The exponent in the chain torsion of Kitayama--Terashima~\cite[\S3.1]{KT} is $(-1)^{k+1}$, which is the opposite of the exponent in~\eqref{eq-basis-change}. Thus~\cite[Thm.~3.9]{KT} gives, for the two links $a=1,2$,
\begin{align}\label{eq-KT}
\bigl(\Tor^\beta_{a,n}(u)\bigr)^{-1}=\pm\lim_{y\to1}\frac{\det\bigl(y\varphi_*-I\,|\,H_1(\fS;\Ad\rho_{a,n})\bigr)}{(y-1)^{c(n-1)}}.
\end{align}
The monodromy includes the identification of the coefficients by the stable letter. The Kronecker pairing and the Killing form identify its dual with the induced pullback on $H^1$, and transposition leaves the characteristic polynomial unchanged.

For simple boundary spectra, forgetting the ordered flags is a local isomorphism. The tangent space of the fiber character variety is $H^1(\fS;\Ad\rho_{a,n})$, by the cocycle description of deformations modulo conjugation. Under this identification, the pullback is the derivative of the classical monodromy map, or its inverse, according to the convention. The quotient by the tangent space of the leaf has dimension $c(n-1)$ and carries the identity, since the peripheral functions are fixed. The leaf map $\sJ$ is symplectic, so $\det(I-\sJ^{-1})=\det(I-\sJ)$. Removing the quotient factor in~\eqref{eq-KT} gives $\sD_{a,n}(\jmath_n u)$. Both sides extend to units at zero, by Lemma~\ref{lem:transversality} and~\cite[Prop.~5.10]{MFP}. Normalization removes the signs, and equality is unchanged on taking reciprocals. So the result follows from~\eqref{eq-recovery-D}.
\end{proof}

\subsection{The simultaneous change of basis}

\begin{lemma}\label{lem:simultaneous}
For $P_n=P\otimes I_{n-1}$ and $\mathsf q_n=\mathsf q\otimes I_{n-1}$, we have
\begin{align}\label{eq-simultaneous}
\det\bigl(P_n\,dW_n(U)+\mathsf q_n\bigr)=\prod_{j=1}^{n-1}\mathsf G_j(P,\mathsf q)\qquad\text{at }U=\jmath_n u .
\end{align}
Here $W_n$ is differentiated in all variables before restriction to the principal locus.
\end{lemma}

\begin{proof}
For small generic $u$, let $\mathfrak h=\bigoplus_i\mathfrak h_i$ be the sum of the invariant Cartan subalgebras of the boundary holonomies. For $\star=\beta,\mu$, we define
\[
\mathfrak B_\star\colon\mathfrak h\to H_1(M;\Ad\rho_n),\qquad(Y_i)_i\mapsto\sum_i(\mathrm{in}_i)_*[Y_i\otimes\star_i].
\]
In the decomposition~\eqref{eq-clebsch}, if we group the lines by $j$, then $\mathfrak B_\beta^{-1}\mathfrak B_\mu$ is the direct sum of the matrices $\Sigma_j$. The dual map $\mathfrak B_\star^*$ evaluates a cocycle on the boundary curves, and takes the Cartan component by means of the Killing form. Indeed, for simple page spectrum, all off-diagonal characters have zero torus cohomology. In the diagonal basis, the Cartan component records the diagonal logarithmic derivatives, since an infinitesimal change of the eigenbasis contributes only a commutator. Consequently
\[
dW_n(\jmath_n u)=\Upsilon\,\mathfrak B_\mu^*(\mathfrak B_\beta^*)^{-1}\Upsilon^{-1},
\]
where $\Upsilon\colon\mathfrak h^*\to\C^{c(n-1)}$ uses the Killing form and takes simple root coordinates separately at each cusp. Here $dU$ is an isomorphism, by the local coordinate theorem and simple spectrum. The map $\Upsilon$ intertwines multiplication by $P_i$ and $q_i$ on the $i$-th cusp with the corresponding block actions of $P_n$ and $\mathsf q_n$. So the determinant on the left-hand side of~\eqref{eq-simultaneous} is
\[
\prod_{j<n}\det(P\Sigma_j^{\mathsf T}+\mathsf q)=\prod_{j<n}\mathsf G_j(P,\mathsf q).
\]
By holomorphicity, the formula also holds at completeness.
\end{proof}

For example, with two cusps and $\Sigma=\Sigma_j$, the individual determinant is
\[
(P_1\Sigma_{11}+q_1)(P_2\Sigma_{22}+q_2)-P_1P_2\Sigma_{12}\Sigma_{21}.
\]
One would lose the second term by treating the two cusps as independent one-cusp torsion problems.

\subsection{Quotients at adjacent ranks}\label{subsec-adjacent}

We call a system $\mathfrak s=(P,\mathsf q)$ \textbf{admissible} when $P_i>0$, the coefficients are integral, $\mathsf q'=\mathsf q+P\Rshear$ is integral, and all pairs $(P_i,q_i)$ and $(P_i,q'_i)$ are primitive. Let $\mathfrak a$ and $\mathfrak a'$ denote the two slope systems. The derivative of~\eqref{eq-recovery-V} gives
\[
P_n\,dW_n+\mathsf q_n=P_n\,dW'_n+\mathsf q'_n .
\]
By Lemma~\ref{lem:simultaneous}, the products over $j<n$ of the $\mathsf G_j(P,\mathsf q)$ and of the $\mathsf G'_j(P,\mathsf q')$ agree at every compared rank $n\in\cN$. We set
\begin{align}\label{eq-I}
\mathcal I=\{j\mid j,j+1\in\cN\}.
\end{align}
Taking the quotient at the ranks $j+1$ and $j$ gives equality of the individual determinants for $j\in\mathcal I$. The corresponding quotient of Lemma~\ref{lem:adjoint-torsion}, together with~\eqref{eq-clebsch}, gives equality of the squared normalized torsions in the page basis. By~\eqref{eq-basis-change}, we get
\begin{align}\label{eq-torsion-equality}
\left(\frac{\tor^{\mathfrak a}_j(u)}{\tor^\beta_j(0)}\right)^2=\left(\frac{(\tor'_j)^{\mathfrak a'}(u)}{(\tor'_j)^{\beta'}(0)}\right)^2\qquad(j\in\mathcal I).
\end{align}
No ordering of the eigenvalues of $dW_n$ is involved.

\subsection{Simultaneous evaluation on Dehn fillings}\label{subsec-fillings}

We call a sequence of admissible systems \textbf{long} if every slope length on both sides tends to infinity in fixed horotori. By~\eqref{eq-ranktwo-shear}, the two filling equations coincide:
\begin{align}\label{eq-filling}
Pw(u)+\mathsf qu=Pw'(u)+\mathsf q'u=2\pi\mathrm i\,\mathbf 1 ,
\end{align}
where $\mathbf 1=(1,\dots,1)\in\C^c$. To justify the uniform choice of a small solution $u_{\mathfrak s}$, we divide the $i$-th row by $P_i\kappa_i+q_i$. Its left-hand side becomes
\[
u_i\bigl(1+\mathsf l_i(\psi_i(u^2)-\kappa_i)\bigr),\qquad \mathsf l_i=P_i/(P_i\kappa_i+q_i).
\]
All $\mathsf l_i$ lie in a fixed compact disk, because $\kappa_i$ is nonreal. The Jacobian at zero is the identity for every choice in this compact set. So the inverse function theorem with parameters gives a common neighborhood of zero for the right-hand sides, which tend to zero on long systems. In particular, $u_{\mathfrak s}\to0$. By hyperbolic Dehn surgery, the small solutions give the complete holonomies of the closed hyperbolic fillings for sufficiently long slopes~\cite[\S5]{MFP}. We denote these fillings by $\mathcal Y_{1,\mathfrak s}$ and $\mathcal Y_{2,\mathfrak s}$, and we call the cores of the attached solid tori the \textbf{filling cores}.

We choose integers $P_i^*,q_i^*$ with $P_iq_i^*-q_iP_i^*=1$. The dual curve $P_i^*\mu_i+q_i^*\beta_i$ has logarithm
\begin{align}\label{eq-core-length}
P_i^*w_i+q_i^*u_i=\frac{2\pi\mathrm iP_i^*+u_i}{P_i}.
\end{align}
This gives the core length up to sign and $2\pi\mathrm i\Z$. The integer $P_i^*$ on the other side may differ, but the real length, taken with positive sign, is identical. We will cancel the real parts only; the rotations will be removed separately on each side.

\begin{lemma}[A common filling point]\label{lem:filling-point}
Every sufficiently long admissible $\mathfrak s$ gives a point $u_{\mathfrak s}$ at which~\eqref{eq-torsion-equality} holds with finite nonzero values for all $j\in\mathcal I$. The length requirement is independent of $j$.
\end{lemma}

\begin{proof}
For each $j$, we extend the identity~\eqref{eq-torsion-equality} meromorphically to $\mathbb D$ before we evaluate it. A finite cellular complex over the field of meromorphic functions, and the cycles $\mathbf q_{ij}\otimes\mathfrak a_i$ and $\mathbf q_{ij}\otimes[\dd_iM]$ on the boundary tori $\dd_iM$, give a quotient of determinants. These cycles form homology bases over this field, because they do so near zero for this fixed $j$ and $\mathfrak s$. The representatives and the cycles exist on the same polydisk for all $j$. The identity theorem for meromorphic functions applies to each equality separately.

At $u_{\mathfrak s}$, the even symmetric powers factor through the closed holonomy in ${\rm PSL}_2(\C)$, with no spin condition. By~\cite[Cor.~2.2]{MFPtw}, Zariski density and self-duality, they are acyclic on each closed filling. On each solid torus and its boundary, only the zero weight of the loxodromic core contributes to homology. It is spanned by $\mathbf q_{ij}(u_{\mathfrak s})$, since the peripheral image is cyclic and this vector is invariant and nonzero. The Mayer--Vietoris sequence gives isomorphisms
\[
\bigoplus_iH_k(\dd_iM;E_j)\simeq H_k(M;E_j)\oplus\bigoplus_iH_k(D^2\times S^1;E_j).
\]
In degree one, the slopes span the kernel of the projection to the solid tori, and the dual curves map to a basis there. In degree two, the boundary classes give a basis on $M$. Hence the homology of the exterior has dimensions $(0,c,c,0)$, which are exactly the generic dimensions, with the claimed bases. Consequently the chain ranks have their generic values. Taking minors which are nonzero at $u_{\mathfrak s}$ gives a local unit representing the meromorphic torsion there. The proof on $M'$ is identical. Only the rank-two polydisk and the hyperbolicity of the filling are needed uniformly in $j$; the nonvanishing minors may depend on $j$ and $\mathfrak s$.
\end{proof}

\subsection{Comparison of two pairs of fillings}\label{subsec-four-fillings}

For a closed hyperbolic three-manifold $\mathcal Y$, let $\tor_j(\mathcal Y)$ be its torsion in dimension $2j+1$. From now on, we count closed geodesics with orientation, unless we say otherwise. So an \textbf{oriented primitive geodesic} corresponds to a conjugacy class of primitive loxodromic elements of the fundamental group, and the opposite orientation corresponds to the class of the inverse elements. These two classes are different, and they have the same complex length. Hence every unoriented primitive geodesic gives exactly two oriented ones, with the same value of $\zeta_{\mathfrak c}$ below.

For an oriented primitive geodesic $\mathfrak c$, we put $\zeta_{\mathfrak c}=e^{-\cl_{\mathfrak c}}$, where the complex length $\cl_{\mathfrak c}$ has positive real part and is defined modulo $2\pi\mathrm i$. We call $\zeta_{\mathfrak c}$ the \textbf{contracting multiplier} of $\mathfrak c$. For $j\ge3$ we set
\begin{align}\label{eq-Sj}
\sS_j(\mathcal Y)=\sum_{\mathfrak c}\log|1-\zeta_{\mathfrak c}^j|,\qquad\mathfrak M(\mathcal Y)=\sum_{\mathfrak c}(\delta_{\zeta_{\mathfrak c}}+\delta_{\bar \zeta_{\mathfrak c}}).
\end{align}
In both sums, $\mathfrak c$ runs over all oriented primitive geodesics of $\mathcal Y$. The notation $\mathcal Y^\circ$ in $\sS_j$ and $\mathfrak M$ means that we omit both orientations of each filling core from the sum on $\mathcal Y$. We also use $\mathfrak M$ for the complete cusped metric. These are locally finite measures on the punctured unit disk, and $\int\log|1-\zeta^j|\,d\mathfrak M(\mathcal Y)=2\sS_j(\mathcal Y)$ for $j\ge3$. By the geodesic counting bound in~\cite[Lem.~6.3 and Prop.~6.20]{MFP}, the sums for $\sS_j$ converge absolutely for $j\ge3$, and they tend to zero as $j\to\infty$. Taking successive quotients in the formula of M\"uller for closed manifolds~\cite{Mue}, in the form of~\cite[Thm.~7.4, Lem.~7.6]{MFP}, we get for $j\ge3$
\begin{align}\label{eq-muller}
\log\left|\frac{\tor_j(\mathcal Y)}{\tor_{j-1}(\mathcal Y)}\right|=\sS_j(\mathcal Y)-\frac{2j}\pi\Vol(\mathcal Y).
\end{align}
Because of the modulus, the choice of sign of the rotation angle is immaterial here.

Let $\mathfrak a^{(a)}$ denote the slope system on the exterior $a=1,2$. For $1\le i\le c$, let $\cl_{a,\mathfrak s,i}$ be the complex length, with positive real part, of the $i$-th filling core of $\mathcal Y_{a,\mathfrak s}$, that is, of the core of the solid torus which is attached at the $i$-th cusp. Let
\[
\ell_{\mathfrak s}=\sum_{i=1}^c\Ree\cl_{a,\mathfrak s,i}
\]
be the total length of the $c$ filling cores, where every core is counted once, without orientation. It is independent of $a$ by~\eqref{eq-core-length}. By~\cite[Lem.~5.12]{MFP}, at the points of Lemma~\ref{lem:filling-point},
\begin{align}\label{eq-filling-torsion}
\tor_j(\mathcal Y_{a,\mathfrak s})=\pm\tor^{\mathfrak a^{(a)}}_{a,j}(u_{\mathfrak s})\prod_{i=1}^c\prod_{b=1}^j(e^{b\cl_{a,\mathfrak s,i}}-1)(e^{-b\cl_{a,\mathfrak s,i}}-1).
\end{align}
Indeed, the degree-one Mayer--Vietoris matrix in the slope and dual bases is block triangular with determinant one up to sign, and the nonzero weights on the solid tori give the displayed factors. The logarithm of the absolute value of the pair with $b=j$ for the core $i$ is $j\Ree \cl_{a,\mathfrak s,i}+2\log|1-e^{-j\cl_{a,\mathfrak s,i}}|$. For sufficiently long fillings, the cores are embedded primitive geodesics, and they are pairwise distinct as unoriented geodesics, by hyperbolic Dehn surgery. The two orientations of the core $i$ give two equal summands $\log|1-e^{-j\cl_{a,\mathfrak s,i}}|$ in $\sS_j(\mathcal Y_{a,\mathfrak s})$. So the second term removes precisely these two summands. The first terms $j\Ree\cl_{a,\mathfrak s,i}$ of all cores have the sum $j\ell_{\mathfrak s}$, and we obtain
\begin{align}\label{eq-four}
\log\left|\frac{\tor^{\mathfrak a^{(a)}}_{a,j}(u_{\mathfrak s})}{\tor^{\mathfrak a^{(a)}}_{a,j-1}(u_{\mathfrak s})}\right|=\sS_j(\mathcal Y^\circ_{a,\mathfrak s})-\frac{2j}\pi\Vol(\mathcal Y_{a,\mathfrak s})-j\ell_{\mathfrak s}.
\end{align}

We fix two sufficiently long admissible systems $\mathfrak s,\mathfrak r$, and write
\[
\Alt_{\mathfrak s,\mathfrak r}f=f_{1,\mathfrak s}-f_{2,\mathfrak s}-f_{1,\mathfrak r}+f_{2,\mathfrak r}
\]
for the alternating sum. For every $j\in \mathcal I_*=\{j\ge3\mid j-1,j\in\mathcal I\}$, equation~\eqref{eq-torsion-equality} in degrees $j$ and $j-1$ implies that the alternating sum of the left-hand side of~\eqref{eq-four} is zero. The normalizations at $0$ cancel, and so do the real core terms. Thus
\begin{align}\label{eq-alternating}
\Alt_{\mathfrak s,\mathfrak r}\sS_j(\mathcal Y^\circ)=\frac{2j}\pi\,\Alt_{\mathfrak s,\mathfrak r}\Vol(\mathcal Y).
\end{align}
The set $\mathcal I_*$ has the same property as $\cN$: for every $b\ge1$ it contains $b$ consecutive integers. In particular, it is unbounded. We divide by $j$ and let $j\to\infty$ along $\mathcal I_*$, with $\mathfrak s,\mathfrak r$ fixed. The volume difference vanishes, and hence so does the left-hand side of~\eqref{eq-alternating} for each $j\in \mathcal I_*$.

\begin{lemma}\label{lem:measure}
The signed measure $\mathfrak M(\mathcal Y^\circ_{1,\mathfrak s})-\mathfrak M(\mathcal Y^\circ_{2,\mathfrak s})$ is independent of the sufficiently long admissible system $\mathfrak s$.
\end{lemma}

\begin{proof}
Let $\mathfrak M_0=\Alt_{\mathfrak s,\mathfrak r}\mathfrak M(\mathcal Y^\circ)$. It is invariant under complex conjugation, its support accumulates only at zero, and $\int|\zeta|^3\,d|\mathfrak M_0|<\infty$. Suppose that it is nonzero, and let $r_0<1$ be the largest radius in its support. Expanding $\log|1-\zeta^j|$, we get for $j\in \mathcal I_*$ tending to infinity
\[
0=\int\log|1-\zeta^j|\,d\mathfrak M_0=-\int \zeta^j\,d\mathfrak M_0+O\Bigl(r_0^{2j-3}\int|\zeta|^3\,d|\mathfrak M_0|\Bigr),
\]
where the moment is real by symmetry. We divide by $r_0^j$. The contribution of $|\zeta|<r_0$ tends to zero, by dominated convergence with majorant $(|\zeta|/r_0)^3$. It follows that
\[
\sum_{|\zeta|=r_0}\mathfrak M_0(\{\zeta\})(\zeta/r_0)^j\to0\qquad(j\in \mathcal I_*,\ j\to\infty).
\]
We spell out why convergence along $\mathcal I_*$ suffices. Let $\mathbf z_1,\dots,\mathbf z_m$ be the distinct phases on this circle, and let $b_1,\dots,b_m$ be their signed masses. We choose starting indices $k\to\infty$ of blocks of length at least $m$ in $\mathcal I_*$. At the indices $k,\dots,k+m-1$, the preceding limits say that
\[
(\mathbf z_l^{\,r})_{\substack{0\le r<m\\1\le l\le m}}\,(b_l\mathbf z_l^{\,k})_{l=1}^m\to0 .
\]
The fixed Vandermonde matrix is invertible, and the phases have modulus one. Hence every $b_l$ is zero, which is a contradiction.
\end{proof}

\subsection{Varying the directions independently}\label{subsec-directions}

We now pass from the fillings back to the cusped manifolds. Lemma~\ref{lem:measure} compares the complex lengths of the oriented primitive geodesics at the points $u_{\mathfrak s}$, up to complex conjugation. These points accumulate at the complete structure along many directions, and this is enough to recover the nonconstant lengths as germs of functions of $u$. The next proposition is the key input for the proof of Theorem~\ref{thmQuantum}. In contrast to the result of~\cite{MFP} at the complete structure, it distinguishes a multiplier from its complex conjugate, because the former varies holomorphically and the latter antiholomorphically.

\begin{proposition}\label{prop:multipliers}
Under the hypotheses of Theorem~\ref{thmQuantum}, the two exteriors have the same multisets of nonconstant holomorphic germs of contracting multipliers of oriented primitive geodesics in the page variables $u$. Multiplicities are retained, and there is no ambiguity by complex conjugation.
\end{proposition}

\begin{proof}
We choose a bounded interval of positive real lengths with positive lower endpoint, such that neither endpoint is in either complete spectrum. By geometric convergence under Dehn filling, for all sufficiently long slopes the oriented primitive geodesics whose real length lies in this interval are exactly the continuations of the finitely many such classes in the corresponding exterior~\cite[Props.~6.15--6.16, Lem.~6.18 and proof of Thm.~6.5]{MFP}. The real lengths of all filling cores are outside the interval. For this window, Lemma~\ref{lem:measure} and the limit along any sequence of long admissible slopes give
\[
\mathfrak M(\mathcal Y^\circ_{1,\mathfrak s})-\mathfrak M(\mathcal Y^\circ_{2,\mathfrak s})=\mathfrak M(M_1)-\mathfrak M(M_2)
\]
after restriction to the associated annulus. This follows by weak convergence of finite atomic measures in the window; no infinite sums are exchanged.

The loxodromic eigenvalues are simple, so the continued multipliers $\zeta_{\mathfrak c}$ are holomorphic near zero. For $a=1,2$, let $\Pi_a(u,y)=\prod_{\mathfrak c}(y-\zeta_{\mathfrak c}(u))$ be the product over all oriented primitive geodesics $\mathfrak c$ of the exterior $a$ whose real length at the complete structure lies in the chosen interval, let the bar conjugate the coefficients at a given point, and put $\widehat\Pi_a(u,y)=\Pi_a(u,y)\overline{\Pi_a(u,y)}$. The identity of measures becomes
\begin{align}\label{eq-Theta}
\widehat\Pi_1(u_{\mathfrak s},y)\,\widehat\Pi_2(0,y)=\widehat\Pi_2(u_{\mathfrak s},y)\,\widehat\Pi_1(0,y).
\end{align}

\emph{From fillings to germs.} To deduce an identity of real analytic germs, we choose integers $d_i>0$ such that all $d_i\mathsf r_i$ are integers, and we choose independent integers $\mathsf m_i$ and positive real numbers $\theta_i$. For $l\ge1$, we take
\begin{align}\label{eq-slopes}
P_i=d_i^2\mathsf k_i,\qquad q_i=1+d_i\mathsf k_i\mathsf m_i,\qquad q'_i=1+d_i\mathsf k_i(\mathsf m_i+d_i\mathsf r_i),\qquad \mathsf k_i=\lfloor l\theta_i\rfloor .
\end{align}
For large $l$, every $\mathsf k_i$ is positive. All prime factors of $P_i$ divide $d_i\mathsf k_i$, so the two slopes at each cusp are primitive. They satisfy $q'_i-q_i=P_i\mathsf r_i$, and they give a long sequence of admissible systems. As $l\to\infty$, we have by~\eqref{eq-filling} and~\eqref{eq-psi-i}
\begin{align}\label{eq-limit-directions}
lu_{\mathfrak s,i}\longrightarrow\frac{2\pi\mathrm i}{\theta_id_i^2(\kappa_i+\mathsf m_i/d_i)}.
\end{align}
In each complex coordinate, the limits contain rays on infinitely many distinct real lines, and their product is real Zariski dense: hold all but one variable fixed, use polynomial uniqueness on each ray and then on infinitely many lines, and repeat in every variable. A first nonzero homogeneous term of any coefficient difference in~\eqref{eq-Theta} would vanish on this product, since after multiplication by the corresponding power of $l$ all higher terms tend to zero. Thus~\eqref{eq-Theta} holds as an identity of germs in $u$. The independent positive scales $\theta_i$ are needed here. Infinitely many directions on each axis, tested only one axis at a time, would not detect a mixed term.

\emph{Separating conjugates.} We complexify the identity of germs by treating $u$ and $\bar u$ as independent tuples $u$ and $\widetilde u$. In the polynomial ring in $y$ over $\Frac\C\{u,\widetilde u\}$, a nonconstant factor $y-\zeta(u)$ cannot equal a factor which depends only on $\widetilde u$, or a factor with a constant root. So unique factorization gives the desired matching. We exhaust the positive length axis by such windows.
\end{proof}

All the ingredients for Theorem~\ref{thmQuantum} are now available. It remains to translate the multiplier germs into the pairs which form the infinitesimal length spectrum in the page coordinates, and to use the results of \S\ref{sec-spectrum}. This also settles Question~\ref{que:rigidity}.

\begin{theorem}[Rigidity of QHTI]\label{thm:separation}
Under the hypotheses of Theorem~\ref{thmQuantum}, the infinitesimal length spectra of $L$ and $L'$ agree in the page coordinates, that is, the sets $\cJ(S^3\setminus L)$ and $\cJ(S^3\setminus L')$ agree under the isomorphism which takes $dt_i$ to $dt'_i$, where $t_i$ and $t'_i$ are the coordinates~\eqref{eq-ti} of the page slopes $\beta_i$ and $\beta'_i$. There is an orientation-preserving isometry of the complements which takes each $\beta_i$ to $\pm\beta'_i$ at its prescribed cusp.
\end{theorem}

\begin{proof}
The contracting multiplier is a holomorphic function of the unframed variables $t_i=u_i^2$, since the loxodromic eigenvalues are simple. A primitive loxodromic element $\mathsf g$ represents an oriented primitive geodesic; let $\zeta_{\mathsf g}$ be its contracting multiplier. By~\eqref{eq-F-length}, we have $F_{\mathsf g}=2+\zeta_{\mathsf g}+\zeta_{\mathsf g}^{-1}$. In particular, $\mathsf g$ and $\mathsf g^{-1}$ give the same function, so the orientation plays no role in $\cJ$. So every nonzero differential of $F_{\mathsf g}$ comes from a nonconstant multiplier germ, and Proposition~\ref{prop:multipliers} identifies each such differential together with the value $F_{\mathsf g}(\chi)$. Discarding repetitions, we get equality of the sets~\eqref{eq-JM} in the page coordinates. Now we apply Corollary~\ref{cor:slopes}.
\end{proof}

\begin{corollary}\label{cor:interval}
For two hyperbolic fibered link complements with the same number of cusps and a fixed ordering, which are not related by an orientation-preserving isometry, there is an integer $b$ such that every interval of $b$ consecutive ranks contains a rank at which the germs differ at all but finitely many admissible primes.
\end{corollary}

\begin{proof}
Otherwise, for every $b\ge1$ there would be $b$ consecutive ranks at each of which the germs agree at infinitely many primes. So the set $\cN$ of all ranks at which the germs agree at infinitely many primes would have the property in Theorem~\ref{thmQuantum}, which contradicts Theorem~\ref{thm:separation}.
\end{proof}

\section{Page slopes, meridians and arbitrary link exteriors}\label{sec-exterior}

In this section we discuss the topology of the page slopes, and we prove Theorem~\ref{thmExterior}. In \S\ref{subsec-ambiguity} we show that the isometry of Theorem~\ref{thm:separation} need not preserve the meridians. In \S\ref{subsec-pages} and \S\ref{subsec-finite-choice} we extend Theorem~\ref{thm:separation} to fibrations of a link exterior which need not come from the open book of the given embedding, and we make a finite choice of such fibrations. For an exterior which does not fiber in this way, we drill auxiliary components. In \S\ref{subsec-homology} we give a condition in first homology under which the page slopes determine the meridians, in \S\ref{subsec-existence} we show that it can be achieved, and in \S\ref{subsec-invariant-exterior} we construct the invariant $\mathfrak Q(M)$.

\subsection{The ambiguity at a cusp}\label{subsec-ambiguity}

Let $\mathfrak i$ be the isometry obtained in Theorem~\ref{thm:separation}. Since the pairs $(\mu_i,\beta_i)$ have consistent intersection signs on the oriented boundary tori, we have
\begin{align}\label{eq-ambiguity}
\mathfrak i_*\beta_i=\epsilon_i\beta'_i,\qquad \mathfrak i_*\mu_i=\epsilon_i(\mu'_i+m_i\beta'_i),\qquad m_i\in\Z,\ \epsilon_i\in\{1,-1\}.
\end{align}
The ratios of the cusp translations in~\eqref{eq-psi-i} are preserved by an oriented similarity. Consequently $\kappa_i=\kappa'_i+m_i$. Comparing with~\eqref{eq-ranktwo-shear}, we see that every $\mathsf r_i$ in Proposition~\ref{prop:onerank} is in fact an integer here. We only know this after we have recovered the isometry, which is why we allowed rational shears in~\eqref{eq-slopes}.

\begin{example}[The same page on different links]\label{ex:borromean}
Let $L_{\mathrm{Bor}}$ be the Borromean rings. The components are unknotted, each two-component sublink is an unlink, and the complement is hyperbolic~\cite[\S3.4]{Th}. Let $\mu_i,\lambda_i$ be the meridians and the preferred longitudes. We perform $1/1$ surgery on the first component, in the convention of~\cite[\S5, Fig.~3]{La}, and retain the core of the attached solid torus as a component of a new link $L'_{\mathrm{Bor}}$. The filled ambient manifold is $S^3$. Removing the new core restores the original exterior up to a collar. Deleting the core from the link instead leaves the Whitehead link, by~\cite{La}. Since every two-component sublink of $L_{\mathrm{Bor}}$ is an unlink, $L'_{\mathrm{Bor}}$ and $L_{\mathrm{Bor}}$ are distinct, even as unordered and unoriented links.

The peripheral change replaces $\mu_1$ by $\mu_1+\lambda_1$, up to the surgery sign convention. Since all pairwise linking numbers vanish, each $\lambda_i$ generates the kernel of $H_1(\dd_iM;\Z)\to H_1(M_{\mathrm{Bor}};\Z)$. It remains the preferred longitude after the change of filling, since it is still nullhomologous in the full exterior, and hence also in the exterior of its own component. So the two links give identical joint longitude data, even as full germs.

We orient $L_{\mathrm{Bor}}$ as the closure of the homogeneous braid $(\sigma_1\sigma_2^{-1})^3$. It is fibered by Stallings' theorem~\cite{St}. Its fibration class takes the value one on each meridian and zero on each longitude, so it still takes the value one on the new oriented meridians. On each boundary torus, the page slope meets the new meridian once, so the same fibration defines a fibered link after filling. Explicitly, in coordinates where the boundary fibration is the angular coordinate, a change of the meridian by a page slope is a shear preserving that coordinate. In particular, the monodromy of the punctured page is unchanged. If one instead keeps a boundary parametrization of the compact page, a twist parallel to the affected boundary component records the change; it becomes trivial when that boundary is replaced by a puncture.

In particular, the geometric fixed points and all puncture weights in~\eqref{eq-germ} are identified. All the page germs agree, although changing the meridian changes the link in $S^3$.
\end{example}

\subsection{One boundary component over each cusp}\label{subsec-pages}

For later use, we specify the fibration hypothesis without fixing any embedding into $S^3$. A \textbf{page} is a connected oriented fiber of a bundle over the oriented circle, with one boundary circle on each torus of the compact exterior, such that the orientations of the page and of the base give the ambient orientation. Let $\beta_i$ be the oriented boundary of the page on the $i$-th torus, and choose any curve $\mu_i$ of bundle degree one on that torus. The pair $(\mu_i,\beta_i)$ is an integral basis. Such a fibration on a link exterior need not be the open book of the original embedding.

\begin{corollary}\label{cor:general-pages}
Theorem~\ref{thm:separation} holds for these fibrations on hyperbolic link exteriors. The resulting isometry satisfies~\eqref{eq-ambiguity} for any such choices of transverse curves.
\end{corollary}

\begin{proof}
The variables and weights in~\eqref{eq-germ} only use the page curves. The fixed oriented bundle determines its kernel, its peripheral classes and its outer monodromy. In \S\ref{sec-fixed-rank}, $\mu_i$ is only used as a complementary curve of degree one, which allows the peripheral lift in Lemma~\ref{lem:peripheral-commutation}. Replacing it by $\mu_i+b\beta_i$ adds $bU_i$ to the transverse logarithms. The argument in \S\ref{sec-torsion} uses the integral basis and the nonreal cusp ratio, so it applies with these choices. The argument in \S\ref{sec-spectrum} uses normal generation by the meridians of some realization as a link exterior, with no relation required between those meridians and the chosen bases.
\end{proof}

\subsection{A finite choice of quantum families}\label{subsec-finite-choice}

For a punctured page $\fS$ of genus $g$ with $c$ punctures and monodromy $\varphi$, we define the \textbf{height}
\begin{align}\label{eq-height-page}
\height(\fS,\varphi)=2g-2+c+\min_\cT d_{\rm flip}(\cT,\varphi\cT),
\end{align}
where $d_{\rm flip}$ is the distance in the ordinary connected graph of ideal triangulations. We use this graph only to define an integer. No quantum transport along a shortest path is required.

\begin{lemma}\label{lem:finiteness}
At bounded height, there are only finitely many conjugacy classes of oriented punctured page monodromies, including all orderings of their punctures. Consequently, there are only finitely many families $\cQ(\fS,\varphi)$ at bounded height.
\end{lemma}

\begin{proof}
A bound on $2g-2+c$ leaves finitely many surface types. The flip graph is locally finite, it has finitely many vertex orbits under the mapping class group, and it has finite vertex stabilizers~\cite[Lem.~2.3 and its proof]{DP}. Indeed, there are finitely many side pairings, and a symmetry of a triangulation is determined up to isotopy by its action on the flags of its triangles. We conjugate the monodromy such that a minimizing triangulation is one of a fixed finite list of representatives. Its image lies in a finite ball, and for each image the possible mapping classes form a coset of a finite stabilizer. There are only finitely many orderings of the punctures. The last assertion follows from the naturality of the geometric branch and of Theorem~\ref{thm:invariant}.
\end{proof}

\begin{corollary}\label{cor:own-pages}
For hyperbolic link exteriors which admit a fibration with one page boundary on each cusp, take the set of families $\cQ(\fS,\varphi)$ over all such fibrations of minimal height and all cusp orderings. This finite set is a complete invariant of the oriented exterior.
\end{corollary}

\begin{proof}
The set is nonempty, by well-ordering of the possible heights. An orientation-preserving homeomorphism transports the oriented fibrations, their heights and their orderings, and the geometric holonomies are identified by Mostow--Prasad rigidity~\cite{Mos,Pra}. Conversely, one common family suffices by Corollary~\ref{cor:general-pages}. Finiteness follows from Lemma~\ref{lem:finiteness}.
\end{proof}

\subsection{A calculation in peripheral homology}\label{subsec-homology}

To apply the page construction to a nonfibered exterior $M$, we can drill a link in its interior until the new exterior $\mathcal M$ fibers. An isometry of two such exteriors $\mathcal M$ which preserves the page slopes need not respect the slopes which undo the drilling. We now give a condition in $H_1(\mathcal M)$ under which it must respect them. The condition is only used to choose the pages; it adds no numerical entries to the quantum germs.

Let $\mathcal M$ have $c\ge3$ boundary tori and a page as in Corollary~\ref{cor:general-pages}. Suppose that there are transverse curves $\mu_i$ of degree one whose classes form an integral basis of $H_1(\mathcal M;\Z)$. We define a matrix $\mathbf A$ and a subspace $\mathcal H$ by
\begin{align}\label{eq-matrixA}
[\beta_i]=\sum_j\mathbf A_{ji}[\mu_j],\qquad\mathcal H=\Bigl\{\mathbf x\in\R^c\ \Big|\ \sum_i\mathbf x_i=0\Bigr\}.
\end{align}
The sum of the page boundaries is zero. We impose the conditions
\begin{align}\label{eq-conditionA}
\mathbf A=\mathbf A^{\mathsf T},\qquad\mathbf A\mathbf 1=0,\qquad-\mathbf x^{\mathsf T}\mathbf A\mathbf x>2\|\mathbf x\|^2\quad(0\neq \mathbf x\in\mathcal H).
\end{align}
These are conditions on the individual page and its transverse curves. The matrices on the two sides of a comparison need not coincide.

The next proposition is the reason for introducing~\eqref{eq-conditionA}. By~\eqref{eq-ambiguity}, a homeomorphism which matches the page slopes changes each transverse curve by an integer multiple $m_i$ of the page slope. We show that the inequality in~\eqref{eq-conditionA} forces all the $m_i$ to vanish.

\begin{proposition}\label{prop:rigid-slopes}
Suppose that two systems as above both satisfy~\eqref{eq-conditionA}. Then every orientation-preserving homeomorphism which matches the unoriented page slopes also matches the unoriented transverse curves, with the same permutation of the tori.
\end{proposition}

\begin{proof}
We reorder the tori, and write $\boldsymbol\epsilon=\diag(\epsilon_i)$ and $\mathbf m=\diag(m_i)$ for the data in~\eqref{eq-ambiguity}. The map in homology, in the two transverse bases, is $(I+\mathbf A'\mathbf m)\boldsymbol\epsilon$. Applying it to the page classes gives
\begin{align}\label{eq-homology-relation}
\mathbf A'\boldsymbol\epsilon=(I+\mathbf A'\mathbf m)\boldsymbol\epsilon\mathbf A .
\end{align}
The kernel of $\mathbf A'$ is exactly $\R\mathbf 1$. Applying~\eqref{eq-homology-relation} to $\mathbf 1$, we get $\mathbf A'\boldsymbol\epsilon\mathbf 1=0$, hence $\boldsymbol\epsilon=\pm I$, and therefore $\mathbf A'-\mathbf A=\mathbf A'\mathbf m\mathbf A$. Both $\mathbf A$ and $\mathbf A'$ preserve $\mathcal H$ and are invertible there, and $\mathbf A'$ kills the component along $\mathbf 1$. Writing $\mathrm{pr}$ for the orthogonal projection onto $\mathcal H$, we obtain
\begin{align}\label{eq-inverse-forms}
(\mathbf A|_{\mathcal H})^{-1}-(\mathbf A'|_{\mathcal H})^{-1}=\mathrm{pr}\mathbf m|_{\mathcal H}.
\end{align}
By~\eqref{eq-conditionA}, both inverse forms are strictly between $-\frac12I$ and $0$ on $\mathcal H$. So their difference has norm strictly less than $\frac12$. Evaluating~\eqref{eq-inverse-forms} on $\mathbf e_i-\mathbf e_j$, we get
\[
|m_i+m_j|<1\qquad(i\neq j).
\]
By integrality, all these sums vanish. Since $c\ge3$, every $m_i$ is zero.
\end{proof}

\subsection{Existence of the required drillings}\label{subsec-existence}

\begin{proposition}\label{prop:existence}
Every nonempty link $L\subset S^3$ is a sublink of an oriented hyperbolic fibered link $L^+$ with at least three components whose page and meridians satisfy~\eqref{eq-conditionA}.
\end{proposition}

\begin{figure}[h]
\centering
\includegraphics{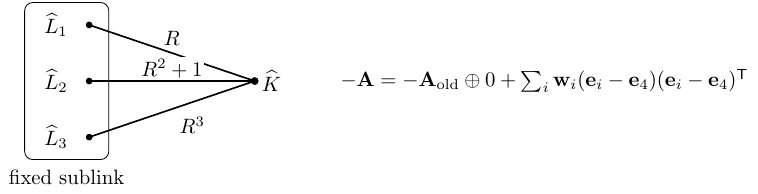}
\caption{The homology calculation for three old components. The edges record the linking numbers with the added unknot. The fixed contribution from the old sublink may have either sign.}\label{fig:drilling}
\end{figure}

\begin{proof}
First we put $L$ in a hyperbolic link $\widehat L$ with $c'\ge3$ components, where we add components to $L$ before applying~\cite[Thm.~4.1]{DK} if necessary. We fix a braid presentation of $\widehat L$ and use the braid orientations. With the meridians as a basis of the rational first homology, the image $\mathcal E_i$ of each boundary torus has dimension at most two, hence it is a proper subspace. For a positive integer $R$, we put
\begin{align}\label{eq-wt}
\mathbf w(R)=(R,\,R^2+1,\,R^3,\dots,R^{c'}).
\end{align}
This vector is primitive. Every nonzero rational linear form on it is a nonzero polynomial in $R$, by comparison of coefficients. Taking one such form annihilating each $\mathcal E_i$, we see that $\mathbf w(R)$ lies outside their union for every sufficiently large $R$.

By Stallings' homogenization with prescribed linking numbers~\cite[\S4.1, item~(2)]{DK}, we can add one unknotted component $\widehat K$ such that $L^+=\widehat L\cup \widehat K$ is a homogeneous braid closure and $\lk(\widehat L_i,\widehat K)=\mathbf w_i(R)$. The homology class of $\widehat K$ excludes that $\widehat K$ is conjugate into a peripheral subgroup of the exterior of $\widehat L$. Together with primitivity, this is the condition of~\cite[Def.~4.2]{DK}, so~\cite[Prop.~4.6]{DK} gives hyperbolicity. The homogeneous braid gives the fibration by~\cite{St}.

The terms involving $\widehat K$ control the quadratic form; see Figure~\ref{fig:drilling}. By~\eqref{eq-page-slope}, the off-diagonal entries of $\mathbf A$ are the pairwise linking numbers, and each row sums to zero. For $\mathbf x\in\R^{c'+1}$ with $\sum_i\mathbf x_i=0$, this gives
\begin{align}\label{eq-quadratic}
\begin{split}
-\mathbf x^{\mathsf T}\mathbf A\mathbf x&=\sum_{1\le i<j\le c'}\lk(\widehat L_i,\widehat L_j)(\mathbf x_i-\mathbf x_j)^2+\sum_{i=1}^{c'}\mathbf w_i(R)(\mathbf x_i-\mathbf x_{c'+1})^2,\\
\sum_{i=1}^{c'}(\mathbf x_i-\mathbf x_{c'+1})^2&=\|\mathbf x\|^2+(c'+1)\mathbf x_{c'+1}^2 .
\end{split}
\end{align}
The first sum in the first line is bounded below by $-C_1\|\mathbf x\|^2$ with $C_1$ independent of $R$, and the second sum is at least $R\|\mathbf x\|^2$. Taking $R>C_1+2$ sufficiently large proves~\eqref{eq-conditionA}.
\end{proof}

\subsection{The invariant of the exterior}\label{subsec-invariant-exterior}

The following definition only uses the oriented compact manifold $M$.

\begin{definition}\label{def:eligible}
Let $M$ be the exterior of a nonempty link in the oriented $S^3$, and let $c_0$ be the number of its boundary tori. Let $\mathcal D\subset\intr M$ be a finite link, possibly empty, with $|\mathcal D|$ components, and put $\mathcal M=M\setminus\intr\mathrm{Nb}(\mathcal D)$. We call $\mathcal D$, together with a page of $\mathcal M$ in the sense of \S\ref{subsec-pages}, \textbf{eligible} if $\mathcal M$ is hyperbolic, $c=c_0+|\mathcal D|\ge3$, and the following hold:
\begin{enumerate}
\item[$(1)$] on each new torus, the meridian of the drilled circle can be oriented to have bundle degree one; we use it as $\mu_i$;
\item[$(2)$] on the old tori, there exist curves of degree one which complete these classes to an integral basis of $H_1(\mathcal M;\Z)$ for which~\eqref{eq-conditionA} holds.
\end{enumerate}
We define $\mathfrak Q(M)$ to be the set of the families $\cQ(\fS,\varphi)$ of the punctured pages of minimal height~\eqref{eq-height-page} among all eligible drillings and pages, with $c_0$ recorded, with the original cusps first, and with all orders allowed within each of the two groups of cusps. Each resulting family is counted only once.
\end{definition}

There is no assigned meridian on an old torus. Eligibility is an existence condition, and the chosen basis is forgotten. Neither the drilling, nor the matrix $\mathbf A$, nor the height is included as an entry of $\mathfrak Q(M)$.

We now prove Theorem~\ref{thmExterior}. The set $\mathfrak Q(M)$ is nonempty by Proposition~\ref{prop:existence}, and it is finite by Lemma~\ref{lem:finiteness}. The main implication is the one from (c) to (a). A common family first gives an isometry of the two drilled exteriors which matches the page slopes, by Corollary~\ref{cor:general-pages}. Then Proposition~\ref{prop:rigid-slopes} shows that this isometry respects the meridians of the drilled circles, so it extends over the solid tori which were removed.

\begin{theorem}\label{thm:arbitrary}
For every exterior $M$ of a nonempty link in the oriented three-sphere, the set $\mathfrak Q(M)$ is nonempty and finite. For two such exteriors $M$ and $M'$, the following are equivalent:
\begin{enumerate}[label={\rm (\alph*)}]
\item $M$ and $M'$ are orientation-preservingly homeomorphic;
\item $\mathfrak Q(M)=\mathfrak Q(M')$;
\item $\mathfrak Q(M)\cap\mathfrak Q(M')\ne\emptyset$.
\end{enumerate}
\end{theorem}

\begin{proof}
We choose any realization of $M$ as an exterior in $S^3$. The added components of Proposition~\ref{prop:existence} are an eligible drilling in its interior. So a minimum exists, and $\mathfrak Q(M)$ is nonempty. Every $\mathcal M$ occurring in Definition~\ref{def:eligible} is itself a link exterior in $S^3$, by adjoining the drilled circles to the chosen realization. Lemma~\ref{lem:finiteness} implies finiteness, even if there are many embeddings with the same punctured monodromy.

(a)$\Rightarrow$(b): An orientation-preserving homeomorphism transports all eligible drillings, the two sets of tori, and the test in homology. It preserves the heights, and it preserves the quantum data by rigidity of the drilled hyperbolic metrics and by naturality.

(b)$\Rightarrow$(c): This holds since $\mathfrak Q(M)$ is nonempty.

(c)$\Rightarrow$(a): We take a common family, and choose one realizing page on each side. Corollary~\ref{cor:general-pages} gives an oriented isometry of the drilled exteriors which matches the prescribed page slopes. We choose bases which witness condition (2) of Definition~\ref{def:eligible} on the two exteriors. Proposition~\ref{prop:rigid-slopes} identifies their transverse slopes. On the new tori, these are precisely the meridians which undo the drilling. A homeomorphism of tori which carries meridian to meridian, up to sign, extends over the solid torus. Extending only over the new solid tori, we get an oriented homeomorphism $M\to M'$.
\end{proof}

For knots, the exterior determines the knot. So we obtain a complete invariant of all knots, which need not be fibered or hyperbolic.

\begin{corollary}[A complete invariant of knots]\label{cor:all-knots}
Let $K$ and $K'$ be knots in the oriented $S^3$, with exteriors $M_K$ and $M_{K'}$. There is an orientation-preserving homeomorphism of $S^3$ which takes $K$ to $K'$, up to the orientation of the knots, if and only if $\mathfrak Q(M_K)\cap\mathfrak Q(M_{K'})\ne\emptyset$. In this case, $\mathfrak Q(M_K)=\mathfrak Q(M_{K'})$.
\end{corollary}

\begin{proof}
Such a homeomorphism restricts to an orientation-preserving homeomorphism of the exteriors, so $\mathfrak Q(M_K)=\mathfrak Q(M_{K'})$ by Theorem~\ref{thm:arbitrary}, and this set is nonempty. Conversely, if the two sets intersect, then Theorem~\ref{thm:arbitrary} gives an orientation-preserving homeomorphism $M_K\to M_{K'}$. If one of the knots is trivial, then both exteriors are solid tori, so both knots are trivial, and the assertion is clear. Otherwise, the homeomorphism takes the meridian of $K$ to the meridian of $K'$ up to orientation by~\cite{GL}, so it extends to an orientation-preserving homeomorphism of $S^3$ which takes $K$ to $K'$.
\end{proof}

\begin{remark}\label{rem:minimum}
For separation alone, any two eligible choices with the same quantum family suffice. The minimum and the set of all minimizers make the assignment independent of the choices. We have not constructed a monodromy for a nonfibered exterior, or a terminating procedure for finding every minimizer. No comparison of closed surgery presentations is used.
\end{remark}

{\emergencystretch=3em
\bibliography{ref}}

@article{AMU,author={Andersen, J. E. and Masbaum, G. and Ueno, K.},title={Topological quantum field theory and the {N}ielsen--{T}hurston classification of {$M(0,4)$}},journal={Math. Proc. Cambridge Philos. Soc.},volume={141},year={2006},pages={477--488}}

@misc{BB,author={Baseilhac, S. and Benedetti, R.},title={On the quantum {T}eichm\"uller invariants of fibred cusped 3-manifolds},note={arXiv:1704.05667},year={2017}}

@article{BL,author={Bonahon, F. and Liu, X.},title={Representations of the quantum {T}eichm\"uller space and invariants of surface diffeomorphisms},journal={Geom. Topol.},volume={11},year={2007},pages={889--937},note={arXiv:math/0407086}}

@article{BoL1,author={Bonthonneau, Y. G. and Lefeuvre, T.},title={Local rigidity of manifolds with hyperbolic cusps {I}. {L}inear theory and microlocal tools},journal={Ann. Inst. Fourier (Grenoble)},note={arXiv:1907.01809},year={2023}}

@misc{BoL2,author={Bonthonneau, Y. G. and Lefeuvre, T.},title={Local rigidity of manifolds with hyperbolic cusps {II}. {N}onlinear theory},note={arXiv:1910.02154},year={2019}}

@article{BRW,author={Bridson, M. R. and Reid, A. W. and Wilton, H.},title={Profinite rigidity and surface bundles over the circle},journal={Bull. Lond. Math. Soc.},volume={49},year={2017},pages={831--841}}

@misc{BWY,author={Bonahon, F. and Wong, H. and Yang, T.},title={Asymptotics of quantum invariants of surface diffeomorphisms {I}: {C}onjecture and algebraic computations},note={arXiv:2112.12852},year={2021}}

@misc{BWY2,author={Bonahon, F. and Wong, H. and Yang, T.},title={Asymptotics of quantum invariants of surface diffeomorphisms {II}: {T}he figure-eight knot complement},note={arXiv:2203.05730},year={2022}}

@article{CF,author={Chekhov, L. O. and Fock, V. V.},title={Quantum {T}eichm\"uller spaces},journal={Theoret. Math. Phys.},volume={120},year={1999},pages={1245--1259}}

@article{CHLR,author={Chinburg, T. and Hamilton, E. and Long, D. D. and Reid, A. W.},title={Geodesics and commensurability classes of arithmetic hyperbolic 3-manifolds},journal={Duke Math. J.},volume={145},year={2008},pages={25--44}}

@article{Cul,author={Culler, M.},title={Lifting representations to covering groups},journal={Adv. Math.},volume={59},year={1986},pages={64--70}}

@misc{CW,author={Cheetham-West, T.},title={Profinite rigidity and hyperbolic four-punctured sphere bundles over the circle},note={arXiv:2308.00266},year={2023}}

@article{DK,author={Detcherry, R. and Kalfagianni, E.},title={Quantum representations and monodromies of fibered links},journal={Adv. Math.},volume={351},year={2019},pages={676--701},note={arXiv:1711.03251}}

@misc{DP,author={Disarlo, V. and Parlier, H.},title={The geometry of flip graphs and mapping class groups},note={arXiv:1411.4285},year={2014}}

@article{ENS,author={Ekholm, T. and Ng, L. and Shende, V.},title={A complete knot invariant from contact homology},journal={Invent. Math.},volume={211},year={2018},pages={1149--1200}}

@article{FG,author={Fock, V. V. and Goncharov, A. B.},title={Moduli spaces of local systems and higher {T}eichm\"uller theory},journal={Publ. Math. Inst. Hautes \'Etudes Sci.},volume={103},year={2006},pages={1--211},note={arXiv:math/0311149}}

@article{FG2,author={Fock, V. V. and Goncharov, A. B.},title={Cluster ensembles, quantization and the dilogarithm},journal={Ann. Sci. \'Ec. Norm. Sup\'er. (4)},volume={42},year={2009},pages={865--930}}

@article{FG3,author={Fock, V. V. and Goncharov, A. B.},title={The quantum dilogarithm and representations of quantum cluster varieties},journal={Invent. Math.},volume={175},year={2009},pages={223--286},note={arXiv:math/0702397}}

@article{FK,author={Faddeev, L. D. and Kashaev, R. M.},title={Quantum dilogarithm},journal={Modern Phys. Lett. A},volume={9},year={1994},pages={427--434}}

@article{FM,author={Futer, D. and Millichap, C.},title={Spectrally similar incommensurable 3-manifolds},journal={Proc. Lond. Math. Soc.},volume={115},year={2017},pages={411--447},note={arXiv:1609.00748}}

@article{Fri,author={Fried, D.},title={Analytic torsion and closed geodesics on hyperbolic manifolds},journal={Invent. Math.},volume={84},year={1986},pages={523--540}}

@article{GL,author={Gordon, C. McA. and Luecke, J.},title={Knots are determined by their complements},journal={J. Amer. Math. Soc.},volume={2},year={1989},pages={371--415}}

@article{GR,author={Garoufalidis, S. and Reid, A. W.},title={Constructing 1-cusped isospectral non-isometric hyperbolic 3-manifolds},journal={J. Topol. Anal.},volume={10},year={2018},pages={1--25},note={arXiv:1509.05309}}

@article{GS,author={Goncharov, A. and Shen, L.},title={Donaldson--{T}homas transformations of moduli spaces of {G}-local systems},journal={Adv. Math.},volume={327},year={2018},pages={225--348},note={arXiv:1602.06479}}

@misc{GS2,author={Goncharov, A. and Shen, L.},title={Quantum geometry of moduli spaces of local systems and representation theory},note={arXiv:1904.10491},year={2019}}

@article{GTZ,author={Garoufalidis, S. and Thurston, D. P. and Zickert, C. K.},title={The complex volume of {$\mathrm{SL}(n,\mathbb{C})$}-representations of 3-manifolds},journal={Duke Math. J.},volume={164},year={2015},pages={2099--2160}}

@article{GuL,author={Guillarmou, C. and Lefeuvre, T.},title={The marked length spectrum of {A}nosov manifolds},journal={Ann. of Math. (2)},volume={190},year={2019},pages={321--344}}

@misc{GY,author={Garoufalidis, S. and Yu, T.},title={On the {B}onahon--{W}ong--{Y}ang invariants of pseudo-{A}nosov maps},note={arXiv:2501.00250},year={2024}}

@misc{GY2,author={Garoufalidis, S. and Yu, T.},title={A relation between the {B}aseilhac--{B}enedetti and the {B}onahon--{L}iu--{W}ong--{Y}ang invariants},note={arXiv:2601.03554},year={2026}}

@article{HS,author={Huang, Y. and Sun, Z.},title={Mc{S}hane identities for higher {T}eichm\"uller theory and the {G}oncharov--{S}hen potential},journal={Mem. Amer. Math. Soc.},volume={286},number={1422},year={2023}}

@misc{Ish,author={Ishibashi, T.},title={Cyclic quantum {T}eichm\"uller theory},note={arXiv:2501.02316},year={2025}}

@article{JZ,author={Jaikin-Zapirain, A.},title={Recognition of being fibered for compact 3-manifolds},journal={Geom. Topol.},volume={24},year={2020},pages={409--420}}

@article{Kas,author={Kashaev, R. M.},title={Quantization of {T}eichm\"uller spaces and the quantum dilogarithm},journal={Lett. Math. Phys.},volume={43},year={1998},pages={105--115}}

@article{KT,author={Kitayama, T. and Terashima, Y.},title={Torsion functions on moduli spaces in view of the cluster algebra},journal={Geom. Dedicata},volume={175},year={2015},pages={125--143},note={arXiv:1310.3068}}

@misc{KW1,author={Karuo, H. and Wang, Z.},title={Center of stated {$\mathrm{SL}(n)$}-skein algebras},note={arXiv:2408.12520},year={2024}}

@misc{KW2,author={Kim, H. K. and Wang, Z.},title={Naturality of {$\mathrm{SL}_n$} quantum trace maps for surfaces},note={arXiv:2412.16959},year={2024}}

@misc{KW3,author={Karuo, H. and Wang, Z.},title={Center of stated {$\mathrm{SL}(n)$}-skein algebras: {E}ven roots of unity},note={arXiv:2509.18950},year={2025}}

@misc{La,author={Landes, E. R.},title={Identifying the canonical component for the {W}hitehead link},note={arXiv:1009.3323},year={2010}}

@article{Liu,author={Liu, Y.},title={Finite-volume hyperbolic 3-manifolds are almost determined by their finite quotient groups},journal={Invent. Math.},volume={231},year={2023},pages={741--804},note={arXiv:2011.09412}}

@misc{LY,author={L\^e, T. T. Q. and Yu, T.},title={Quantum traces for {$\mathrm{SL}_n$}-skein algebras},note={arXiv:2303.08082},year={2023}}

@article{MFP,author={Menal-Ferrer, P. and Porti, J.},title={Higher-dimensional {R}eidemeister torsion invariants for cusped hyperbolic 3-manifolds},journal={J. Topol.},volume={7},year={2014},pages={69--119},note={arXiv:1110.3718}}

@article{MFPtw,author={Menal-Ferrer, P. and Porti, J.},title={Twisted cohomology for hyperbolic three manifolds},journal={Osaka J. Math.},volume={49},year={2012},pages={741--769},note={arXiv:1001.2242}}

@article{Mil,author={Millichap, C.},title={Mutations and short geodesics in hyperbolic 3-manifolds},journal={Comm. Anal. Geom.},volume={25},year={2017},pages={625--683},note={arXiv:1406.6033}}

@book{Mos,author={Mostow, G. D.},title={Strong rigidity of locally symmetric spaces},series={Ann. of Math. Studies},volume={78},publisher={Princeton Univ. Press},address={Princeton},year={1973}}

@article{MP,author={Menal-Ferrer, P. and Porti, J.},title={Local coordinates for {$\mathrm{SL}(n,\mathbf{C})$}-character varieties of finite volume hyperbolic 3-manifolds},journal={Ann. Math. Blaise Pascal},volume={19},year={2012},pages={107--122},note={arXiv:1111.4338}}

@incollection{Mue,author={M\"uller, W.},title={The asymptotics of the {R}ay--{S}inger analytic torsion of hyperbolic 3-manifolds},booktitle={Metric and differential geometry},series={Progr. Math.},volume={297},publisher={Birkh\"auser/Springer},year={2012},pages={317--352},note={arXiv:1003.5168}}

@article{Neu,author={Neumann, B. H.},title={Groups covered by permutable subsets},journal={J. London Math. Soc.},volume={29},year={1954},pages={236--248}}

@article{Ota,author={Otal, J.-P.},title={Le th\'eor\`eme d'hyperbolisation pour les vari\'et\'es fibr\'ees de dimension 3},journal={Ast\'erisque},volume={235},year={1996}}

@misc{Pan,author={Pandey, T.},title={The {B}onahon--{W}ong--{Y}ang volume conjecture for the four-puncture sphere},note={arXiv:2311.13151},year={2023}}

@article{Pfa,author={Pfaff, J.},title={Analytic torsion versus {R}eidemeister torsion on hyperbolic 3-manifolds with cusps},journal={Math. Z.},volume={277},year={2014},pages={953--974},note={arXiv:1206.0228}}

@misc{Por,author={Porti, J.},title={Reidemeister torsion, hyperbolic three-manifolds, and character varieties},note={arXiv:1511.00400},year={2015}}

@article{PR,author={Prasad, G. and Rapinchuk, A. S.},title={Weakly commensurable arithmetic groups and isospectral locally symmetric spaces},journal={Publ. Math. Inst. Hautes \'Etudes Sci.},volume={109},year={2009},pages={113--184}}

@article{Pra,author={Prasad, G.},title={Strong rigidity of {$\mathbf{Q}$}-rank 1 lattices},journal={Invent. Math.},volume={21},year={1973},pages={255--286}}

@misc{PW,author={Pandey, T. and Wong, K. H.},title={Generalized {B}onahon--{W}ong--{Y}ang volume conjecture of quantum invariants of surface diffeomorphisms {I}: the figure eight knot complement},note={arXiv:2402.04483},year={2024}}

@article{Reid,author={Reid, A. W.},title={Isospectrality and commensurability of arithmetic hyperbolic 2- and 3-manifolds},journal={Duke Math. J.},volume={65},year={1992},pages={215--228}}

@incollection{St,author={Stallings, J. R.},title={Constructions of fibred knots and links},booktitle={Algebraic and geometric topology},series={Proc. Sympos. Pure Math.},volume={32, Part 2},publisher={Amer. Math. Soc.},year={1978},pages={55--60}}

@article{Sun,author={Sunada, T.},title={Riemannian coverings and isospectral manifolds},journal={Ann. of Math. (2)},volume={121},year={1985},pages={169--186}}

@misc{Th,author={Thurston, W. P.},title={The geometry and topology of three-manifolds},note={Princeton lecture notes},year={1979}}

@misc{Thu,author={Thurston, W. P.},title={Hyperbolic structures on 3-manifolds, {II}: {S}urface groups and 3-manifolds which fiber over the circle},note={arXiv:math/9801045},year={1998}}

@article{Vig,author={Vign\'eras, M.-F.},title={Vari\'et\'es riemanniennes isospectrales et non isom\'etriques},journal={Ann. of Math. (2)},volume={112},year={1980},pages={21--32}}

@misc{Wan,author={Wang, Z.},title={Centers and representations of {$\mathrm{SL}_n$} quantum {T}eichm\"uller spaces},note={arXiv:2508.19727},year={2025}}

@article{WanKB,author={Wang, Z.},title={Kauffman bracket intertwiners and the volume conjecture},journal={Algebr. Geom. Topol.},volume={25},year={2025},pages={2143--2177}}

@article{EP,author={Epstein, D. B. A. and Penner, R. C.},title={Euclidean decompositions of noncompact hyperbolic manifolds},journal={J. Differential Geom.},volume={27},number={1},year={1988},pages={67--80},doi={10.4310/jdg/1214441650}}

@incollection{Sak,author={Sakuma, M.},title={A survey of the impact of {T}hurston's work on knot theory},booktitle={In the tradition of {T}hurston},publisher={Springer},year={2020},pages={67--160},doi={10.1007/978-3-030-55928-1_3},note={arXiv:2002.00564}}

@misc{Goe,author={Goerner, M.},title={Tiling hyperbolic manifolds: {A}lgorithms and applications},note={arXiv:2512.16181},year={2025}}

@article{Mey,author={Meyerhoff, G. R.},title={The ortho-length spectrum for hyperbolic 3-manifolds},journal={Quart. J. Math.},volume={47},number={3},year={1996},pages={349--359},doi={10.1093/qmath/47.3.349}}

@article{Dow,author={Dowty, J. G.},title={A new invariant on hyperbolic {D}ehn surgery space},journal={Algebr. Geom. Topol.},volume={2},year={2002},pages={465--497},doi={10.2140/agt.2002.2.465},note={arXiv:math/0207060}}

@article{Joy,author={Joyce, D.},title={A classifying invariant of knots, the knot quandle},journal={J. Pure Appl. Algebra},volume={23},number={1},year={1982},pages={37--65},doi={10.1016/0022-4049(82)90077-9}}

@article{DFJ,author={Dunfield, N. M. and Friedl, S. and Jackson, N.},title={Twisted {A}lexander polynomials of hyperbolic knots},journal={Exp. Math.},volume={21},number={4},year={2012},pages={329--352},doi={10.1080/10586458.2012.669268},note={arXiv:1108.3045}}

@article{GHRS,author={Garoufalidis, S. and Hodgson, C. D. and Rubinstein, J. H. and Segerman, H.},title={1-efficient triangulations and the index of a cusped hyperbolic 3-manifold},journal={Geom. Topol.},volume={19},number={5},year={2015},pages={2619--2689},doi={10.2140/gt.2015.19.2619},note={arXiv:1303.5278}}

@article{NY,author={Neumann, W. D. and Yang, J.},title={Bloch invariants of hyperbolic 3-manifolds},journal={Duke Math. J.},volume={96},number={1},year={1999},pages={29--59},doi={10.1215/S0012-7094-99-09602-3},note={arXiv:math/9712224}}

@article{DG,author={Dimofte, T. and Garoufalidis, S.},title={The quantum content of the gluing equations},journal={Geom. Topol.},volume={17},number={3},year={2013},pages={1253--1315},doi={10.2140/gt.2013.17.1253},note={arXiv:1202.6268}}

@incollection{GoM,author={Goldman, W. M. and Margulis, G. A.},title={Flat {L}orentz 3-manifolds and cocompact {F}uchsian groups},booktitle={Crystallographic groups and their generalizations ({K}ortrijk, 1999)},series={Contemp. Math.},volume={262},publisher={Amer. Math. Soc.},year={2000},pages={135--145}}

@article{DrG,author={Drumm, T. A. and Goldman, W. M.},title={Isospectrality of flat {L}orentz 3-manifolds},journal={J. Differential Geom.},volume={58},year={2001},pages={457--465}}

@article{ChD,author={Charette, V. and Drumm, T.},title={Strong marked isospectrality of affine {L}orentzian groups},journal={J. Differential Geom.},volume={66},year={2004},pages={437--452}}

@article{Kim,author={Kim, I.},title={Affine action and {M}argulis invariant},journal={J. Funct. Anal.},volume={219},year={2005},pages={205--225}}

@article{Gh1,author={Ghosh, S.},title={Margulis multiverse: infinitesimal rigidity, pressure form and convexity},journal={Trans. Amer. Math. Soc.},volume={376},year={2023},pages={4239--4272},note={arXiv:1907.12348}}

@article{Gh2,author={Ghosh, S.},title={Isospectrality of {M}argulis--{S}milga spacetimes for irreducible representations of real split semisimple {L}ie groups},journal={Algebr. Geom. Topol.},volume={26},year={2026},pages={411--436},note={arXiv:2009.12746}}

@misc{Hum,author={Humbert, T.},title={Local unmarked length spectrum rigidity for hyperbolic surfaces},note={arXiv:2609.29188},year={2026}}

@book{MR,author={Maclachlan, C. and Reid, A. W.},title={The arithmetic of hyperbolic 3-manifolds},series={Graduate Texts in Mathematics},volume={219},publisher={Springer-Verlag},address={New York},year={2003}}

@misc{AQ,author={Appenzeller, R. and Quintanilha, J. P.},title={Genus-zero links with prescribed knots as components},note={arXiv:2607.12729},year={2026}}

@misc{San,author={Santoro, D.},title={L-spaces, taut foliations and fibered hyperbolic two-bridge links},note={arXiv:2304.14914},year={2023}}

@article{Reid2,author={Reid, A. W.},title={Traces, lengths, axes and commensurability},journal={Ann. Fac. Sci. Toulouse Math. (6)},volume={23},number={5},year={2014},pages={1103--1118}}

@article{LSV,author={Lubotzky, A. and Samuels, B. and Vishne, U.},title={Division algebras and noncommensurable isospectral manifolds},journal={Duke Math. J.},volume={135},year={2006},pages={361--379}}

@article{LMNR,author={Leininger, C. J. and McReynolds, D. B. and Neumann, W. D. and Reid, A. W.},title={Length and eigenvalue equivalence},journal={Int. Math. Res. Not. IMRN},year={2007},note={Art. ID rnm135, 24 pp.}}

@article{LMPT,author={Linowitz, B. and McReynolds, D. B. and Pollack, P. and Thompson, L.},title={Bounded gaps between primes and the length spectra of arithmetic hyperbolic 3-orbifolds},journal={C. R. Math. Acad. Sci. Paris},volume={355},year={2017},pages={1121--1126},note={arXiv:1705.08034}}

@article{Lin,author={Linowitz, B.},title={Constructing multicusped hyperbolic manifolds that are isospectral and not isometric},journal={Rocky Mountain J. Math.},volume={54},year={2024},pages={809--821},note={arXiv:2307.09718}}

@article{Wu,author={Wu, Y.},title={Iso-length-spectral hyperbolic surface amalgams},journal={Groups Geom. Dyn.},year={2025},note={Published online first, arXiv:2410.11752}}

\end{document}